\documentclass[a4paper]{amsart}
\usepackage[utf8]{inputenc}
\usepackage[T1]{fontenc}
\usepackage[british]{babel}

\usepackage{textcase}

\usepackage{amsmath}
\usepackage{amssymb}
\usepackage{amsthm}
\usepackage{amscd}
\usepackage{bm}
\usepackage{bbm}
\usepackage{graphicx}

\usepackage{tikz}
\usepackage{tikz-3dplot}
\usetikzlibrary{arrows.meta}
\usetikzlibrary{patterns}
\usepackage{standalone}

\usepackage{ulem}
\usepackage{comment}
\usepackage{xcolor}
\usepackage{hyperref}
\usepackage{longtable}

\newtheorem*{theorem}{Theorem}

\newtheorem{thm}{Theorem}[section]
\newtheorem{lemma}[thm]{Lemma}
\newtheorem{prop}[thm]{Proposition}
\newtheorem{corr}[thm]{Corollary}

\theoremstyle{definition}
\newtheorem{opr}[thm]{Definition}

\newtheorem{constr}[thm]{Construction}

\theoremstyle{remark}
\newtheorem*{rem}{Remark}

\numberwithin{equation}{section}

\def\le{\leqslant}
\def\ge{\geqslant}
\def\leq{\leqslant}
\def\geq{\geqslant}

\def\K{\mathcal{K}}
\def\H{\mathcal{H}}
\def\Z{\mathcal{Z}}

\def\R{\mathbb{R}}
\def\e{\epsilon}

\def\D{\Delta}

\def\hra{\hookrightarrow}

\def\x{\times}
\def\ox{\otimes}

\def\sm{\setminus}
\def\ss{\subset}

\def\wt{\widetilde}
\def\wh{\widehat}

\def\q{\quad}
\def\mc{\mathcal}
\def\mb{\mathbb}

\def\oname{\operatorname}
\def\link{\operatorname{link}}
\def\star{\operatorname{star}}

\def\bmv{\operatorname{bm}}

\def\MF{\mathop\mathrm{MF}}

\newcommand{\6}{\partial}

\hypersetup{
    colorlinks=true,
    linkcolor=blue,
    urlcolor=blue,
    citecolor=red,
}
\title[Moment-angle manifolds and connected sums]{Moment-angle manifolds diffeomorphic to connected sums of products of spheres: new families of simple polytopes}
\author{Victoria Kovyrshina}
\address{Faculty of Mechanics and Mathematics, Moscow State University, Russia;
\newline
National Research University ``Higher School of Economics'', Moscow, Russia}
\email{potchtovy\_jashik@mail.ru}

\thanks{The study has been funded within the framework of the HSE University Basic Research Program  (HSE-BR-2025-023).
The author is supported by a stipend from the Theoretical Physics and Mathematics Advancement Foundation ``BASIS''}

\begin{document}
\begin{abstract}
%
%
%
We construct two families of simple polytopes whose moment-angle manifolds are diffeomorphic to connected sums of products of spheres, with one summand being a product of three spheres.

The first family consists of four-dimensional polytopes $P_r$ with $r+8$ facets, where $r\geq 0$. The second consists of polytopes $Q^d$ of dimension $d\geq 4$ with $d+4$ facets. For the second family, we give an explicit decomposition of $\Z_{Q^d}$ as a connected sum of products of spheres.

The polytopes $Q^d$ belong to a larger family of simple $(p+q+r)$-dimensional polytopes $D_{p,q,r}$ with $p+q+r+4$ facets, where $p\geq 2$, $q,r\geq 1$. We compute the cohomology ring $H^*(\Z_{D_{p,q,r}})$ for this family. For $q=1$ it is isomorphic to the cohomology ring of a connected sum of products of spheres in which one summand is a product of three spheres. For $q>1$ one of the summands in the corresponding description of the cohomology ring has the form $\bigl((S^{2p+2}\x S^{2q+1})\# (S^{2p+1}\x S^{2q+2})\bigr)\x S^{2r+1}$.

We also construct a neighbourly starshaped simplicial $4$-sphere on $12$ vertices containing two disjoint copies of the minimal triangulation of the real projective plane as full subcomplexes.
\end{abstract}

\maketitle

\section{Introduction}
A fundamental construction in toric topology assigns to a simplicial complex $\K$ on $m$ vertices a space $\Z_\K$, called the \emph{moment-angle complex}, equipped with a natural action of the $m$-dimensional torus (see the monograph by V.\,M.~Buchstaber and T.\,E.~Panov~\cite{BP}). This construction allows us to study the topology of $\Z_\K$ in terms of the combinatorics of~$\K$. If $\K$ is a simplicial sphere, then $\Z_\K$ is a closed topological manifold. In particular, when $\K$ is the nerve complex of a simple polytope~$P$, the corresponding moment-angle manifold admits a natural smooth structure and is denoted by~$\Z_P$.

Moment-angle manifolds can also be described as nondegenerate intersections of Hermitian quadrics in complex space. This realisation is closely related to the study of leaf spaces of holomorphic foliations (see Bosio and Meersseman~\cite{bo-me06} and~\cite[Chapter~6]{BP}). In many classical examples, including polygons, the resulting manifolds are diffeomorphic to connected sums of products of spheres. At the same time, the known description of the cohomology ring of a moment-angle complex reveals the diversity of the topology of these manifolds. In particular, their integral cohomology can exhibit additive torsion of arbitrary order and nontrivial higher Massey products~\cite[Chapter~4]{BP}.

Of particular interest in this context are classes of polytopes for which one can determine the diffeomorphism type of the corresponding moment-angle manifolds. Connected sums of products of spheres provide instructive examples. They show how the combinatorial properties of a polytope determine the topology of the manifold and illustrate how combinatorial methods can be combined with those of differential topology.

%
In this paper we study simple polytopes $P$ for which $\Z_P$ is diffeomorphic to a connected sum of products of spheres, focusing on the case where at least one summand is a product of three spheres.
By a \emph{connected sum of products of spheres} we mean a closed $n$-dimensional manifold $M$ homeomorphic (diffeomorphic) to a connected sum $M_1\#\cdots\# M_k$, where each $M_i$ is a product of spheres $S^{n_{i1}}\x\cdots\x S^{n_{il_i}}$, $n_{i1}+\cdots+n_{il_i}=n$.
The first results in this direction concern moment-angle manifolds associated with polygons. McGavran~\cite{mcga79} showed
that these manifolds are PL-homeomorphic to connected sums of products of two spheres. Bosio and Meersseman~\cite[Theorem~6.3]{bo-me06} extended this result in the topological category to polytopes obtained from a simplex
by successive vertex cuts, that is, to polytopes dual to stacked polytopes.
Subsequently, Gitler and L\'opez de Medrano~\cite{gi-lo13} developed methods for determining the diffeomorphism type of moment-angle manifolds based on simply connected surgery, the representation of homology classes by embedded spheres with trivial normal bundles, and the $h$-cobordism theorem. In particular, they proved that
the moment-angle manifolds of several classes of polytopes are diffeomorphic to connected sums of products of two spheres. Chen, Fan and Wang~\cite{c-f-w20} subsequently
removed the restriction on the number of facets in the case of polytopes dual to stacked polytopes.

In all these results the summands are products of \emph{two} spheres. Fan, Chen, Ma and Wang~\cite{FCMW} gave the first example of a different kind. They constructed a four-dimensional simple polytope $P$ for which the ring $H^*(\Z_P)$ is isomorphic to the cohomology ring of a connected sum of products of spheres with one summand a product of \emph{three} spheres. Iriye~\cite{iriy18} subsequently proved that $\Z_P$ is diffeomorphic to the corresponding connected sum.

In joint work with T.\,E.~Panov~\cite{kov-pa}, the author classified the three-dimensional simplicial spheres $\K$ for which the
cohomology ring of the moment-angle manifold $\Z_\K$ is isomorphic to that of a connected sum of products of spheres.

\begin{theorem}[{\cite[Theorem~4.4]{kov-pa}}]
Let $\K$ be a three-dimensional simplicial sphere. Then there is an isomorphism
\[
H^*(\Z_\K)\cong H^*(M_1\#\cdots\# M_k),
\]
where each $M_i$ is a product of spheres, if and only if one of the following conditions holds:
\begin{itemize}
\item[a)] $\K=S^0*S^0*S^0*S^0$;
\item[b)] the one-skeleton $\K^1$ is a chordal graph;
\item[c)] $\K^1$ has exactly two missing edges with no common vertex.
\end{itemize}
\end{theorem}

In case~c) the corresponding connected sum contains a product of three spheres as a summand. The example in~\cite{FCMW} is of this type, although no other nontrivial examples were previously known. 
It was later shown in~\cite{kov-pa2} that if $P$ is a four-dimensional simple polytope whose nerve complex $\K_P$ satisfies condition~c), then $\Z_P$ is in fact diffeomorphic to the corresponding connected sum.

\begin{theorem}[{\cite[Theorem~4.2]{kov-pa2}}]
Let $P$ be a four-dimensional simple polytope such that the three-dimensional simplicial sphere $\K_P$ has exactly two missing edges and these edges are nonadjacent. Then there is a diffeomorphism $\Z_P \cong M_1\#\cdots\# M_k$, where each $M_i$ is a product of spheres and one of the $M_i$ is a product of three spheres.
\end{theorem}

This result naturally raises the problem of constructing polytopes with the stated combinatorial property.
We solve this problem by constructing a family of simple four-dimensional polytopes $P_r$, $r>0$, with $m=r+8$ facets whose nerve complexes are of type~c) (see Construction~\ref{constr:P_n}). Together with the preceding theorem, this yields the following result.

\begin{theorem}[Theorem~\ref{4-polytope-serie}]
For every $m\geq 8$ there exists a simple four-dimensional polytope $P$ with $m$ facets such that
\[
\Z_P\cong M_1\#\cdots\# M_k,
\]
where each $M_i$ is a product of spheres and one summand is a product of three spheres.
\end{theorem}

We also construct similar examples in arbitrary dimension. Namely, for each $d>4$ we construct a simple $d$-dimensional polytope $Q^d$ with $m = d+4$ facets whose moment-angle manifold is diffeomorphic to a connected sum of products of spheres in which one summand is a product of three spheres. 
In this case we also determine the diffeomorphism type of the resulting manifold explicitly.

\begin{theorem}[Theorem~\ref{prop:D-I-I-diff}]
For every $d \geq 4$ there exists a simple $d$-dimensional polytope $Q^d$ for which there is a diffeomorphism
\[
\Z_{Q^d} \cong S^3 \x S^3 \x S^{2d-2} \# (S^5 \x S^{2d-1})^{\#4} \# (S^6 \x S^{2d-2})^{\#8} \# (S^7 \x S^{2d-3})^{\#4}.
\]
\end{theorem}

The polytopes $Q^d$ belong to a larger family of simple $(p+q+r)$-dimensional polytopes $D_{p,q,r}$ with $p+q+r+4$ facets introduced
in Construction~\ref{constr:D_pqr}. For $(p,q,r)=(d-2,1,1)$ we obtain $D_{p,q,r}=Q^d$. We prove that the simplicial spheres arising in this construction
are polytopal using Gale duality (see Section~4).
For the entire family $D_{p,q,r}$ we compute the
cohomology ring $H^*(\Z_{D_{p,q,r}})$. For $q=1$ it is isomorphic to the cohomology ring of a connected sum of products of spheres with one summand of the form $S^{2p+2}\x S^3\x S^{2r+1}$. For $q>1$ the corresponding description of the cohomology ring involves a summand that is not a product of spheres.

\begin{theorem}[Theorem~\ref{prop:D_pqr-cohomology}]
    For the polytope $D_{p,q,r}$ we have the following isomorphism of cohomology rings for $q > 1$:
    \[\begin{aligned}
    H^*(\Z_D) &\cong H^*\big((S^{2p+2} \x S^{2q+1} \# S^{2p+1} \x S^{2q+2}) \x S^{2r+1} \#\\
    &\# (S^{2q+3} \x S^{2p+2r+1})^{\#2}
    \# (S^{2q+4} \x S^{2p+2r})^{\#3}   
    \# (S^{2q+5} \x S^{2p+2r-1}) \#\\
    &\# (S^{2p+1} \x S^{2q+2r+3}) 
    \# (S^{2p+2} \x S^{2q+2r+2}) 
    \# (S^{2r+4} \x S^{2p+2q}) \#\\
    &\# (S^{5} \x S^{2p+2q+2r-1})^{\#3}
    \# (S^{6} \x S^{2p+2q+2r-2})^{\#3} 
    \# (S^{7} \x S^{2p+2q+2r-3})\big),
    \end{aligned}\]
    and for $q=1$:
    \[\begin{aligned}
    H^*(\Z_D)\cong H^*\big(&
    S^{2p+2}\times S^3\times S^{2r+1}
    \#(S^5\times S^{2p+2r+1})^{\#4} \\
    &\#(S^6\times S^{2p+2r})^{\#6}
    \#(S^7\times S^{2p+2r-1})^{\#2}\\
    &\#(S^{2p+1}\times S^{2r+5})^{\#2}
    \#(S^{2p+2}\times S^{2r+4})^{\#2}
    \big).
    \end{aligned}\]
\end{theorem}

In the final section we consider the conjecture of Bosio and Meersseman~\cite[\S11, p.~115]{bo-me06} that the moment-angle manifold associated with a neighbourly polytopal sphere is diffeomorphic to a connected sum of products of spheres. For odd-dimensional neighbourly polytopal spheres this conjecture was proved in~\cite[Theorem~1.3]{gi-lo13}, and the result was extended in~\cite[Theorem~6.1]{kov-pa2} to odd-dimensional neighbourly starshaped spheres.

The situation is substantially different for even-dimensional spheres. As observed in~\cite[remark following Proposition~6.2]{kov-pa2}, additive torsion in the cohomology of the moment-angle manifold is a potential obstruction to such a diffeomorphism. In particular, such torsion occurs if the simplicial sphere contains a triangulation of the real projective plane as a full subcomplex.

In this paper we construct an example of such a sphere. 
\begin{theorem}[Theorem~\ref{thm:neighborly-starshaped}] There exists a neighbourly starshaped simplicial $4$-sphere on $12$ vertices containing two disjoint copies of the minimal triangulation of $\mathbb RP^2$ as full subcomplexes.
\end{theorem}

The construction starts with the Bier sphere of the minimal triangulation of $\mathbb RP^2$. The polytopality of this Bier sphere was recently established by Jevti\'c, Timotijevi\'c and \v{Z}ivaljevi\'c~\cite{JTZ2}.
By performing six bistellar moves and suitably perturbing the canonical fan of this sphere, we obtain the required neighbourly starshaped sphere.

Thus the extension of the Bosio--Meersseman conjecture to the class of starshaped spheres is false.

The code accompanying this paper is publicly available in~\cite{kov-code}. It includes implementations of the combinatorial constructions of Sections~3 and~4, computations of bigraded Betti numbers and selected products in the cohomology ring, and a symbolic verification of the barycentric coordinate estimates used in the proof of Proposition~\ref{prop:D_pqr-polytopality}.

This work was carried out under the supervision of Professor Taras Evgenievich Panov, to whom the author is sincerely grateful for his continued interest in this research and valuable comments.
\section{Preliminaries and notation}

Let $\K$ be a simplicial complex on $[m]=\{1, \ldots, m\}$. Unless otherwise specified, we assume that $\K$ contains the empty set $\varnothing$ and all singletons $\{i\} \ss [m]$. The dimension of a simplicial complex $\K$ is the maximum of the dimensions of its simplices.

The full subcomplex of $\K$ on the vertex set $J = \{j_1, \ldots,j_k\} \ss [m]$ is denoted by $\K_J$ or $\K_{\{j_1, \ldots, j_k\}}$.

For convenience, we write $\wh{I}$ for $[m] \sm I$.

For a simplex $\sigma\in\K$, the notation $\K\sm\sigma$ means the deletion of $\sigma$ together with all simplices containing $\sigma$, that is, $\K\sm\sigma=\K\sm\star_{\K}\sigma$.

The \emph{moment-angle complex} $\Z_\K$ associated with $\K$ is defined as follows (see~\cite[\S4.1]{BP}):
\[
\Z_\K = \underset{I \in \K}{\bigcup} \Bigl( \underset{i \in I}{\prod} D^2 \x \underset{i \notin I}{\prod} S^1 \Bigr)
\subset\prod_{i=1}^m D^2\,.
\]

We shall need the following lemma.
\begin{lemma}\label{retract}
Let $\K_J$ be a full subcomplex of a simplicial complex $\K$ on $[m]$. Then $\Z_{\K_J}$ is a retract of $\Z_\K$, and $H^*(\Z_{\K_J})$ is a subring of $H^*(\Z_\K)$.
\end{lemma}
\begin{proof}
Consider the canonical embedding $i\colon \Z_\K \hra (D^2)^m$ and let $q\colon (D^2)^m \rightarrow (D^2)^{|J|}$ be the map that omits the coordinates indexed by $[m] \sm J$. Then $r = q \circ i\colon \Z_\K \rightarrow \Z_{\K_J}$ is the desired retraction and induces a monomorphism $H^*(\Z_{\K_J})\to H^*(\Z_\K)$ in cohomology.
\end{proof}
The following result allows us to compute the cohomology rings of moment-angle complexes by combinatorial methods.
\begin{thm}[{\cite[Theorem 4.5.8]{BP}}]\label{Hochster}
There are group isomorphisms
\[
H^l(\Z_\K) \cong \underset{J \ss [m]}{\bigoplus} \wt{H}^{l - |J| - 1}(\K_J) 
\]
and a ring isomorphism $H^*(\Z_\K) \cong \underset{J \ss [m]}{\bigoplus} \widetilde{H}^*(\K_J)$, where multiplication on the right is given by the canonical maps
\[
\wt H^{k - |I| - 1}(\K_I)  \ox \wt H^{l - |J| - 1}(\K_J) \longrightarrow \wt H^{k + l - |I| - |J| - 1}(\K_{I \cup J}) \,,
\]
induced by the simplicial maps $\K_{I \cup J} \rightarrow \K_I * \K_J$ when $I \cap J = \varnothing$ and by zero otherwise.
\end{thm}

We use the notation
\[
  \H^{l, J} = \wt{H}^l(\K_J),\quad 
  \H^{*, J} = \wt{H}^*(\K_J)\quad\text{and}\quad
  \H^{l, *} = \underset{J \ss [m]}{\bigoplus} \wt{H}^l(\K_J)
\]  
for cohomology and the corresponding notation
\[
  \H_{l, J} = \wt{H}_l(\K_J),\quad 
  \H_{*, J} = \wt{H}_*(\K_J)\quad\text{and}\quad
  \H_{l, *} = \underset{J \ss [m]}{\bigoplus} \wt{H}_l(\K_J)
\]  
for homology.
The ring structure on $H^*(\Z_\K)=\H^{*,*}(\K)$ is given by the maps
\begin{equation}\label{multH}
  \H^{k,I}\ox\H^{l,J}\longrightarrow \H^{k+l+1,I\sqcup J},\qquad k,l\ge0,\; I\cap J=\varnothing.
\end{equation}
We also consider the total grading on $\H^{*,J}$, in which elements of $\H^{l,J}$ have degree $l+|J|+1$. All isomorphisms below between the groups $\H^{*,J}$ and the reduced cohomology of spheres are written with respect to the total grading.

A \emph{missing face} (or \emph{minimal nonface}) of a simplicial complex $\K$ is a subset $I\subset[m]$ such that $I$ is not a simplex of~$\K$ but every proper subset of $I$ is a simplex of~$\K$. A missing face corresponds to a full subcomplex $\K_I=\partial\Delta_I\subset\K$, where $\partial\Delta_I$ is the boundary of the simplex $\Delta_I$ on the vertex set~$I$. The simplicial cycle $\partial\Delta_I$ corresponding to the missing face $I$ represents a generator of $\mathcal H_{|I|-2,I}=\wt H_{|I|-2}(\partial\Delta_I)\cong\mathbb Z$. By the isomorphism in Theorem~\ref{Hochster}, the simplicial cycle $\partial\Delta_I$ corresponds to a nonzero class (a basis element) in $H_{2|I|-1}(\Z_\K)$.
Moreover, for each $J\subset[m]\setminus I$ the simplicial cycle $\partial\Delta_I$ represents a (possibly zero) class in $\mathcal H_{|I|-2,I\sqcup J}=\wt H_{|I|-2}(\K_{I\sqcup J})$ and hence a class in $H_{2|I|+|J|-1}(\Z_\K)$ by the isomorphism in Theorem~\ref{Hochster}. We refer to the classes in $H_*(\Z_\K)$ obtained in this way as classes \emph{corresponding to missing faces} of~$\K$.

We shall need the following elementary facts about missing faces.
\begin{prop}\label{prop:mf-combi}
    The following statements hold for any simplicial complex $\K$:
    \begin{itemize}
        \item[$a)$] Upon adjoining a simplex $\sigma \notin \K$ with $\6\sigma \ss \K$, for every $I \in \MF(\K\cup\sigma) \sm \MF(\K)$ we have $\sigma \subsetneq I$, and $\MF(\K) \sm \MF(\K\cup\sigma) = \{\sigma\}$.
        
        \item[$a')$] Deleting a simplex $\sigma \in \K$ gives $\MF(\K \sm \sigma) = \{\sigma\}\sqcup\{I\in\MF(\K)\colon \sigma\not\ss I\}$.
        
        \item[$b)$] If $\K$ is noncontractible, then for every vertex $x \in \K$ there exists $I \in \MF(\K)$ such that $x \in I$.
    \end{itemize}
\end{prop}
\begin{proof}
    We prove part $a)$. Consider $I \in \MF(\K\cup\sigma)$ with $\sigma \not\ss I$. Then for every $\tau \subsetneq I$ we have $\tau \in \K\cup\sigma$ and $\tau \neq \sigma$. Hence $\tau \in \K$ and thus $I \in \MF(\K)$. Next consider $I \in \MF(\K)$, $I \neq \sigma$. For every $\tau \subsetneq I$ we have $\tau \in \K \ss \K\cup\sigma$, while $I \notin \K$ and $I \neq \sigma$, so $I \notin \K \cup \sigma$ and consequently $I \in \MF(\K\cup\sigma)$.

    Part $a')$ follows from part $a)$ by recovering $\K$ from $L=\K\sm\sigma$, successively adjoining all simplices $\tau\in\K$ containing $\sigma$ in order of increasing dimension. At each step the new missing faces contain $\tau$ and hence $\sigma$.

    We prove part $b)$ by contradiction.
    Suppose there is a vertex $x \in \K$ that belongs to no missing face of $\K$. Then for every simplex $\sigma\in\K$ not containing $x$, the set $\sigma\cup\{x\}$ is also a simplex. Otherwise it would contain a missing face which, since $\sigma\in\K$, would necessarily contain $x$. Thus $\K=\{x\}*(\K\sm\{x\})$, that is, $\K$ is a cone and hence contractible.
\end{proof}

\begin{lemma}\label{lem:2-MF}
Let $\K$ be a simplicial complex on the vertex set $[m]$, $m \geq 3$, with exactly two missing faces $\MF(\K) = \{I_1, I_2\}$ and $I_1 \cup I_2 = [m]$. Then
\begin{itemize}
    \item [$a)$] if $I_1 \cap I_2 = \varnothing$, then $\K = \6\D_{I_1} \ast \6\D_{I_2}$ and there is a ring isomorphism
    \[
    \H^{*,*}(\K) \cong H^*(S^{2|I_1|-1} \x S^{2|I_2|-1});
    \]
    \item [$b)$] if $I_1 \cap I_2 \neq \varnothing$, then $|\K| \simeq S^{m-3}$ and there is a ring isomorphism
    \[
    \H^{*,*}(\K) \cong H^*(S^{2|I_1|-1} \vee S^{2|I_2|-1} \vee S^{2m-2}),
    \]
    and all generators of $\H^{*,*}(\K)$ arise from missing faces of $\K$ if and only if $|I_1| = m-1$ or $|I_2| = m-1$.
\end{itemize}
\end{lemma}
\begin{proof}
    In case $a)$, for all $\tau_1 \subsetneq I_1$ and $\tau_2 \subsetneq I_2$ we have $\tau_1 \cup \tau_2 \in \K$, since $I_1, I_2$ are the only missing faces of $\K$. Hence $\6\D_{I_1} \ast \6\D_{I_2} \ss \K$. By assumption $[m] = I_1 \sqcup I_2$, so for all $\sigma \in \K$ we have
    \[
    \sigma = \underbrace{(\sigma \cap I_1)}_{\tau_1} \sqcup \underbrace{(\sigma \cap I_2)}_{\tau_2}, \q \text{ whence } \sigma \in \6\D_{I_1} \ast \6\D_{I_2},
    \]
    since $\tau_1 = I_1$ or $\tau_2 = I_2$ would contradict $\sigma \in \K$. Thus the reverse inclusion $\K \ss \6\D_{I_1} \ast \6\D_{I_2}$ also holds, giving $\K = \6\D_{I_1} \ast \6\D_{I_2}$ and $\H^{*,*}(\K) \cong H^*(S^{2|I_1|-1} \x S^{2|I_2|-1})$, as required.

    In case $b)$ the complex $\K$ is obtained from $L = \6\D^{m-1}$ on $[m]$ by removing two open sets $M_r = \oname{int} \star_L I_r$, $r=1,2$. Since $L$ is a simplicial $(m-2)$-sphere, $M_1$ and $M_2$ are homeomorphic to open $(m-2)$-balls. By assumption $I_1 \cup I_2 = [m]$, so no simplex of $L$ can contain both $I_1$ and $I_2$. Hence $M_1 \cap M_2 = \varnothing$. We obtain
    \[
    \K = L \sm (M_1 \sqcup M_2) \simeq S^{m-2} \sm (pt_1 \sqcup pt_2) \simeq S^{m-3}.
    \]
    The full subcomplexes of $\K$ with nonzero reduced cohomology correspond to $I_1$, $I_2$ and $[m]$ (see~\ref{prop:mf-combi} b)). Multiplication in $\H^{*,*}(\K)$ is trivial since any two nontrivial subcomplexes intersect. This yields the desired isomorphism
    \[
    \H^{*,*}(\K) \cong H^*(S^{2|I_1|-1} \vee S^{2|I_2|-1} \vee S^{2m-2}).
    \]
    For dimensional reasons the generator of $\wt H^{m-3}(\K)$ can correspond to a missing face $I$ only if $|I|-2=m-3$, that is, $|I|=m-1$. Conversely, if, say, $|I_1|=m-1$, then $I_1$ is a maximal simplex of the sphere $L$, $M_1$ is its interior, and the cycle $\6\D_{I_1}=\6\overline{M_1}$
    generates $\wt H_{m-3}(\K)\cong\mathbb Z$.
\end{proof}
An element of $\H^{*,*}(\K)$ is called \emph{indecomposable} if its image in $\H^{*,*}(\K)/(\H^{*,*}(\K))^2$ is nonzero.
\begin{lemma}\label{lem:decomp}
    Let $\K$ be a simplicial complex on $[m]$ with $\H^{*,[m]}(\K) \cong \mb Z$. If any of the conditions
    \begin{itemize}
        \item [$a)$] $|\MF(\K)| = 1$;
        \item [$b)$] any two missing faces of $\K$ intersect;
        \item [$c)$] for some vertex $v \in \K$, every missing face containing $v$ intersects all the others,
    \end{itemize}
    holds, then the generator of $\H^{*,[m]}(\K)$ is indecomposable.
\end{lemma}
\begin{proof}
Part $a)$ is obvious.

We prove $b)$ and $c)$ by contradiction. Suppose there is a partition $J_1 \sqcup J_2 = [m]$ such that the multiplication $\H^{*,J_1} \ox \H^{*, J_2} \to \H^{*,[m]}$ is nontrivial. Then $J_1, J_2$ must each contain at least one missing face. This is impossible if any two missing faces of $\K$ intersect, proving $b)$.

In case $c)$ we may assume that $v \in J_1$. Since $\K_{J_1}$ is noncontractible, part $b)$ of Proposition~\ref{prop:mf-combi} gives $v \in I \ss J_1$ for some missing face $I$. By hypothesis $I$ intersects every other missing face of $\K$, so $J_2$ contains none and is contractible, a contradiction.
\end{proof}

\subsection{Simplicial spheres and moment-angle manifolds}

A (convex) \emph{polytope} $P$ is a bounded intersection of finitely many half-spaces in a real affine space. A \emph{facet} of a polytope $P$ is a face of codimension~$1$.

A polytope $P$ of dimension $n$ is \emph{simple} if every vertex belongs to exactly $n$ facets. Thus, if $P$ is simple, its dual $P^*$ is simplicial and its boundary $\6 P^*$ is a simplicial complex, which we denote by $\K_P$. Then $\K_P$ is the nerve of the covering of the boundary $\6 P$ by its facets. The moment-angle complex associated with $\K_P$, namely $\Z_{\K_P}$, is denoted by $\Z_P$.

The facets of $P$ correspond to the vertices of $\K_P$. We write $F_i$ for the facet of $P$ dual to the vertex $\{i\} \in \K_P$ and, for $I = \{i_1, \ldots, i_k\} \ss [m]$, set $F_I = F_{i_1} \cap \ldots \cap F_{i_k}$. Note that $F_I$ is a nonempty face of $P$ if and only if $I \in \K_P$.

A \emph{simplicial sphere} (or \emph{triangulated sphere}) is a simplicial complex $\K$ whose geometric realisation is homeomorphic to a sphere. If $P$ is a simple polytope of dimension~$n$, then its nerve complex $\K_P$ is a simplicial sphere of dimension~$n-1$.
Every simplicial sphere of dimension $n-1$ with $n\le3$ is combinatorially equivalent to the nerve complex $\K_P$ of a simple $n$-dimensional polytope~$P$. This no longer holds for $n\ge4$. We call a simplicial sphere $\K$ \textit{polytopal} if it is the nerve complex of a simple polytope, that is, if there exists $P$ such that $\K = \K_P$.

\begin{thm}[{\cite[Theorem 4.1.4, Corollary 6.2.5]{BP}}]\label{manifold}
Let $\K$ be a simplicial sphere of dimension $n - 1$ with $m$ vertices. Then $\Z_\K$ is a closed topological manifold of dimension $m+n$.
If $P$ is a simple $n$-dimensional polytope with $m$ facets, then $\Z_P$ is a smooth manifold of dimension $m+n$.
\end{thm}

The cohomology of moment-angle manifolds $\Z_\K$ associated with simplicial spheres $\K$ (or, more generally, with \emph{Gorenstein$^{*}$} complexes~$\K$) satisfies multigraded Poincar\'e duality, which, by the isomorphisms in Theorem~\ref{Hochster}, reduces to Alexander duality for subcomplexes of~$\K$~\cite[\S3.4, \S4.6]{BP}. Thus we have isomorphisms
\begin{equation}\label{aldua}
  \H^{l,J}\cong \H_{n-2-l,[m]\setminus J}.
\end{equation}
If the corresponding cohomology groups are torsion-free, multiplication defines a perfect pairing
\begin{equation}\label{aldua-mult}
  \H^{l,J}\otimes\H^{n-2-l,[m]\setminus J}\longrightarrow
  \H^{n-1,[m]}\cong\mathbb Z.
\end{equation}
In general, the pairing becomes perfect after passing to the quotients by the torsion subgroups.

By an \textit{$l$-book} we mean a simple three-dimensional polytope of type $P_l$ in~\cite[Example~6.4]{bo-me06}, obtained from a simplex by $(l-3)$ vertex cuts.

\subsection{Operations on polytopes}

We denote by $\varphi_{a,b}$ the affine function $\varphi_{a,b}(x) = \langle a, x \rangle + b$. We shall need the following elementary lemma.
\begin{lemma}\label{polytope-cut}
    Consider a convex polytope
    \[
    P = \{x \in \R^n | \langle a_i, x \rangle + b_i \geq 0, \; i = 1, \ldots, m\} = \bigcap_{i = 1}^m H_i^+, 
    \]
    where we write
    \[
    \varphi_i(x) = \langle a_i, x \rangle + b_i, \q H_i^+ = \{x \in \R^n |\; \varphi_i(x) \geq 0\}, \q H_i = \{x \in \R^n |\; \varphi_i(x) = 0\},
    \]
    and let $F = P \cap H_1$ be a facet. Denote the vertices of $F$ by $v_1, \ldots, v_{N_F}$ and the vertices of $P$ outside $F$ by $w_1, \ldots, w_N$.
    
    Suppose there is a plane $\wt{\Pi} \ss H_1$ of dimension $n-2$ cutting off from $F$ the vertices $v_1, \ldots, v_k$. That is, $\wt{\Pi}$ is given by $\{x \in H_1 | \langle a, x \rangle + b = 0 \}$ for some $a \in \R^n$, $a \parallel H_1$, with $\varphi_{a,b}(v_i) < 0$ for $i = 1, \ldots, k$ and $\varphi_{a,b}(v_i) > 0$ for $k < i \leq N_F$.
    
    Then there exists a hyperplane $\Pi$ of dimension $n-1$ such that $\wt{\Pi} = \Pi \cap H_1$ and $\Pi$ cuts off exactly the same vertices $v_1, \ldots, v_k$ from $P$.
\end{lemma}
\begin{proof}
    The hyperplane $\Pi_0 = \{x \in \R^n |\; \varphi_{a,b}(x) = 0 \}$ cuts off from $F$ exactly the same vertices as $\wt{\Pi}$, but it may cut off additional vertices of $P$ among $w_1, \ldots, w_N$. Consider
    \[
    \phi_t(x) = \varphi_{a,b}(x) + t\varphi_1(x), \q \Pi_t = \{x \in \R^n |\; \phi_t(x) = 0 \}
    \]
    and observe that for all $t$ we have $\Pi_t \cap H_1 = \{x \in H_1 |\; \varphi_{a,b}(x) = 0 \} = \wt{\Pi}$ and that for all $i = 1, \ldots, N_F$ the value $\phi_t(v_i) = \varphi_{a,b}(v_i)$ is independent of $t$ since $\varphi_1(v_i) = 0$.
    
    Set $c = \min\{\varphi_1(w_i) |\; i = 1, \ldots, N\} > 0$ and $r = \min\{\varphi_{a,b}(w_i) |\; i = 1, \ldots, N\}$. Then there exists $t_0 > 0$ such that $r + t_0c > 0$. Hence $\phi_{t_0}(w_i) \geq r + t_0c > 0$ for all $i = 1, \ldots, N$, so $\Pi = \Pi_{t_0}$ is the desired hyperplane.
\end{proof}

We shall also use the notion of an $(s, k)$-truncation introduced by V.\,M.~Buchstaber and N.\,Yu.~Erokhovets in~\cite[Definition 2.11.1]{BE}. In a simple three-dimensional polytope $P$ one can cut off $0 \leq s \leq k-2$ consecutive edges of a $k$-gonal face $F$. We shall also speak of $(s, k)$-truncations of simple four-dimensional polytopes. For a given $P^4$ we perform an $(s,k)$-truncation of one of its three-dimensional facets $F^3$ and extend it to $P$ by Lemma~\ref{polytope-cut}.

We shall need the following definitions.
\begin{opr}[{\cite[Definition 2.7.1]{BP}}]
Let $I \in \K$ be a nonempty simplex of a simplicial complex $\K$. The \textit{stellar subdivision} of $\K$ at $I$ is obtained by replacing the star of $I$ by the cone over its boundary:
\[
\operatorname{ss}_{I}\K = \langle\K \sm \star_{\K}I \rangle \cup (\operatorname{cone} \6 \star_{\K}I).
\]
If \(\dim I = 0\), then $\operatorname{ss}_{I}\K = \K$. Otherwise the complex $\operatorname{ss}_{I}\K$ acquires an additional vertex (the cone point) whose link is $\6 \star_{\K}I$.

Let $\K$ be a simplicial sphere of dimension $d$. Suppose that $I \in \K$ is a $(d - j)$-face such that the simplicial complex $\link_{\K}I$ is the boundary of a $j$-simplex $J$ which is not a face of $\K$. Then the operation $\bmv_{I}$ on $\K$ defined by
\[
\bmv_{I}\K = \big(\K \sm (I \ast \6 J) \big) \cup (\6 I \ast J)
\]
is called a \textit{bistellar $j$-move}.
\end{opr}
Since $I \ast \6 J = \star_{\K}I$ and $\6 I \ast J = \star_{\wt{\K}}J$, where $\wt{\K} = \bmv_{I}\K$, a bistellar $j$-move is the composition of a stellar subdivision at $I$ and the inverse of a stellar subdivision at $J$, which explains the terminology.
This combinatorial operation on a simplicial sphere need not preserve polytopality. The geometric realisability of the resulting sphere requires a separate argument.
Finding general conditions under which bistellar moves preserve polytopality is an interesting and nontrivial problem in its own right, which we do not address here.
We establish the polytopality of the spheres obtained by bistellar moves in Section~4 separately, using the criterion in~\cite[Theorem~8.3]{pa-25}.

Let $P$ be a simple polytope with facets $F_1, \ldots, F_m$ and let $\K$ be its nerve complex on $[m]$. Truncating the face $F_{i_1} \cap \ldots \cap F_{i_k}$ of $P$ corresponds to the stellar subdivision of $\K$ at $I = \{i_1, \ldots, i_k\}$ (see~\cite[Proposition 2.7.4]{BP}).
Similarly, let $I \in \K$ and $\link_\K{I} = \6J$. If the bistellar move $\bmv_{I}\K$ can be realised geometrically for $P$, it corresponds to truncating the face $F_I = \bigcap_{i \in I} F_i$ to create a new facet $F_{m+1}$ ($F_{m+1}\cong \D^{|I|-1}\x\D^{|J|-1}$) and then removing $F_{m+1}$ to create the face $F_J$.

\section{A family of four-dimensional simple polytopes}
%
%
In this section we construct an infinite family of simple four-dimensional polytopes whose nerve complexes have exactly two missing edges with no common vertex. By a joint result of the author and T.\,E.~Panov~\cite[Theorem~4.2]{kov-pa2}, the moment-angle manifold of each such polytope is diffeomorphic to a connected sum of products of spheres with one summand being a product of three spheres.

Our starting point is the four-dimensional polytope with eight facets introduced by Fan, Chen, Ma and Wang~\cite{FCMW} (see also Iriye~\cite{iriy18}). Until now this was the only known polytope satisfying condition~c) of that theorem. We denote this polytope by $P_0$ and its nerve complex by $\K_0$.

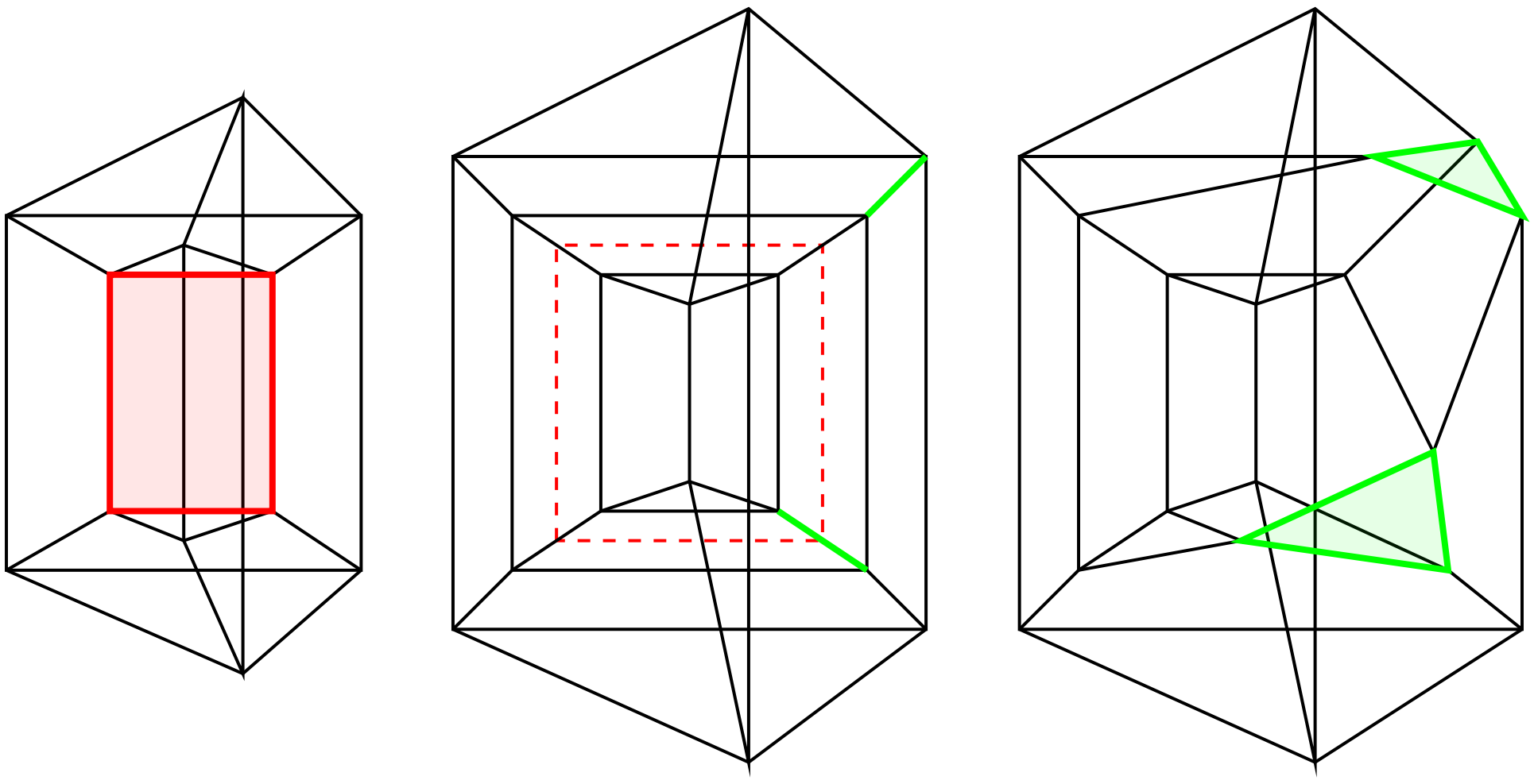
\begin{figure}[htbp]
    \centering
    \tikzset{every picture/.style={line width=0.75pt, x=1pt,y=1pt,scale=0.7, baseline=(current bounding box.center)}}

\begin{tikzpicture}

\coordinate (A) at (0,0);      
\coordinate (B) at (0,120);     
\coordinate (C) at (120,120);   
\coordinate (D) at (120,0);    

\coordinate (E) at (35,20);     
\coordinate (F) at (35,100);    
\coordinate (G) at (90,100);    
\coordinate (H) at (90,20);     

\coordinate (I) at (80,160);    
\coordinate (J) at (80,-35);     
\coordinate (K) at (60,110);    
\coordinate (L) at (60,10);     

\draw (A) -- (B) -- (C) -- (D) -- cycle;
\draw (C) -- (I) -- (B);
\draw (D) -- (J) -- (A);
\draw (J) -- (I) -- (K) -- (L) -- cycle;
\draw (A) -- (E) -- (L) -- (H) -- (D);
\draw (B) -- (F) -- (K) -- (G) -- (C);
\filldraw [red, fill=red, fill opacity=0.1, line width=1.5pt] (E) -- (F) -- (G) -- (H) -- cycle;

\end{tikzpicture}
\hfill
\begin{tikzpicture}

\coordinate (A) at (0,0);       
\coordinate (B) at (0,160);      
\coordinate (C) at (160,160);    
\coordinate (D) at (160,0);     

\coordinate (E) at (50,40);      
\coordinate (F) at (50,120);     
\coordinate (G) at (110,120);    
\coordinate (H) at (110,40);     

\coordinate (I) at (20,20);      
\coordinate (J) at (20,140);     
\coordinate (K) at (140,140);    
\coordinate (L) at (140,20);     

\coordinate (M) at (35,30);      
\coordinate (N) at (35,130);     
\coordinate (O) at (125,130);    
\coordinate (P) at (125,30);     

\coordinate (Q) at (100,210);    
\coordinate (R) at (100,-45);     

\coordinate (S) at (80,110);     
\coordinate (T) at (80,50);     

\draw (A) -- (B) -- (C) -- (D) -- cycle;
\draw (E) -- (F) -- (G) -- (H) -- cycle;
\draw (I) -- (J) -- (K) -- (L) -- cycle;
\draw [red, dashed] (M) -- (N) -- (O) -- (P) -- cycle;
\draw (B) -- (Q) -- (C);
\draw (A) -- (R) -- (D);
\draw (A) -- (I) -- (E) -- (T) -- (H) -- (L) -- (D);
\draw (B) -- (J) -- (F) -- (S) -- (G) -- (K) -- (C);
\draw (R) -- (Q) -- (S) -- (T) -- cycle;
\draw [green, line width=1.5pt] (C) -- (K);
\draw [green, line width=1.5pt] (H) -- (L);
\end{tikzpicture}
\hfill
\begin{tikzpicture}

\coordinate (A) at (0,0);     
\coordinate (B) at (0,160);     
\coordinate (C1) at (120,160);  
\coordinate (C2) at (170,140);  
\coordinate (C3) at (155,165);   
\coordinate (D) at (170,0);   

\coordinate (E) at (50,40);    
\coordinate (F) at (50,120);    
\coordinate (G) at (110,120);    
\coordinate (H) at (110,40);     

\coordinate (I) at (20,20);      
\coordinate (J) at (20,140);    
\coordinate (K) at (140,140);    
\coordinate (L1) at (140,60);     
\coordinate (L2) at (75,30);     
\coordinate (L3) at (145,20);     

\coordinate (Q) at (100,210);    
\coordinate (R) at (100,-45);     

\coordinate (S) at (80,110);     
\coordinate (T) at (80,50);     

\draw (C2) -- (D) -- (A) -- (B) -- (C1);
\draw (L2) -- (E) -- (F) -- (G) -- (L1) -- (C2);
\draw (L2) -- (I) -- (J) -- (C1);
\draw (B) -- (Q) -- (C3);
\draw (A) -- (R) -- (D);
\draw (A) -- (I) -- (E) -- (T) -- (L3) -- (D);
\draw (B) -- (J) -- (F) -- (S) -- (G) -- (C3);
\draw (R) -- (Q) -- (S) -- (T) -- cycle;
\draw [green, fill=green, fill opacity=0.1, line width=1.5pt] (C1) -- (C2) -- (C3) -- cycle;
\draw [green, fill=green, fill opacity=0.1, line width=1.5pt] (L1) -- (L2) -- (L3) -- cycle;
\end{tikzpicture}
    \caption{Obtaining $P_0$ from $\D^2 \x I^2$.}
    \label{fig:poly-P0}
\end{figure}

Note that $P_0$ is obtained from $\D^2 \x I^2$ by truncating a two-dimensional face and then performing two bistellar moves (see Fig.~\ref{fig:poly-P0}). Dually, the complex $\K_0$ is obtained from the join of the boundaries of a triangle and a square $\6 \{1, 2, 4\} \ast \6\{5,6\} \ast \6\{7,8\}$ by subdividing the edge $\{4, 7\}$ to create the vertex $3$ and then performing two bistellar moves, $\bmv{\{2,3,6\}}$ with link $\6\{4,7\}$ and $\bmv{\{2,4,5\}}$ with link $\6\{3,8\}$ (see Fig.~\ref{fig:complex-K0}).

This description of $P_0$ suggests two natural ways of obtaining new examples. In this section we successively increase
the number of facets while preserving the desired property of the nerve complex. In Section~4 we return to the construction of $P_0$ itself and generalise it by replacing the factors in the product $\D^2\x I^2$ by simplices of arbitrary dimensions.

\begin{figure}[htbp]
    \centering
    \tikzset{every picture/.style={line width=0.75pt, x=1pt,y=1pt,scale=0.7, baseline=(current bounding box.center)}}

\begin{tikzpicture}

\coordinate (A) at (0,100);  
\coordinate (B) at (140,100); 
\coordinate (C) at (85,50); 
\coordinate (D) at (70,160);  
\coordinate (E) at (65,85);    
\coordinate (F) at (80,-10);  

\draw (A) -- (B) -- (C) -- cycle;    
\draw (D) -- (E) -- (F) -- (C) -- cycle;   
\draw (A) -- (D) -- (B) -- (F) -- cycle;  
\draw[red, line width=1.5pt] (E) -- (C);    
\draw (A) -- (E) -- (B);    

\begin{scope}[every node/.style={font=\tiny, inner sep=1pt}]
\node[left] at (A) {1};
\node[right] at (B) {2};
\node[below left] at (C) {4};
\node[above left] at (D) {5};
\node[below left] at (E) {7};
\node[below right] at (F) {6};
\end{scope}

\end{tikzpicture}
\hfill
\begin{tikzpicture}

\coordinate (A) at (0,100);    
\coordinate (B) at (140,100);   
\coordinate (C) at (95,50);   
\coordinate (D) at (70,160); 
\coordinate (E) at (60,90);  
\coordinate (F) at (80,-10);
\coordinate (G) at (75,75);

\draw (A) -- (B) -- (C) -- cycle;    
\draw (A) -- (G) -- (B) -- (E) -- cycle;
\draw (D) -- (G) -- (F);
\draw (C) -- (G) -- (E);
\draw (D) -- (E) -- (F) -- (C) -- cycle;   
\draw (A) -- (D) -- (B) -- (F) -- cycle;  

\filldraw [green, fill=green, fill opacity=0.1] (G) -- (B) -- (F) -- cycle;
\filldraw [green, fill=green, fill opacity=0.1] (C) -- (B) -- (D) -- cycle;

\filldraw[red] (G) circle (2pt);

\begin{scope}[every node/.style={font=\tiny, inner sep=1pt}]
\node[left] at (A) {1};
\node[right] at (B) {2};
\node[below left] at (C) {4};
\node[above left] at (D) {5};
\node[below left] at (E) {7};
\node[below right] at (F) {6};
\node[below left] at (G) {3};
\end{scope}

\end{tikzpicture}
\hfill
\begin{tikzpicture}

\coordinate (A) at (0,100);    
\coordinate (B) at (140,100);   
\coordinate (C) at (65,40);   
\coordinate (D) at (80,160); 
\coordinate (E) at (100,90);  
\coordinate (F) at (80,-10);
\coordinate (G) at (80,75);
\coordinate (H) at (130,185);

\draw (D) -- (G) -- (F) -- (C) -- cycle;
\draw[green, line width=1.5pt] (E) -- (C);
\draw (A) -- (B) -- (C) -- cycle;    
\draw (A) -- (G) -- (B) -- (E) -- cycle;
\draw (D) -- (E) -- (F);
\draw (C) -- (G) -- (E);
\draw (A) -- (D) -- (B) -- (F) -- cycle;  
\draw[pattern=vertical lines, pattern color=gray] (B) -- (G) -- (C) -- (D) -- cycle;
\draw[green, line width=1.5pt] (G) -- (H);
\draw[pattern=horizontal lines, pattern color=gray] (B) -- (G) -- (C);
\draw[pattern=vertical lines, pattern color=gray] (B) -- (C) -- (F);
\fill[gray, fill opacity=0.2] (A) -- (D) -- (G) -- (F);

\begin{scope}[every node/.style={font=\tiny, inner sep=1pt}]
\node[left] at (A) {1};
\node[right] at (B) {2};
\node[below left] at (C) {4};
\node[above left] at (D) {5};
\node[above right] at (E) {7};
\node[below right] at (F) {6};
\node[below left] at (G) {3};
\node[above right] at (H) {8};
\end{scope}

\end{tikzpicture}
    \caption{Obtaining $\K_0$ from $\6\D^2 \ast \6I^2$.}
    \label{fig:complex-K0}
\end{figure}

We now give an inductive construction of polytopes $P_r$ with $m=8+r$ facets, $r > 0$, and their nerve complexes $\K_r$. We start with the polytope $P_0$ and the complex $\K_0$ described above, which give the example for $r=0$.
    
\begin{constr}\label{constr:P_n}
    Step 1 (Base case $r=1$).
    Note that $\link_{\K_0}\{1, 3,7\} = \6\{5, 6\}$.
    Consider $F_1$, the facet of $P_0$ corresponding to the vertex $1$ of $\K_0$. Note that $\link_{\K_0}{\{1,5\}}$ is the cycle $C\{7,3,4,8,2\}$ and that $F_{1,5}$ is a pentagonal two-dimensional face meeting every facet of $P_0$ except $F_6$. Perform a $(3,5)$-truncation of $F_{1,5}$ by cutting off the edges corresponding to the simplices $\{1,5,3\}$, $\{1,5,4\}$ and $\{1,5,7\}$ of $\K_0$. This adds to $P_0$ a facet $F_{i_1}$ (a $6$-book). The link of the edge $\{i_1,5\}$ is now the cycle $C\{7,3,4,8,1,2\}$, and the link of $\{1, 3,7\}$ is $\6\{i_1, 6\}$. All facet adjacencies of $P_0$ are preserved, and $F_{i_1}$, like $F_{1,5}$, is adjacent to every facet of $P_0$ except $F_6$. To remedy this, perform the bistellar move $\bmv{\{1,3,7\}}$ with link $\6\{6, i_1\}$. This gives $P_1$ and $\K_1$ (see Figs.~\ref{fig:poly-P1} and~\ref{fig:complex-K1}), where $\K_1$ has the following properties:
    \begin{enumerate}
        \item The missing edges of $\K_1$ are precisely $\{5,6\}, \{7,8\}$.
        \item $\link_{\K_1}{\{i_1,5\}}$ is the cycle $C\{7,3,4,8,1,2\}$.
        \item $\link_{\K_1}\{i_1, 3,7\} = \6\{5, 6\}$.
    \end{enumerate}
\begin{figure}[htbp]
    \centering
    \tikzset{every picture/.style={line width=0.75pt, x=1pt,y=1pt,scale=0.65, baseline=(current bounding box.center)}}

\begin{tikzpicture}

\coordinate (A) at (0,0);     
\coordinate (B) at (0,160);     
\coordinate (C1) at (120,160);  
\coordinate (C2) at (170,140);  
\coordinate (C3) at (155,165);   
\coordinate (D) at (170,0);   

\coordinate (E) at (50,40);    
\coordinate (F) at (50,120);    
\coordinate (G) at (110,120);    
\coordinate (H) at (110,40);     

\coordinate (I) at (20,20);      
\coordinate (J) at (20,140);    
\coordinate (K) at (140,140);    
\coordinate (L1) at (140,60);     
\coordinate (L2) at (75,30);     
\coordinate (L3) at (145,20);     

\coordinate (Q) at (100,210);    
\coordinate (R) at (100,-45);     

\coordinate (S) at (80,110);     
\coordinate (T) at (80,50);     

\draw (C2) -- (D) -- (A) -- (B) -- (C1) -- cycle;
\draw (F) -- (G) -- (L1) -- (L2) -- (E);
\draw[green] (F) -- (E);
\draw (L2) -- (I) -- (J) -- (C1);
\draw (B) -- (Q) -- (C3) -- (C1);
\draw (A) -- (R) -- (D);
\draw (A) -- (I) -- (E) -- (T) -- (L3) -- (D);
\draw[red, line width=1.5pt] (B) -- (J) -- (F) -- (S); 
\draw (S) -- (G) -- (C3) -- (C2) -- (L1) -- (L3) -- (L2);
\draw (R) -- (Q) -- (S) -- (T) -- cycle;

\fill [fill=red, fill opacity=0.1] (B) -- (Q) -- (S) -- (F) -- (J) -- cycle;
\fill [fill=gray, fill opacity=0.1] (A) -- (R) -- (T) -- (E) -- (I) -- cycle;
\fill [fill=green, fill opacity=0.1] (A) -- (I) -- (E) -- (T) -- (R) -- (Q) -- (S) -- (F) -- (J) -- (B) -- cycle;

\end{tikzpicture}
\hfill
\begin{tikzpicture}

\coordinate (A) at (0,0);     
\coordinate (B) at (0,160);    
\coordinate (B1) at (0,140);     
\coordinate (B2) at (10,180);     
\coordinate (B3) at (17,160);    
\coordinate (C1) at (120,160);  
\coordinate (C2) at (170,140);  
\coordinate (C3) at (155,165);   
\coordinate (D) at (170,0);   

\coordinate (E) at (50,40);    
\coordinate (F) at (50,120);   
\coordinate (F1) at (50,100);   
\coordinate (F2) at (65,120);    
\coordinate (G) at (110,120);    
\coordinate (H) at (110,40);     

\coordinate (I) at (20,20);      
\coordinate (J) at (20,140);    
\coordinate (J1) at (20,120);     
\coordinate (J2) at (35,140);    
\coordinate (K) at (140,140);    
\coordinate (L1) at (140,60);     
\coordinate (L2) at (75,30);     
\coordinate (L3) at (145,20);     

\coordinate (Q) at (100,210);    
\coordinate (R) at (100,-45);     

\coordinate (S) at (80,110);     
\coordinate (S1) at (80,100);     
\coordinate (S2) at (85,125);     
\coordinate (S3) at (90,110);     
\coordinate (T) at (80,50);     

\draw (B3) -- (C1) -- (C2) -- (D) -- (A) -- (B1);
\draw (F2) -- (G) -- (L1) -- (L2) -- (E);
\draw[green, line width=1.5pt] (E) -- (F1);
\draw (L2) -- (I) -- (J1) ;
\draw (B2) -- (Q) -- (C3) -- (C1) -- (J2);
\draw (A) -- (R) -- (D);
\draw (A) -- (I) -- (E) -- (T) -- (L3) -- (D);
\draw[red] (B) -- (J) -- (F) -- (S); 
\draw (S3) -- (G) -- (C3) -- (C2) -- (L1) -- (L3) -- (L2);
\draw (S1) -- (T) -- (R) -- (Q) -- (S2);

\draw[blue] (S2) -- (S3) -- (F2) -- (J2) -- (B3) -- (B2);
\filldraw[blue, fill=blue, fill opacity=0.1] (S2) -- (S3) -- (S1) -- (F1) -- (J1) -- (B1) -- (B2) -- cycle;
\draw[blue] (S2) -- (S1);
\draw[blue] (B1) -- (B3);
\draw[blue] (F1) -- (F2);
\draw[blue] (J1) -- (J2);

\end{tikzpicture}
\hfill
\begin{tikzpicture}

\coordinate (A) at (0,0);     
\coordinate (B) at (0,160);    
\coordinate (B1) at (0,140);     
\coordinate (B2) at (10,180);     
\coordinate (B3) at (17,160);    
\coordinate (C1) at (120,160);  
\coordinate (C2) at (170,140);  
\coordinate (C3) at (155,165);   
\coordinate (D) at (170,0);   

\coordinate (E) at (50,40);    
\coordinate (E1) at (40,35);    
\coordinate (E2) at (55,37);    
\coordinate (E3) at (65,45);    
\coordinate (F) at (50,100);    
\coordinate (F1) at (65,120);    
\coordinate (G) at (110,120);    
\coordinate (H) at (110,40);     

\coordinate (I) at (20,20);      
\coordinate (J) at (20,140);    
\coordinate (J1) at (20,70);     
\coordinate (J2) at (35,140);    
\coordinate (K) at (140,140);    
\coordinate (L1) at (140,60);     
\coordinate (L2) at (75,30);     
\coordinate (L3) at (145,20);     

\coordinate (Q) at (100,210);    
\coordinate (R) at (100,-45);     

\coordinate (S) at (80,110);     
\coordinate (S1) at (80,75);     
\coordinate (S2) at (85,125);     
\coordinate (S3) at (90,110);     
\coordinate (T) at (80,50);     

\draw (B3) -- (C1) -- (C2) -- (D) -- (A) -- (B1);
\draw (F1) -- (G) -- (L1) -- (L2) -- (E2);
\draw[green] (E) -- (F);
\draw (L2) -- (I) -- (J1) ;
\draw (B2) -- (Q) -- (C3) -- (C1) -- (J2);
\draw (A) -- (R) -- (D);
\draw (A) -- (I) -- (E1);
\draw (E3) -- (T) -- (L3) -- (D);
\draw (S3) -- (G) -- (C3) -- (C2) -- (L1) -- (L3) -- (L2);
\draw (S1) -- (T) -- (R) -- (Q) -- (S2);

\fill[fill=blue, fill opacity=0.1] (B2) -- (S2) -- (S3) -- (S1) -- (E3) -- (E2) -- (E1) -- (J1) -- (B1) -- cycle;
\draw[blue] (B2) -- (S2) -- (S3) -- (F1) -- (J2) -- (B3) -- cycle;
\draw[blue] (S2) -- (S1) -- (E3);
\draw[blue] (E1) -- (J1) -- (B1) -- (B2);
\draw[blue] (S3) -- (S1);
\draw[blue] (B1) -- (B3);
\draw[blue] (E2) -- (F1);
\draw[green, line width=1.5pt, miter limit=5] (E1) -- (E2) -- (E3) -- cycle;
\draw[blue] (J1) -- (J2);

\end{tikzpicture}
    \caption{Obtaining $P_1$ from $P_0$}
    \label{fig:poly-P1}
\end{figure}
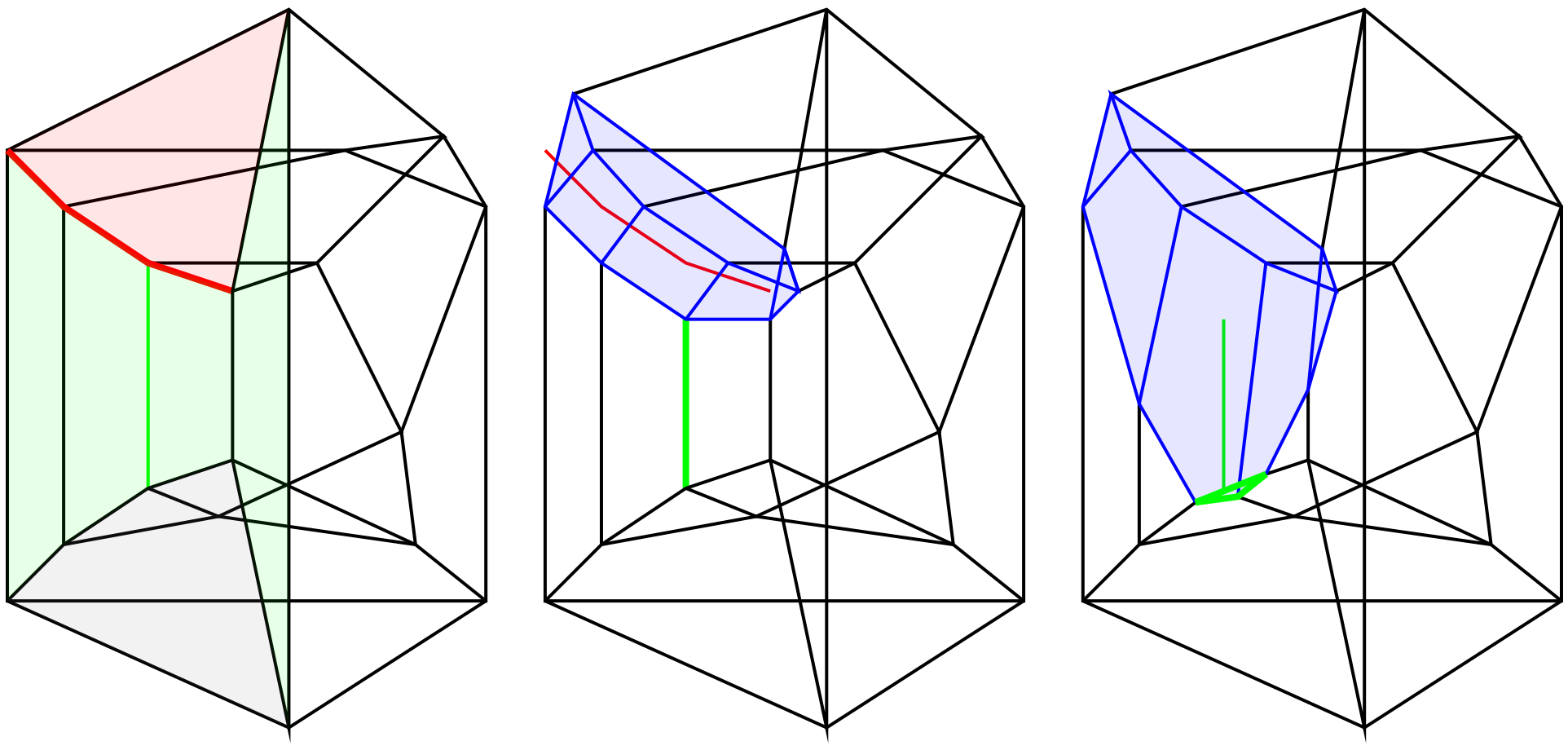

\begin{figure}[htbp]
    \centering
    \tikzset{every picture/.style={line width=0.75pt, x=1pt,y=1pt,scale=0.7, baseline=(current bounding box.center)}}

\begin{tikzpicture}

\coordinate (A) at (0,100);    
\coordinate (B) at (140,100);   
\coordinate (C) at (65,40);   
\coordinate (D) at (80,160); 
\coordinate (E) at (100,90);  
\coordinate (F) at (80,-10);
\coordinate (G) at (80,75);
\coordinate (H) at (130,185);

\draw (A) -- (B) -- (C) -- cycle;    
\draw (A) -- (G) -- (B) -- (E) -- cycle;
\draw (D) -- (G) -- (F);
\draw (G) -- (H);
\draw (C) -- (G) -- (E) -- cycle;
\draw (D) -- (E) -- (F) -- (C) -- cycle;
\draw (D) -- (B) -- (F) -- (A);  
\draw[red, line width=1.5pt] (A) -- (D);  
\fill [fill=red, fill opacity=0.1] (A) -- (C) -- (D);
\fill [fill=red, fill opacity=0.1] (A) -- (G) -- (D);
\fill [fill=red, fill opacity=0.1] (A) -- (E) -- (D);

\begin{scope}[every node/.style={font=\tiny, inner sep=1pt}]
\node[left] at (A) {1};
\node[right] at (B) {2};
\node[below left] at (C) {4};
\node[above] at (D) {5};
\node[above right] at (E) {7};
\node[below right] at (F) {6};
\node[above left, yshift=2pt] at (G) {3};
\node[above right] at (H) {8};
\end{scope}

\end{tikzpicture}
\hfill
\begin{tikzpicture}

\coordinate (A) at (0,100);    
\coordinate (B) at (140,100);   
\coordinate (C) at (65,40);   
\coordinate (D) at (80,160); 
\coordinate (E) at (100,90);  
\coordinate (F) at (80,-10);
\coordinate (G) at (80,75);
\coordinate (H) at (130,185);
\coordinate (H1) at (0,145);
\coordinate (I) at (25,110);


\draw (A) -- (B) -- (C) -- cycle;    
\draw (G) -- (B) -- (E) -- cycle;
\draw (C) -- (G) -- (E) -- cycle;

\filldraw [green, fill=green, fill opacity=0.1, line width=1.5pt, miter limit = 5] (A) -- (G) -- (E) -- cycle;

\draw[blue!70, line width=1.5pt] (I) -- (E);
\draw[blue!70, line width=1.5pt] (C) -- (I) -- (G);
\draw[blue!70, line width=1.5pt] (A) -- (I) -- (B);
\draw[blue!70, line width=1.5pt] (D) -- (I) -- (H1);

\draw (D) -- (E) -- (F) -- (C) -- cycle;
\draw (D) -- (B) -- (F) -- (A) -- cycle;  
\draw (D) -- (G) -- (F);
\draw (G) -- (H);

\filldraw[blue] (I) circle (2pt);

\begin{scope}[every node/.style={font=\tiny, inner sep=1pt}]
\node[left] at (A) {1};
\node[right] at (B) {2};
\node[below left] at (C) {4};
\node[above] at (D) {5};
\node[above right] at (E) {7};
\node[below right] at (F) {6};
\node[below left, xshift=-1pt] at (G) {3};
\node[above right] at (H) {8};
\node[above left] at (H1) {8};
\node[right, yshift=3pt, xshift=5pt] at (I) {$i_1$};
\end{scope}

\end{tikzpicture}
\hfill
\begin{tikzpicture}

\coordinate (A) at (0,100);    
\coordinate (B) at (140,100);   
\coordinate (C) at (65,40);   
\coordinate (D) at (80,160); 
\coordinate (E) at (100,90);  
\coordinate (F) at (80,-10);
\coordinate (G) at (80,75);
\coordinate (H) at (130,185);
\coordinate (H1) at (0,145);
\coordinate (I) at (25,110);

\draw (A) -- (B) -- (E) -- cycle;    
\draw[green, line width=1.5pt] (I) -- (F);
\draw (C) -- (B) -- (G) -- (A) -- cycle;
\draw (D) -- (G) -- (F);
\draw (C) -- (G) -- (E) -- cycle;
\draw (D) -- (E) -- (F) -- (C) -- cycle;
\draw (D) -- (B) -- (F) -- (A) -- cycle;  

\draw (G) -- (H);
\draw (I) -- (E);
\draw (C) -- (I) -- (G);
\draw (A) -- (I) -- (B);
\draw (D) -- (I) -- (H1);

\begin{scope}[every node/.style={font=\tiny, inner sep=1pt}]
\node[left] at (A) {1};
\node[right] at (B) {2};
\node[below left] at (C) {4};
\node[above] at (D) {5};
\node[above right] at (E) {7};
\node[below right] at (F) {6};
\node[below left, xshift=-1pt] at (G) {3};
\node[above right] at (H) {8};
\node[above left] at (H1) {8};
\node[right, yshift=3pt, xshift=5pt] at (I) {$i_1$};
\end{scope}

\end{tikzpicture}
    \caption{Obtaining $\K_1$ from $\K_0$ by dual operations.}
    \label{fig:complex-K1}
\end{figure}
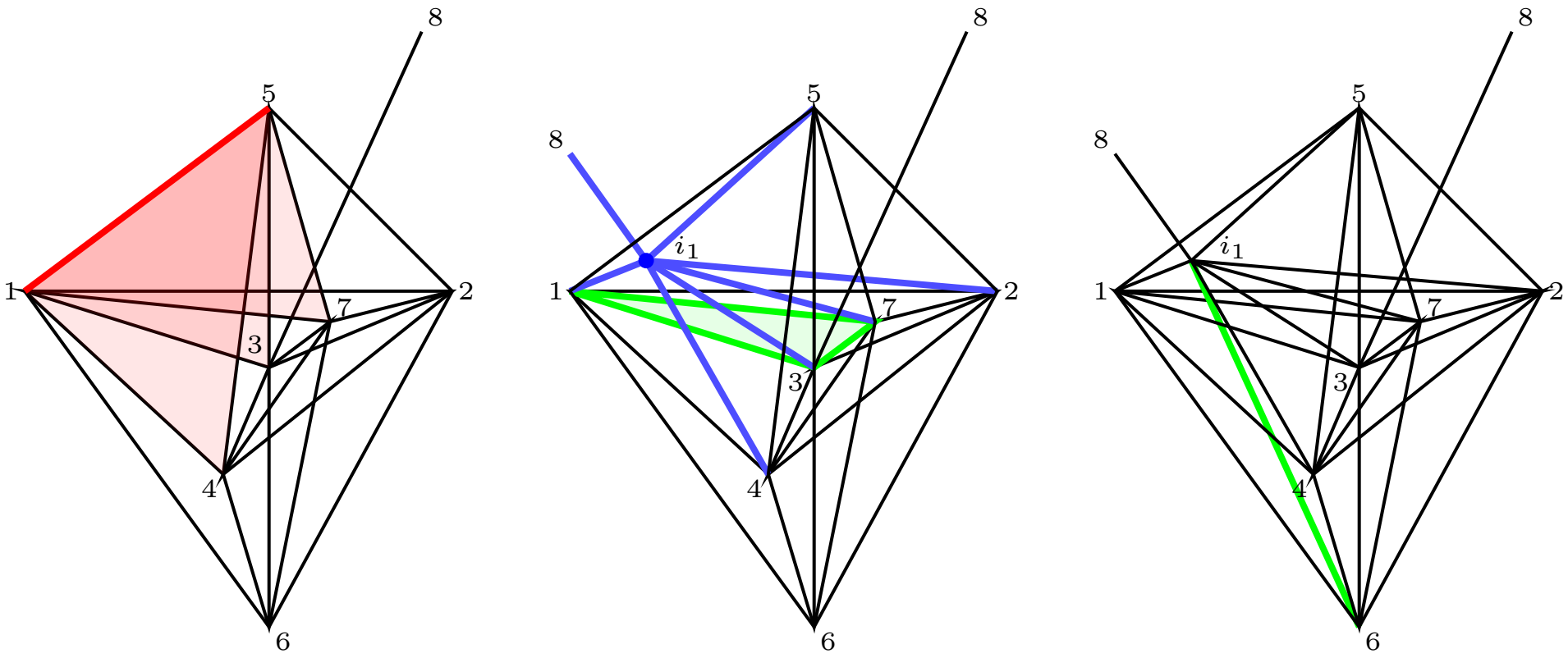

    \textit{Induction hypothesis}. Suppose we have constructed $P_r$ with $(r+8)$ facets and $\K_r$ on the vertex set $\{1, 2, \ldots, 8, i_1, \ldots, i_r\}$, where $\K_r$ has the following properties:
    \begin{enumerate}
        \item The missing edges of $\K_r$ are precisely $\{5,6\}, \{7,8\}$.
        \item $\link_{\K_r}{\{i_r,5\}}$ is the cycle $C\{7,3,4,8,1,i_1, \ldots,i_{r-1}, 2\}$.
        \item $\link_{\K_r}\{i_r, 3,7\} = \6\{5, 6\}$.
    \end{enumerate}
    Step $(r+1)$. 
    Consider $F_{i_r}$, the facet of $P_r$ corresponding to the vertex $i_r$ of $\K_r$. Note that $F_{i_r,5}$ is a $(5+r)$-gonal two-dimensional face meeting every facet of $P_r$ except $F_6$. Perform a $(3+r,5+r)$-truncation of the face $F_{i_r,5}$ by cutting off the edges corresponding to the simplices $\{i_r,5,3\}$, $\{i_r,5,4\}$, $\{i_r,5,7\}$, $\{i_r,5,8\}$, $\{i_r,5,1\}$, $\{i_r,5,i_1\}, \ldots, \{i_r,5,i_{r-2}\}$ of $\K_r$ (that is, we cut off the edges corresponding to all vertices of the cycle $C\{7,3,4,8,1,i_1, \ldots,i_{r-1}, 2\}$ except $i_{r-1}$ and $2$). For $r=1$ we set $i_0 = 1$ and cut off the edges $\{i_r,5,3\}$, $\{i_r,5,4\}$, $\{i_r,5,7\}$, $\{i_r,5,8\}$, respectively. This adds to $P_r$ a facet $F_{i_{r+1}}$ (a $(6+r)$-book). The link of the edge $\{i_{r+1},5\}$ is now the cycle $C\{7,3,4,8,1,i_1, \ldots, i_r, 2\}$, and the link of $\{i_r,3,7\}$ is $\6\{i_{r+1}, 6\}$. All facet adjacencies of $P_r$ are preserved, and the new facet $F_{i_{r+1}}$, like $F_{i_r,5}$, is adjacent to every facet of $P_r$ except $F_6$. To remedy this, perform the bistellar move $\bmv{\{i_r,3,7\}}$ with link $\6\{6, i_{r+1}\}$. This gives $P_{r+1}$ and $\K_{r+1}$ (see Figs.~\ref{fig:poly-P2} and~\ref{fig:complex-K2}), where $\K_{r+1}$ has the following properties:
    \begin{enumerate}
        \item The missing edges of $\K_{r+1}$ are precisely $\{5,6\}, \{7,8\}$.
        \item $\link_{\K_{r+1}}{\{i_{r+1},5\}}$ is the cycle $C\{7,3,4,8,1,i_1, \ldots, i_r,2\}$.
        \item $\link_{\K_{r+1}}\{i_{r+1}, 3,7\} = \6\{5, 6\}$.
    \end{enumerate}

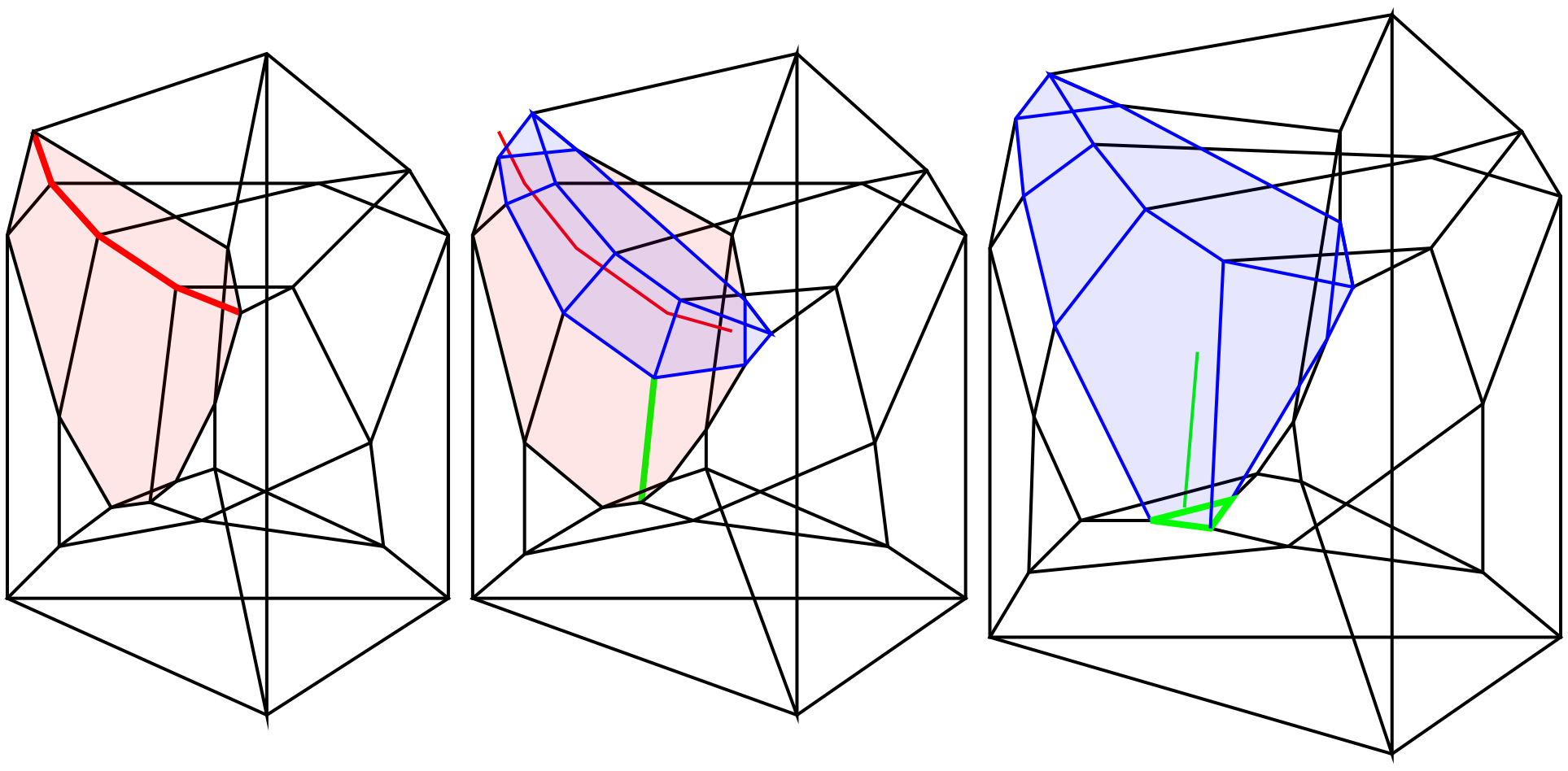
\begin{figure}[htbp]
    \centering
    \tikzset{every picture/.style={line width=0.75pt, x=1pt,y=1pt,scale=0.6, baseline=(current bounding box.center)}}

\begin{tikzpicture}

\coordinate (A) at (0,0);     
\coordinate (B) at (0,160);    
\coordinate (B1) at (0,140);     
\coordinate (B2) at (10,180);     
\coordinate (B3) at (17,160);    
\coordinate (C1) at (120,160);  
\coordinate (C2) at (170,140);  
\coordinate (C3) at (155,165);   
\coordinate (D) at (170,0);   

\coordinate (E) at (50,40);    
\coordinate (E1) at (40,35);    
\coordinate (E2) at (55,37);    
\coordinate (E3) at (65,45);    
\coordinate (F) at (50,100);    
\coordinate (F1) at (65,120);    
\coordinate (G) at (110,120);    
\coordinate (H) at (110,40);     

\coordinate (I) at (20,20);      
\coordinate (J) at (20,140);    
\coordinate (J1) at (20,70);     
\coordinate (J2) at (35,140);     
\coordinate (L1) at (140,60);     
\coordinate (L2) at (75,30);     
\coordinate (L3) at (145,20);     

\coordinate (Q) at (100,210);    
\coordinate (R) at (100,-45);     

\coordinate (S) at (80,110);     
\coordinate (S1) at (80,75);     
\coordinate (S2) at (85,135);     
\coordinate (S3) at (90,110);     
\coordinate (T) at (80,50);     

\draw (B3) -- (C1) -- (C2) -- (D) -- (A) -- (B1) -- cycle;
\draw (F1) -- (G) -- (L1) -- (L2) -- (E2) -- cycle;
\draw (B2) -- (Q) -- (C3) -- (G) -- (S3);
\draw (C1) -- (J2) -- (J1) -- (I) -- (L2);
\draw (C1) -- (C3) -- (C2) -- (L1) -- (L3) -- (L2);
\draw (A) -- (I) -- (E1) -- (E3) -- (T) -- (L3) -- (D) -- (R) -- cycle;
\draw (S1) -- (T) -- (R) -- (Q) -- (S2) -- cycle;

\draw[red, line width=1.5pt] (S3) -- (F1) -- (J2) -- (B3) -- (B2);
\filldraw[fill=red, fill opacity=0.1] (J1) -- (B1) -- (B2) -- (S2) -- (S3) -- (S1) -- (E3) -- (E2) -- (E1) -- cycle;

\end{tikzpicture}
\hfill
\begin{tikzpicture}

\coordinate (A) at (-10,0);     
\coordinate (B) at (0,160);    
\coordinate (B1) at (-10,140);     
\coordinate (B2) at (0,180);     
\coordinate (B3) at (10,160);     
\coordinate (B4) at (13,187);     
\coordinate (B5) at (0,170);      
\coordinate (B6) at (30,173);    
\coordinate (B7) at (22,160);     
\coordinate (B8) at (3,152);     
\coordinate (C1) at (140,160);  
\coordinate (C2) at (180,140);  
\coordinate (C3) at (165,165);   
\coordinate (D) at (180,0);   

\coordinate (E) at (50,40);    
\coordinate (E1) at (40,35);    
\coordinate (E2) at (55,37);    
\coordinate (E3) at (65,45);    
\coordinate (F) at (50,100);    
\coordinate (F1) at (65,110);    
\coordinate (F2) at (70,115);    
\coordinate (F3) at (60,85);    
\coordinate (G) at (130,120);    
\coordinate (H) at (110,40);     

\coordinate (I) at (10,17);      
\coordinate (J1) at (10,60);    
\coordinate (J2) at (30,135);     
\coordinate (J3) at (45,133);    
\coordinate (J4) at (25,110);      
\coordinate (L1) at (145,60);     
\coordinate (L2) at (75,30);     
\coordinate (L3) at (150,20);     

\coordinate (Q) at (115,210);    
\coordinate (R) at (115,-45);     

\coordinate (S) at (80,110);     
\coordinate (S1) at (80,65);   
\coordinate (S2) at (90,140);    
\coordinate (S3) at (90,103);  
\coordinate (S4) at (105,102);  
\coordinate (S5) at (95,115);  
\coordinate (S6) at (95,90);  
\coordinate (T) at (80,50);     

\draw (B7) -- (C1) -- (C2) -- (D) -- (A) -- (B1) -- (B8);
\draw (F2) -- (G) -- (L1) -- (L2) -- (E2);
\draw[green, line width=1.5pt] (E2) -- (F3);
\draw (B4) -- (Q) -- (C3) -- (G) -- (S4);
\draw (J4) -- (J1) -- (I) -- (L2);
\draw (C1) -- (J3);
\draw (C1) -- (C3) -- (C2) -- (L1) -- (L3) -- (L2);
\draw (A) -- (I) -- (E1) -- (E3) -- (T) -- (L3) -- (D) -- (R) -- cycle;
\draw (S1) -- (T) -- (R) -- (Q) -- (S2) -- cycle;

\draw[red] (S3) -- (F1) -- (J2) -- (B3) -- (B2);
\fill[fill=red, fill opacity=0.1] (B6) -- (S2) -- (S5) -- (S6) -- (S1) -- (E3) -- (E2) -- (E1) -- (J1) -- (B1) -- (B5);
\draw (S6) -- (S1) -- (E3) -- (E2) -- (E1) -- (J1) -- (B1) -- (B5);
\draw (B6) -- (S2) -- (S5);

\draw[blue] (B6) -- (B4) -- (B7) -- (J3) -- (F2) -- (S4) -- (S5) -- cycle;
\filldraw[blue, fill=blue, fill opacity=0.1] (B6) -- (B4) -- (B5) -- (B8) -- (J4) -- (F3) -- (S6) -- (S4) -- (S5);
\draw[blue] (S5) -- (S6);
\draw[blue] (B5) -- (B6);
\draw[blue] (B7) -- (B8);
\draw[blue] (J3) -- (J4);
\draw[blue] (F3) -- (F2);

\end{tikzpicture}
\hfill
\begin{tikzpicture}

\coordinate (A) at (-10,-30);     
\coordinate (B) at (0,160);    
\coordinate (B1) at (-10,120);     
\coordinate (B4) at (13,187);     
\coordinate (B5) at (0,170);      
\coordinate (B6) at (40,175);    
\coordinate (B7) at (30,160);     
\coordinate (B8) at (3,140);     
\coordinate (C1) at (160,155);  
\coordinate (C2) at (210,140);  
\coordinate (C3) at (195,165);   
\coordinate (D) at (210,-30);   

\coordinate (E) at (50,40);    
\coordinate (E1) at (25,15);    
\coordinate (E2) at (65,20);    
\coordinate (E3) at (93,33);    
\coordinate (E4) at (52,15);    
\coordinate (E5) at (75,12);    
\coordinate (E6) at (83,23);     
\coordinate (F2) at (80,115);    
\coordinate (F3) at (70,80);    
\coordinate (G) at (160,120);    

\coordinate (I) at (5,-5);      
\coordinate (J1) at (7,55);     
\coordinate (J3) at (50,135);    
\coordinate (J4) at (15,90);      
\coordinate (L1) at (180,60);     
\coordinate (L2) at (105,5);     
\coordinate (L3) at (180,-5);     

\coordinate (Q) at (145,210);    
\coordinate (R) at (145,-75);     

\coordinate (S1) at (107,53);   
\coordinate (S2) at (125,165);    
\coordinate (S4) at (130,105);  
\coordinate (S5) at (125,130);  
\coordinate (S6) at (120,85);  
\coordinate (T) at (110,30);     

\draw (B7) -- (C1) -- (C2) -- (D) -- (A) -- (B1) -- (B8);
\draw (F2) -- (G) -- (L1) -- (L2) -- (E5);
\draw[green] (E2) -- (F3);
\draw (B4) -- (Q) -- (C3) -- (G) -- (S4);
\draw (J4) -- (J1) -- (I) -- (L2);
\draw (C1) -- (J3);
\draw (C1) -- (C3) -- (C2) -- (L1) -- (L3) -- (L2);
\draw (A) -- (I) -- (E1) -- (E3) -- (T) -- (L3) -- (D) -- (R) -- cycle;
\draw (S1) -- (T) -- (R) -- (Q) -- (S2) -- cycle;

\draw (S6) -- (S1) -- (E3) -- (E6) -- (E5) -- (E4) -- (E1) -- (J1) -- (B1) -- (B5);
\draw (B6) -- (S2) -- (S5);

\fill[fill=blue, fill opacity=0.1] (B6) -- (B4) -- (B5) -- (B8) -- (J4) -- (E4) -- (E5) -- (E6) -- (S6) -- (S4) -- (S5) -- cycle;
\draw[blue] (B6) -- (B4) -- (B7) -- (J3) -- (F2) -- (S4) -- (S5) -- cycle;
\draw[blue] (B6) -- (B4) -- (B5) -- (B8) -- (J4) -- (E4);
\draw[blue] (E6) -- (S6) -- (S4) -- (S5);
\draw[green, line width=1.5pt, miter limit=5] (E6) -- (E5) -- (E4) -- cycle;
\draw[blue] (S5) -- (S6);
\draw[blue] (B5) -- (B6);
\draw[blue] (B7) -- (B8);
\draw[blue] (J3) -- (J4);
\draw[blue] (E5) -- (F2);

\end{tikzpicture}
    \caption{Obtaining $P_2$ from $P_1$}
    \label{fig:poly-P2}
\end{figure}

\begin{figure}[htbp]
    \centering
    \tikzset{every picture/.style={line width=0.75pt, x=1pt,y=1pt,scale=0.65, baseline=(current bounding box.center)}}

\begin{tikzpicture}

\coordinate (A) at (0,100);    
\coordinate (B) at (140,100);   
\coordinate (C) at (70,35);   
\coordinate (D) at (80,160); 
\coordinate (E) at (100,90);  
\coordinate (F) at (80,-10);
\coordinate (G) at (80,75);
\coordinate (H) at (130,185);
\coordinate (H1) at (-10,175);
\coordinate (H2) at (65,195);
\coordinate (I) at (15,125);

\draw (A) -- (B) -- (E) -- cycle;    
\draw (C) -- (B) -- (G) -- (A) -- cycle;
\draw (D) -- (G) -- (F);
\draw (C) -- (G) -- (E) -- cycle;
\draw (D) -- (E) -- (F) -- (C) -- cycle;
\draw (D) -- (B) -- (F) -- (A) -- cycle;  

\draw (F) -- (I) -- (G);
\draw (C) -- (I) -- (E);
\draw (A) -- (I) -- (B);
\fill[fill=red, fill opacity=0.1] (I) -- (E) -- (D);
\fill[fill=red, fill opacity=0.1] (I) -- (G) -- (D);
\fill[fill=red, fill opacity=0.1] (I) -- (C) -- (D);
\filldraw[fill=red, fill opacity=0.1] (H1) -- (I) -- (D) -- (H2);
\draw[red, line width=1.5pt] (D) -- (I);

\begin{scope}[every node/.style={font=\tiny, inner sep=1pt}]
\node[left] at (A) {1};
\node[right] at (B) {2};
\node[below left] at (C) {4};
\node[above right] at (D) {5};
\node[above right] at (E) {7};
\node[below right] at (F) {6};
\node[below left] at (G) {3};
\node[above right] at (H2) {8};
\node[above left] at (H1) {8};
\node[above, yshift=3pt, xshift=3pt] at (I) {$i_1$};
\end{scope}

\end{tikzpicture}
\hfill
\begin{tikzpicture}


\coordinate (A) at (0,100);    
\coordinate (B) at (140,100);   
\coordinate (C) at (70,35);   
\coordinate (D) at (80,160); 
\coordinate (E) at (100,90);  
\coordinate (F) at (80,-10);
\coordinate (G) at (80,75);
\coordinate (H) at (130,185);
\coordinate (H1) at (-15,175);
\coordinate (H2) at (15,205);
\coordinate (H3) at (80,205);
\coordinate (I) at (15,125);
\coordinate (I1) at (25,165);

\draw (A) -- (B) -- (E) -- cycle;    
\draw (C) -- (B) -- (G) -- (A) -- cycle;
\filldraw [green, fill=green, fill opacity=0.1, line width=1.5pt, miter limit=5] (I) -- (G) -- (E) -- cycle;
\draw (E) -- (C) -- (G);
\draw (D) -- (B) -- (F) -- (A) -- cycle;  
\draw (D) -- (I) -- (A);
\draw[blue!70, line width=1.5pt, miter limit=5] (B) -- (I1) -- (A);
\draw[blue!70, line width=1.5pt, miter limit=5] (E) -- (I1) -- (G);
\draw[blue!70, line width=1.5pt, miter limit=5] (H2) -- (I1) -- (C);
\draw[blue!70, line width=1.5pt, miter limit=5] (I) -- (I1) -- (D);
\draw (D) -- (E) -- (F) -- (C) -- cycle;

\draw (H3) -- (D) -- (G) -- (F);
\draw (H1) -- (I) -- (B);
\draw (F) -- (I) -- (C);

\filldraw[blue] (I1) circle (2pt);

\begin{scope}[every node/.style={font=\tiny, inner sep=1pt}]
\node[left] at (A) {1};
\node[right] at (B) {2};
\node[below left] at (C) {4};
\node[above left] at (D) {5};
\node[above right] at (E) {7};
\node[below right] at (F) {6};
\node[below left] at (G) {3};
\node[above right] at (H3) {8};
\node[above right] at (H2) {8};
\node[above left] at (H1) {8};
\node[left, yshift=2pt, xshift=-3pt] at (I) {$i_1$};
\node[left] at (I1) {$i_2$};
\end{scope}

\end{tikzpicture}
\hfill
\begin{tikzpicture}

\coordinate (A) at (0,100);    
\coordinate (B) at (140,100);   
\coordinate (C) at (70,35);   
\coordinate (D) at (80,160); 
\coordinate (E) at (100,90);  
\coordinate (F) at (80,-10);
\coordinate (G) at (80,75);
\coordinate (H) at (130,185);
\coordinate (H1) at (-15,175);
\coordinate (H2) at (15,205);
\coordinate (H3) at (80,205);
\coordinate (I) at (15,125);
\coordinate (I1) at (25,165);
\coordinate (I2) at (32,205);

\draw (A) -- (B) -- (E) -- cycle;   
\draw (D) -- (B) -- (F) -- (A) -- cycle;  

\draw (A) -- (I) -- (B);
\draw (H3) -- (D) -- (I) -- (H1);
\draw (I) -- (E);
\draw[green, line width=1.5pt] (I1) -- (F);
\draw (C) -- (B) -- (G) -- (A) -- cycle;
\draw (D) -- (E) -- (F) -- (C) -- cycle;
\draw (E) -- (G) -- (I);
\draw (F) -- (I) -- (C);
\draw (D) -- (G) -- (F);
\draw (E) -- (C) -- (G);

\draw (H2) -- (I1) -- (C);
\draw (B) -- (I1) -- (A);
\draw (E) -- (I1) -- (G);
\draw (I) -- (I1) -- (D);

\draw[red, dashed] (A) parabola (I2);

\begin{scope}[every node/.style={font=\tiny, inner sep=1pt}]
\node[left] at (A) {1};
\node[right] at (B) {2};
\node[below left] at (C) {4};
\node[above left] at (D) {5};
\node[above right] at (E) {7};
\node[below right] at (F) {6};
\node[below left] at (G) {3};
\node[above right] at (H3) {8};
\node[above right] at (H2) {8};
\node[above left] at (H1) {8};
\node[left, yshift=2pt, xshift=-3pt] at (I) {$i_1$};
\node[left] at (I1) {$i_2$};
\end{scope}

\end{tikzpicture}
    \caption{Obtaining $\K_2$ from $\K_1$ by dual operations. The red dashed line indicates the moment curve.}
    \label{fig:complex-K2}
\end{figure}
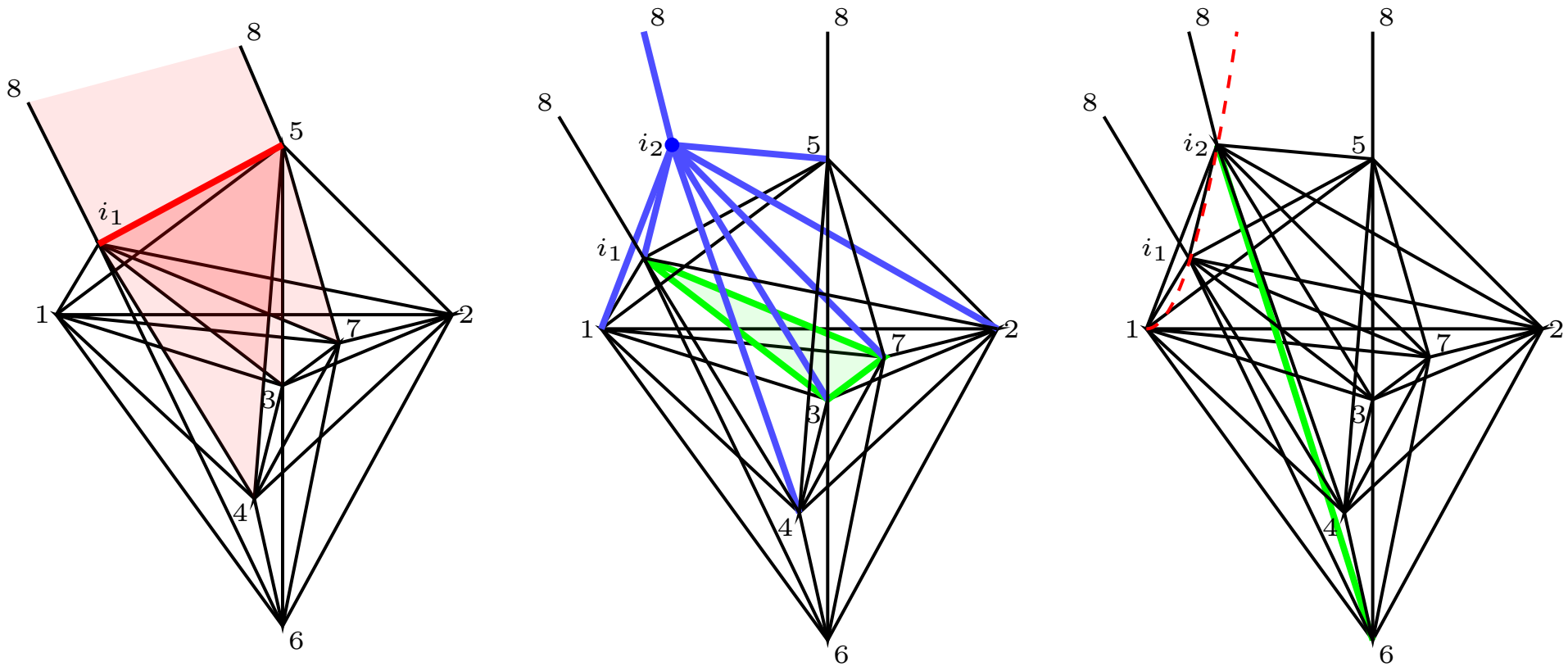
    This completes the induction step and the construction of the family $P_r$.

    \textbf{Combinatorial description of the step.} Set $i_0=1$ and, for $r\ge0$, let $\Pi_r$ denote the path $2,7,3,4,8,i_0,i_1,\ldots,i_{r-1}$ (for $r=0$, the path $2,7,3,4,8$). Let $L_r=\{i_r,5\}\ast\Pi_r\subset\K_r$ denote the $3$-ball obtained by gluing together the simplices $\{i_r,5,u,w\}$, where $u,w$ are adjacent vertices of the path $\Pi_r$ (these simplices correspond precisely to the vertices of the two-dimensional face $F_{i_r,5}$ cut off by the truncation). Then
    \[
    \K_{r+1}=\bmv{\{i_r,3,7\}}\big((\K_r\sm \oname{int} L_r)\cup\operatorname{cone}_{i_{r+1}}\6 L_r\big),
    \]
    where the bistellar move has link $\6\{6,i_{r+1}\}$.
\end{constr}

\begin{prop}\label{prop:polytopality-P_n}
    The simplicial spheres $\K_r$ of Construction~\ref{constr:P_n} are polytopal. That is, the $P_r$ are indeed simple convex polytopes.
\end{prop}
\begin{proof}
    The composition of the truncation and the bistellar move in Construction~\ref{constr:P_n} amounts to simultaneously cutting off, in the facet $F_{i_r}$, the edges corresponding to the simplices $\{i_r,5,v\}$, where $v$ ranges over the interior vertices of the path $\Pi_r$, and the edge corresponding to the simplex $\{i_r,3,7\}$. By Lemma~\ref{polytope-cut} this cut extends to $P_r$.

    We show that these edges of $F_{i_r}$ can be cut off. The cases $r=0$ and $r>0$ differ substantially and will be treated separately.

    First consider $r=0$. We use the realisation of $P_0 = D_{2,1,1}$ from Construction~\ref{constr:D_pqr} corresponding to the matrix $\Gamma$ and the vector $\delta_\varepsilon$ in the proof of Proposition~\ref{prop:D_pqr-polytopality}. Set $\varepsilon=1/10$ and identify the vertices of the nerve complexes according to the labelling
\[
    (a_0,a_1,a_2,b_0,b_1,c_0,c_1,x)
    =(4,2,1,7,8,6,5,3).
\]
    Recall that for a polytope
\[
    P=\{x\in\R^n\mid
    \langle a_i,x\rangle+b_i\geq0,\;i=1,\ldots,m\}
\]
    the image of the affine embedding
\[
    P\longrightarrow\R^m,\qquad
    x\longmapsto
    (\langle a_1,x\rangle+b_1,\ldots,
    \langle a_m,x\rangle+b_m)
\]
is given by $\Gamma y=\delta$, $y_i\geq0$, where $\Gamma$ is the matrix of the configuration Gale dual to the configuration of normals $A = (a_1,\ldots,a_m)$ and $\delta=\Gamma b$ (see~\cite[\S8]{pa-25}).
Thus the image of $P_0$ under this embedding is given in $\R^8$ by $y_i\geq0$ and
\[
\begin{aligned}
    \sum_{i=1}^{8}y_i&=1,\\
    40y_1+43y_2+80y_4&=\frac{7328}{1175},\\
    -y_2+20y_7+10y_8&=\frac{304}{235},\\
    11y_5+10y_6&=\frac{9196}{1175}.
\end{aligned}
\]
The facet $F_i$ is defined by $y_i=0$.

Denote by $v_{ijkl}$ the vertex
$F_i\cap F_j\cap F_k\cap F_l$.
In the facet $F_1$ we need to cut off the set of vertices $V_+=\{v_{1257},v_{1357},v_{1345},v_{1458},v_{1367}\}$.
Consider the affine function
\[
    L(y)=60y_2-240y_7-29y_5+12.
\]
Direct substitution of the coordinates of the vertices of the facet $F_1$ gives
\[
    \min_{v\in V_+}L(v)=\frac{32}{1175}>0,
    \qquad
    \max_{v\in V(F_1)\sm V_+}L(v)
    =-\frac{1264}{50525}<0,
\]
where $V(F_1)$ is the vertex set of $F_1$. Thus the plane $L=0$ in the affine hull of $F_1$ makes the required cut, which extends by Lemma~\ref{polytope-cut} to the entire polytope $P_0$.
    This proves the geometric realisability of the first step of the construction.
    
    Now let $r \geq 1$. The facet $F_{i_r}$ is an $(r+5)$-book with a vertex cut off (giving rise to the two-dimensional face $F_{i_r, 6}$).
    Indeed, at the preceding step the $(r+2,r+4)$-truncation produces a $(r+5)$-book, and the subsequent bistellar move corresponds to cutting off one of its vertices.
    We label the vertices of the facet $F_{i_r}$ as follows. The upper base (the two-dimensional face $F_{i_r, 5}$) has vertices $A$, $A_1, \ldots, A_{r+4}$, the triangular face created by the cut (the two-dimensional face $F_{i_r, 6}$) has vertices $C_1, C_2, C_3$, and the lower base (the two-dimensional face $F_{i_r,i_{r-1}}$, where $i_0 = 1$)
    has vertices $A$, $B_1$, $C_1$, $C_3$, $B_3, \ldots, B_{r+3}$, $A_{r+4}$. Denote the truncated vertex by $B_2$. Figure~\ref{fig:n-book} illustrates the case $r = 1$. We need to cut off the vertices $A_1, A_2, \ldots, A_{r+4}$ and $C_2$. Draw the plane $\Pi'$ through the three points $A, A_{r+4}, M_1$, where $M_1$ is the midpoint of the edge $B_2 C_2$. It cuts off the vertices $A_1, \ldots, A_{r+3}$ and $C_2$ and passes through $AA_{r+4}$ (labelled in Fig.~\ref{fig:n-book} by $A$, $X_1$, $X_2$, $X'_2$, $X_3, \ldots, X_{r+3}$, $A_{r+4}$). Rotate $\Pi'$ slightly about the axis $MM_1$, where $M$ is the midpoint of the edge $AA_{r+4}$, so that the new plane $\Pi$ (labelled in Fig.~\ref{fig:n-book} by $Y$, $Y_1$, $Y_2$, $Y'_2$, $Y_3, \ldots, Y_{r+3}$, $Y_{r+4}$, $M$) cuts off the same vertices $A_1, \ldots, A_{r+3}$ and $C_2$ as well as $A_{r+4}$, leaving $A$ intact. 
    This is the required cut.

    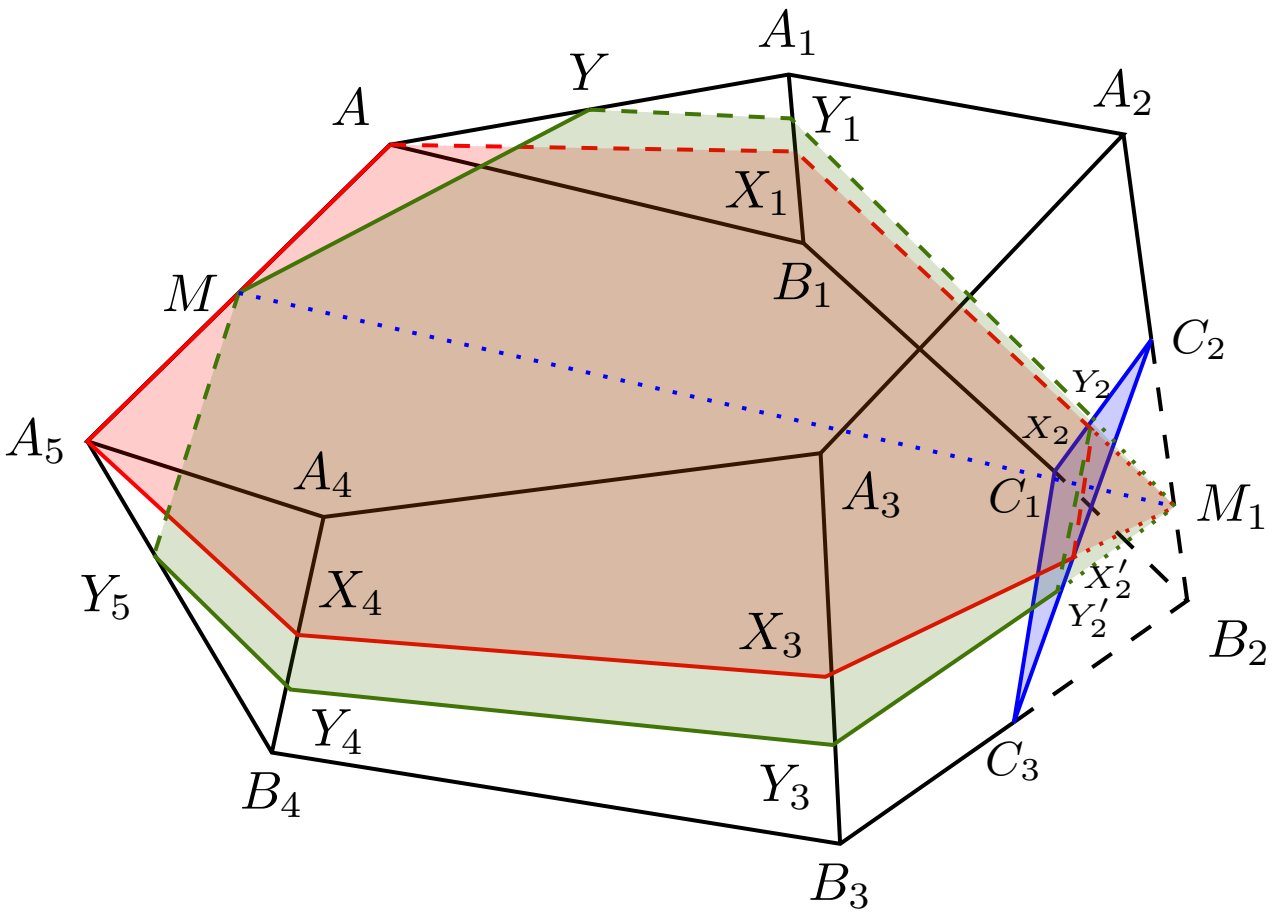
\begin{figure}[htbp]
    \centering
    \tikzset{every picture/.style={line width=0.75pt, x=0.75pt, y=0.75pt, scale=1, baseline=(current bounding box.center)}}

\begin{tikzpicture}[yscale=-1, xscale=1]

\coordinate (A)   at (110.0, 35.3);   
\coordinate (A1)  at (210.0, 17.7);   
\coordinate (A2)  at (294.0, 32.7);   
\coordinate (A3)  at (218.0, 112.7);  
\coordinate (A4)  at (93.3, 128.7);   
\coordinate (A5)  at (34.0, 109.7);   
\coordinate (B1)  at (213.7, 60);     
\coordinate (B2)  at (310.0, 149.7);  
\coordinate (B3)  at (222.9, 210.7);  
\coordinate (B4)  at (80.3, 187.8);   
\coordinate (C1)  at (276.7, 117.3);  
\coordinate (C2)  at (301.0, 84.2);   
\coordinate (C3)  at (266.5, 180.2);  
\coordinate (M)   at (72.0, 72.5);    
\coordinate (M1)  at (307.0, 126.1);  
\coordinate (X1)  at (211.8, 37.0);   
\coordinate (X2)  at (286.2, 106.9);  
\coordinate (X2') at (281.4, 138.9);  
\coordinate (X3)  at (219.2, 168.8);  
\coordinate (X4)  at (86.8, 158.3);   
\coordinate (Y)   at (160.0, 26.5);   
\coordinate (Y1)  at (210.5, 28.7);   
\coordinate (Y2)  at (286.2, 103.8);  
\coordinate (Y2') at (277.4, 147.3);  
\coordinate (Y3)  at (221.1, 185.9);  
\coordinate (Y4)  at (85, 172);       
\coordinate (Y5)  at (50.7, 138.3);   

\draw (C3) -- (B3) -- (B4) -- (A5) -- (A) -- (B1) -- (C1);
\draw (A) -- (A1) -- (A2) --  (A3) -- (A4) -- (A5) -- cycle;
\draw [dash pattern={on 4.5pt off 4.5pt}] (C3) -- (B2) -- (C1);
\draw [dash pattern={on 4.5pt off 4.5pt}] (B2) -- (C2);
\draw (B4) -- (A4);
\draw (B3) -- (A3);
\draw (C2) -- (A2);
\draw (B1) -- (A1);

\draw [blue, fill=blue, fill opacity=0.2, miter limit=5] (C1) -- (C3) -- (C2) -- cycle;

\draw [red, dashed] (A) -- (X1) -- (X2) -- (X2');
\draw [red] (X2') -- (X3) -- (X4) -- (A5) -- (A);
\draw [red, dotted] (X2') -- (M1) -- (X2);
\fill [fill=red, fill opacity=0.2] (A) -- (X1) -- (M1) -- (X3) -- (X4) -- (A5) -- cycle;

\draw [color={rgb, 255:red, 65; green, 117; blue, 5}] (M) -- (Y);
\draw [color={rgb, 255:red, 65; green, 117; blue, 5}, dashed] (M) -- (Y5);
\draw [color={rgb, 255:red, 65; green, 117; blue, 5}] (Y5) -- (Y4) -- (Y3) -- (Y2');
\draw [color={rgb, 255:red, 65; green, 117; blue, 5}, dashed] (Y) -- (Y1) -- (Y2) -- (Y2');
\draw [color={rgb, 255:red, 65; green, 117; blue, 5}, dotted] (Y2) -- (M1) -- (Y2');
\fill [color={rgb, 255:red, 65; green, 117; blue, 5}, fill opacity=0.2] (M) -- (Y) -- (Y1) -- (M1) -- (Y3) -- (Y4) -- (Y5) -- cycle;

\draw [blue, dash pattern={on 0.84pt off 2.51pt}] (M) -- (M1);

\node[above left] at (A)  {$A$};
\node[above]      at (A1)  {$A_1$};
\node[above]      at (A2)  {$A_2$};
\node[below right] at (A3) {$A_3$};
\node[above]      at (A4)  {$A_4$};
\node[left]       at (A5)  {$A_5$};

\node[below]      at (B1)  {$B_1$};
\node[below right] at (B2)  {$B_2$};
\node[below]      at (B3)  {$B_3$};
\node[below]      at (B4)  {$B_4$};

\node[left, font=\small, yshift=-5pt, xshift=2pt]       at (C1)  {$C_1$};
\node[right, font=\small]      at (C2)  {$C_2$};
\node[below, font=\small]      at (C3)  {$C_3$};

\node[below left, xshift=3pt]       at (X1)  {$X_1$};
\node[left, font=\tiny] at (X2)  {$X_2$};
\node[right, font=\tiny, yshift=-4pt, xshift=-2pt] at (X2')  {$X_2'$};
\node[above left]       at (X3)  {$X_3$};
\node[above right]      at (X4)  {$X_4$};

\node[above]            at (Y)  {$Y$};
\node[right]            at (Y1)  {$Y_1$};
\node[above, font=\tiny]            at (Y2) {$Y_2$};
\node[right, font=\tiny, yshift=-5pt, xshift=-2pt]            at (Y2')  {$Y_2'$};
\node[below left]       at (Y3)  {$Y_3$};
\node[below right]      at (Y4)  {$Y_4$};
\node[below left]       at (Y5)  {$Y_5$};

\node[left]       at (M)  {$M$};
\node[right]      at (M1) {$M_1$};

\end{tikzpicture}
    \caption{Cutting off vertices of $F_{i_r}$.}
    \label{fig:n-book}
    \end{figure}
%
%
%
%
\end{proof}
\begin{rem}
    The geometric realisability of the first step of Construction~\ref{constr:P_n} can also be established in another way if we allow some freedom in choosing the edges to be cut off.

    The facet $F_1$ is combinatorially equivalent to a pentagonal prism. By a projective transformation we may assume that its bases are parallel. Their corresponding sides are then parallel as well. Label the vertices of the bases in cyclic order by $A_1,\ldots,A_5$ and $B_1,\ldots,B_5$, respectively, so that $A_iB_i$ are the lateral edges of the prism.

    In the lower base draw a line parallel to the diagonal $B_2B_4$ separating the vertex $B_3$ from all the other vertices of the base. Since corresponding sides of the bases are parallel, we can, after slightly changing the direction of this line if necessary, draw a parallel line in the upper base separating $A_1$ or $A_5$ from the other vertices. The plane through these lines cuts off the edges $A_3B_3$, $A_2A_3$, $A_3A_4$ and one of the edges $A_1A_2$, $A_4A_5$.

    With a suitable labelling of the vertices of the prism, these two cuts correspond to the paths
    \[
        \Pi_0=(2,7,3,4,8)
        \qquad\text{and}\qquad
        \Pi'_0=(4,3,7,2,8).
    \]
    The first case gives Construction~\ref{constr:P_n}. In the second case we proceed analogously, replacing the path $\Pi_r$ by
    \[
        (4,3,7,2,8,i_0,i_1,\ldots,i_{r-1}),
        \qquad r\geq1.
    \]
\end{rem}

\begin{thm}\label{4-polytope-serie}
For every $m\geq 8$ there exists a simple four-dimensional polytope $P$ with $m$ facets such that
\[
\Z_P\cong M_1\#\cdots\# M_k,
\]
where each $M_i$ is a product of spheres and one summand is a product of three spheres.
\end{thm}
\begin{proof}
The polytopes $P_r$ of Construction~\ref{constr:P_n} satisfy the hypothesis of~\cite[Theorem~4.2]{kov-pa2} for all $r \geq 0$, since the missing edges of $\K_r$ are precisely $\{5,6\}, \{7,8\}$. 
Proposition~\ref{prop:polytopality-P_n} establishes the polytopality of the spheres $\K_r$.
\end{proof}

\section{Examples of simple polytopes in arbitrary dimension}
In the preceding section we constructed a family of simple four-dimensional polytopes whose moment-angle manifolds are diffeomorphic to connected sums of products of spheres with one summand having three factors. In this section we consider a more general construction depending on three parameters $p,q,r$ and study the associated moment-angle manifolds.
The idea is to preserve a particular combinatorial configuration of missing faces while replacing the simplex boundaries in $\6\D^2*\6\D^1*\6\D^1$ by boundaries of higher-dimensional simplices.

The main result of this section is the construction of a family of simple polytopes $D_{p,q,r}$ of arbitrary dimension and an explicit description of the
cohomology ring $H^*(\Z_{D_{p,q,r}})$ (Theorem~\ref{prop:D_pqr-cohomology}).
The cases $q=1$ and $q>1$ turn out to be fundamentally different.
For $q=1$ the ring $H^*(\Z_{D_{p,q,r}})$ is isomorphic to the cohomology ring of a connected sum
of products of spheres in which exactly one summand,
$S^{2p+2}\x S^3\x S^{2r+1}$, is a product of three spheres
and the others are products of two spheres. For $q>1$ one of the summands
is the manifold
$\big((S^{2p+2}\x S^{2q+1})\#(S^{2p+1}\x S^{2q+2})\big)\x S^{2r+1}$. Thus for $q>1$ the manifold
$\Z_{D_{p,q,r}}$ is not diffeomorphic to a connected sum of products of spheres.

At the end of the section we consider the special case $q=r=1$ of this construction. It yields a family of polytopes $Q^d$, where $d=p+2$ (for $d=4$ we recover the polytope $P_0$ of~\cite{FCMW}). For this family we prove that the associated moment-angle manifolds are diffeomorphic to connected sums of products of spheres 
(Theorem~\ref{prop:D-I-I-diff}). The proof uses the techniques of~\cite{kov-pa2}.
It remains open whether $\Z_{D_{p,q,r}}$ is diffeomorphic to a connected sum of products of spheres for $q=1$ and $r>1$.

\begin{constr}\label{constr:D_pqr}
Take arbitrary $p \geq 2, q,r \geq 1$ and consider the simplices $\D^p = \{a_0, a_1, \ldots, a_p\}$, $\D^q = \{b_0, b_1, \ldots, b_q\}$ and $\D^r = \{c_0, c_1, \ldots, c_r\}$.
\begin{itemize}
    \item[(a)] Start with the polytope $D_1 = \D^p \x \D^q \x \D^r$. Its nerve complex $\K_1 = \6\D^p(a_0, a_1, \ldots, a_p) \ast \6\D^q(b_0, b_1, \ldots, b_q) \ast \6\D^r(c_0, c_1, \ldots, c_r)$ is a join of simplex boundaries.
    
    \item[(b)] Now truncate the $(p+q+r-2)$-dimensional face of $D_1$ corresponding to the product of a facet of $\D^p$ and a facet of $\D^q \x \D^r$. Denote the resulting polytope by $D_2$. This corresponds to the stellar subdivision of an edge in $\K_1$ joining a vertex of $\6\D^p(a_0, a_1, \ldots, a_p)$ to a vertex of $\6\D^q(b_0, b_1, \ldots, b_q) \ast \6\D^r(c_0, c_1, \ldots, c_r)$, for example $\{a_0, b_0\}$. Denote the resulting simplicial complex by $\K_2$ and the new vertex by $x$.
    
    \item[(c)] The final step consists of two bistellar moves that eliminate the newly created missing faces $\{a_0, b_0\}$ and $\{x, b_1, b_2, \ldots, b_q\}$ of $\K_2$. These moves are $\bmv{\{x, a_1, \ldots, a_{p-1}, b_1, \ldots, b_{q-1}, c_0, \ldots, c_{r-1}\}}$ with link $\6\{a_0, b_0\}$ and $\bmv{\{a_0, a_1, \ldots, a_{p-1}, c_1, \ldots, c_r\}}$ with link $\6\{x, b_1, b_2, \ldots, b_q\}$. Denote the resulting polytope by $D = D_{p,q,r}$ and denote by $\K = \K_{p,q,r}$ its nerve complex.
\end{itemize}
\end{constr}
It is easy to see that for $p=2$, $q=1$, $r=1$ we obtain the polytope $P_0$ of the preceding section (up to relabelling the vertices).

\begin{prop}\label{prop:D_pqr-polytopality}
The simplicial sphere $\K$ of Construction~\ref{constr:D_pqr} is polytopal. That is, $D$ is indeed a simple convex polytope.
\end{prop}
\begin{proof}
Set 
\[
\sigma_1 = \{x, a_1, \ldots, a_{p-1}, b_1, \ldots, b_{q-1}, c_0, \ldots, c_{r-1}\}, \sigma_2 = \{a_0, a_1, \ldots, a_{p-1}, c_1, \ldots, c_r\}.
\]
It is necessary and sufficient to show that the bistellar moves $\bmv{\sigma_1}$ with link $\6\{a_0, b_0\}$ and $\bmv{\sigma_2}$ with link $\6\{x, b_1, b_2, \ldots, b_q\}$ preserve the polytopality of the sphere.

    To this end we use the criterion in~\cite[Theorem 8.3]{pa-25}. We construct a Gale diagram $\Gamma$ for the polytope $D$ and prove that
\begin{equation}\label{eq:gale-criterion}
    \mc{D} := \bigcap_{I\in\K}\oname{relint}\oname{cone}\Gamma_{\widehat{I}} \neq \varnothing,
\end{equation}
    by exhibiting a suitable $\delta \in \mc{D}$.

    First we specify configurations $A_1$ and $A_2$ of facet normals of the polytopes $D_1$ and $D_2$ from parts $a)$ and $b)$ of Construction~\ref{constr:D_pqr}, respectively. For the simplex $\D^p$ in $\mb{R}^p$ we can take the normals $e_1, \ldots, e_p$ and $v = -e_1 -\ldots -e_p$, where $\{e_i\}_{i=1}^p$ is the standard basis of $\mb{R}^p$, and similarly for $\D^q$ and $\D^r$. Thus for the configuration $A_1$ associated with $D_1 = \D^p \x \D^q \x \D^r \ss \mb{R}^{p+q+r}$ we can take the vectors $A_1 = \{e_1, \ldots, e_{p+q+r}, v_1, v_2, v_3\}$, where $\{e_i\}^{p+q+r}_{i=1}$ is the standard basis of $\mb{R}^{p+q+r}$ and
    \[\begin{gathered}
    v_1 = -e_1 -\ldots -e_p,\;
    v_2 = -e_{p+1} -\ldots -e_{p+q} \;\text{ and }\;
    v_3 = -e_{p+q+1} -\ldots -e_{p+q+r}.
    \end{gathered}
    \]
    The polytope $D_2$ is obtained from $D_1$ by truncating a face whose normal cone is generated by the normals $e_1$ and $e_{p+1}$. Thus for the configuration $A_2$ of facet normals of $D_2$ we can take all the vectors of $A_1$ and adjoin the vector $w = \lambda e_1 + \lambda' e_{p+1}$, where $\lambda, \lambda' > 0$ are arbitrary positive numbers. To make the sum of all normals of $D_2$ zero, we replace $e_1$ and $e_{p+1}$ by $\frac{1}{2}e_1$ and $\frac{1}{2}e_{p+1}$, respectively, and take $w = \frac{1}{2}e_1 + \frac{1}{2}e_{p+1}$. Thus
\[
A_2 =
\left(
\begin{array}{cc|cc|cc|c}
\Lambda_p & -\mathbf{1}_p
& 0 & 0
& 0 & 0
& \frac12 e_1^{(p)} \\[4pt]
\hline
0 & 0
& \Lambda_q & -\mathbf{1}_q
& 0 & 0
& \frac12 e_1^{(q)} \\[4pt]
\hline
0 & 0
& 0 & 0
& I_r & -\mathbf{1}_r
& 0
\end{array}
\right),
\]
where $I_n$ denotes the $n \times n$ identity matrix,
$\mathbf{1}_n = (1,\ldots,1)^{\mathsf T} \in \mathbb{R}^n$
is the all-ones vector, $e_1^{(n)}$ is the first standard
basis vector of $\mathbb{R}^n$, and
\[
    \Lambda_n =
    \operatorname{diag}\left(\frac12,1,\ldots,1\right)
    \in \mathbb{R}^{n \times n} \q\text{ is a diagonal matrix}.
\]













The configuration Gale dual to $A_2$, denoted by $\Gamma_2$, is then given by
\[
\Gamma_2 =
\left(
\begin{array}{cccc|c|cccc|c|cccc|c|c}
1 & 1 & \cdots & 1 & 1
& 1 & 1 & \cdots & 1 & 1
& 1 & 1 & \cdots & 1 & 1 & 1 \\[2pt]

2 & 1 & \cdots & 1 & 1
& 0 & 0 & \cdots & 0 & 0
& 0 & 0 & \cdots & 0 & 0 & 0 \\[2pt]

0 & 0 & \cdots & 0 & 0
& 2 & 1 & \cdots & 1 & 1
& 0 & 0 & \cdots & 0 & 0 & 0 \\[2pt]

0 & 0 & \cdots & 0 & 0
& 0 & 0 & \cdots & 0 & 0
& 1 & 1 & \cdots & 1 & 1 & 0  
\end{array}
\right).
\]
Passing to the Gale diagram $\wt{\Gamma}_2$ (by deleting the first row of ones), we obtain a configuration in $\mb R^3$ in which many vectors coincide, namely $a_0 = (2,0,0)$, $a_i = (1,0,0)$ for $i = 1, \ldots, p$, $b_0 = (0,2,0)$, $b_j = (0,1,0)$ for $j = 1, \ldots, q$, $c_k = (0,0,1)$ for $k = 0, 1, \ldots, r$ and $x = (0,0,0)$.

We now need to perturb the coincident vectors slightly to obtain $\Gamma$, the configuration for $D$, and find the desired $\delta \in \mc{D}$. To see how to do this we use the criterion~\eqref{eq:gale-criterion}, which for the Gale diagram $\wt{\Gamma}$ becomes
\[
\wt{\mc{D}} := \bigcap_{I\in\K}\oname{relint}\oname{conv}\wt{\Gamma}_{\widehat{I}} \neq \varnothing.
\]
To analyse the intersection of the tetrahedra $\oname{conv}(\wt{\Gamma}_{\wh{I}}) \ss \mb{R}^3$ for $I \in \K$, we examine the complements $\wh{I}$ of the simplices $I \in \K$. For $D_1$ the complements have the form $\{a_i, b_j, c_k\}$, where $i, j, k$ range over all possible triples of indices. After truncation, in $D_2$, the simplices containing both $a_0$ and $b_0$ are removed and the corresponding complements are now $\{a_i, b_j, c_k, x\}$, where $i = 0$ or $j = 0$. We also add simplices from 
\[
\star_{\K_2}\{x\} = \{x\} \ast \6\{a_0,b_0\} \ast \6\{a_1, \ldots, a_p\} \ast \6\{b_1, \ldots, b_q\} \ast \6\{c_0, \ldots, c_r\}.
\]
Their complements have the form $\{a_0, a_i, b_j, c_k\}$ and $\{a_i, b_0, b_j, c_k\}$, where $i, j \neq 0$.
Consider the simplices introduced by the bistellar move $\bmv{\sigma_1}$ with link $\6\{a_0, b_0\}$. They have the form $I = \{a_0, b_0\} \cup (\sigma_1 \sm v)$, where $v \in \sigma_1$ is an arbitrary vertex. The complement has the form $\wh{I} = \{a_p, b_q, c_r, v\}$. The simplices $\6\{a_0, b_0\} \ast \sigma_1$ are removed, as are the corresponding complements $\{a_0, a_p, b_q, c_r\}$ and $\{a_p, b_0, b_q, c_r\}$. Similarly, for $\bmv{\sigma_2}$ with link $\6\{x, b_1, b_2, \ldots, b_q\}$ the complement of a new maximal simplex has the form $\wh{I} = \{a_p, b_0, c_0, v'\}$, where the vertex $v' \in \sigma_2$, and the complements $\{a_p, b_0, c_0, x\}$ and $\{\{a_p, b_0, b_j, c_0\}\;|\; j = 1, \ldots, q\}$ are removed. Thus in $D$ there are six types of complements:
\[
\begin{array}{c|c}
&\text{type of } \wh{I}\\ \hline
\mc{J}_0 & \{\{a_0, b_j, c_k, x\} \;|\; j = 0, \ldots, q, \quad k = 0, \ldots, r\}\\
\mc{J}_1 & \{\{a_i, b_0, c_k, x\}\;|\; i = 0, \ldots, p, \quad k = 0, \ldots, r\} \sm \{a_p, b_0, c_0, x\}\\
\mc{J}_2 & \{\{a_0, a_i, b_j, c_k\} \;|\; i = 1, \ldots, p, \quad j = 1, \ldots, q, \quad k = 0, \ldots, r\} \sm \{a_0, a_p, b_q, c_r\}\\
\mc{J}_3 & \{\{a_i, b_0, b_j, c_k\} \;|\; i = 1, \ldots, p, \quad j = 1, \ldots, q, \quad k = 0, \ldots, r\} \sm\\
 & \sm \big(\{\{a_p, b_0, b_j, c_0\}\;|\; j = 1, \ldots, q\} \cup \{a_p, b_0, b_q, c_r\}\big)\\
\mc{J}_4 & \{\{a_p, b_q, c_r, v\} \;|\; v \in \sigma_1\}\\
\mc{J}_5 & \{\{a_p, b_0, c_0, v'\} \;|\; v' \in \sigma_2\}\\ \hline
\end{array},
\]
The families may overlap. We only require their union to consist of all the complements.
 
For the interiors of the tetrahedra of type $\mc{J}_4$ to have a nonempty intersection, all vertices of $\sigma_1$ must lie on the same side of the plane through $a_p, b_q, c_r$. Similarly, for $\mc{J}_5$ all vertices of $\sigma_2$ must lie on the same side of the plane through $a_p, b_0, c_0$.
These considerations suggest looking for solutions of the form
\[
\boxed{
\begin{aligned}
g_x&=(0,0,0),\\
g_{a_0}&=(2,0,0),\q g_{a_p}=(1,0,0),\\
g_{a_i}&=(1+\alpha_i,-\varepsilon,0),
&&1\le i\le p-1, \q \frac{\varepsilon}{2}<\alpha_i<\varepsilon,\\[2mm]
g_{b_0}&=(0,2,0),\q g_{b_q}=(0,1,0),\\
g_{b_j}&=(0,1-\beta_j,0),
&&1\le j\le q-1, \q 0<\beta_j<\varepsilon,\\[2mm]
g_{c_0}&=(0,0,1),\q g_{c_r}=(0,0,1+\varepsilon),\\
g_{c_k}&=(0,0,1+\gamma_k),
&&1\le k\le r-1, \q 0<\gamma_k<\varepsilon,
\end{aligned}
}
\]
while moving the points of the diagram $\wt{\Gamma}_2$ as little as possible. The displacement of $a_i, 0 < i < p$ along two axes is needed because the tetrahedra 
\[\begin{gathered}
\{a_p, b_q, c_r, x\}, \{\{a_i, a_p, b_q, c_r\} \;|\; 0 < i < p\} \in \mc{J}_4 \text{ and }\\
\{a_0, a_p, b_0, c_0\}, \{\{a_i, a_p, b_0, c_0\} \;|\; 0 < i < p\} \in \mc{J}_5
\end{gathered}\]
must have a nonempty intersection (for $\wt{\Gamma}_2$ this occurs only on the segment $\{(t, 0, 1-t) \;|\; t \in [0,1]\}$).
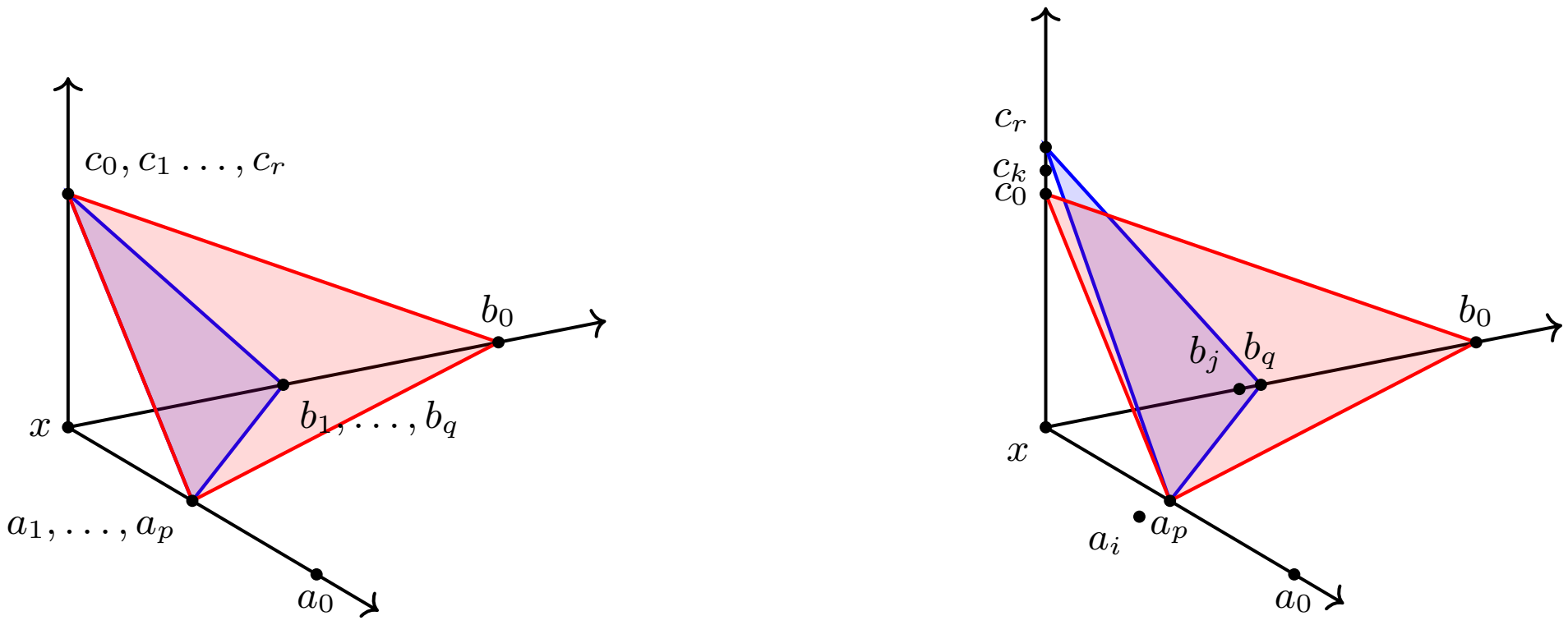
\begin{figure}[htbp]
    \centering
    \tikzset{every picture/.style={line width=0.75pt}}

\tdplotsetmaincoords{70}{60}

\begin{tikzpicture}[tdplot_main_coords, scale=2,
    point/.style={circle, fill=black, inner sep=1.5pt},
    every node/.style={font=\small}]

\draw[->] (0,0,0) -- (2.5,0,0) ;
\draw[->] (0,0,0) -- (0,2.5,0) ;
\draw[->] (0,0,0) -- (0,0,1.5) ;

\coordinate (a0) at (2,0,0);
\coordinate (ap) at (1,0,0);

\coordinate (b0) at (0,2,0);
\coordinate (bq) at (0,1,0);

\coordinate (cr) at (0,0,1);

\coordinate (x) at (0,0,0);

\fill[blue, opacity=0.15] (ap) -- (bq) -- (cr) -- cycle;
\draw[blue, thick] (ap) -- (bq) -- (cr) -- cycle;

\fill[red, opacity=0.15] (ap) -- (b0) -- (cr) -- cycle;
\draw[red, thick] (ap) -- (b0) -- (cr) -- cycle;

\foreach \P in {a0,ap,b0,bq,cr,x}
    \fill[black] (\P) circle (0.7pt);

\node[below] at (a0) {$a_0$};
\node[below left] at (ap) {$a_1,\ldots,a_p$};

\node[above] at (b0) {$b_0$};
\node[below right] at (bq) {$b_1,\ldots,b_q$};

\node[above right] at (cr) {$c_0,c_1\ldots,c_r$};
\node[left] at (x) {$x$};

\end{tikzpicture}
\hfill
\begin{tikzpicture}[
    tdplot_main_coords,
    scale=2,
    point/.style={circle, fill=black, inner sep=1.5pt},
    every node/.style={font=\small}
]
\def\e{0.15}

\draw[->] (0,0,0) -- (2.4,0,0) ;
\draw[->] (0,0,0) -- (0,2.4,0) ;
\draw[->] (0,0,0) -- (0,0,1.8) ;

\coordinate (x) at (0,0,0);

\coordinate (a0) at (2,0,0);
\coordinate (a1) at (1.1,-0.2,0);
\coordinate (ap) at (1,0,0);

\coordinate (b0) at (0,2,0);
\coordinate (b1) at (0,0.9,0);
\coordinate (bq) at (0,1,0);

\coordinate (c0) at (0,0,1);
\coordinate (c1) at (0,0,1.1);
\coordinate (cr) at (0,0,1.2);

\fill[blue, opacity=0.15]
    (ap) -- (bq) -- (cr) -- cycle;
\draw[blue, thick]
    (ap) -- (bq) -- (cr) -- cycle;

\fill[red, opacity=0.15]
    (ap) -- (b0) -- (c0) -- cycle;
\draw[red, thick]
    (ap) -- (b0) -- (c0) -- cycle;

\foreach \P in {
    a0,a1,ap,
    b0,b1,bq,
    c0,c1,cr,x}
    \fill[black] (\P) circle (0.7pt);

\node[below] at (a0) {$a_0$};
\node[below left] at (a1) {$a_i$};
\node[below] at (ap) {$a_p$};

\node[above] at (b0) {$b_0$};
\node[above left] at (b1) {$b_j$};
\node[above] at (bq) {$b_q$};

\node[left] at (c0) {$c_0$};
\node[left] at (c1) {$c_k$};
\node[above left] at (cr) {$c_r$};

\node[below left] at (x) {$x$};

\end{tikzpicture}
    \caption{The configurations $\wt{\Gamma}_2$ (left) and $\wt{\Gamma}$ (right). The plane $(a_p, b_0, c_0)$ is shown in red and $(a_p, b_q, c_r)$ in blue.}
    \label{fig:gale-config}
\end{figure}

In the family $\mc{J}_0$ the simplex $\{a_0, b_1, c_0, x\}$ is contained in all the others. In the family $\mc{J}_1$ it suffices to select the simplices $\{a_p, b_0, c_1, x\}$ and $\{a_1, b_0, c_0, x\}$, since every other simplex contains their intersection. We have $a_p \in \oname{conv}\{a_0, a_1, b_1\} \cap \oname{conv}\{a_0, a_1, b_q\}$, so in the family $\mc{J}_2$ we can omit the simplices $\{a_0, a_1, b_j, c_k\}$ (except for $j=q, k=r$), since they contain the respective simplices $\{a_0, a_p, b_j,c_k\}$. Thus it suffices to consider $6$ types of simplices. The family $\mc{J}_3$ contains $12-3=9$ distinct types of simplices. In $\mc{J}_4$ we have $\oname{conv}(a_p,b_q,c_r,c_1) \ss \oname{conv}(a_p,b_q,c_r,c_0)$, so it suffices to consider $4$ types, while $\mc{J}_5$ has only $4$ types.
After removing duplicates we need to check at most $26$ distinct tetrahedra. We verify the required condition computationally.

Setting $\alpha_i = \frac{3\varepsilon}{4}$, $\beta_j = \frac{\varepsilon}{2}$, $\gamma_k = \frac{\varepsilon}{2}$, we obtain the following point common to all the convex hulls under consideration:
\[
\delta_\varepsilon=
\left(
1,\
\frac{4\varepsilon(2+3\varepsilon-\varepsilon^2)}{\Delta(\varepsilon)},\
\frac{4\varepsilon(2-\varepsilon)}{\Delta(\varepsilon)},\
\frac{2(2-\varepsilon)(1+\varepsilon)^2}{\Delta(\varepsilon)}
\right),
\]
where
\[
\Delta(\varepsilon)=
4+18\varepsilon+8\varepsilon^2-5\varepsilon^3.
\]
Write $\delta_\varepsilon=(1,\wt{\delta}_\varepsilon)$.
For a four-point set \(J=\{v_0,v_1,v_2,v_3\}\), denote by $\lambda_{v_i}(\wt{\delta}_\varepsilon;J)$ the barycentric coordinates of \(\wt{\delta}_\varepsilon\) in the corresponding tetrahedron.

For convenience, introduce the following parameters:
\[
\begin{gathered}
m_0(\varepsilon)=\frac{\varepsilon^2(2-\varepsilon)}{\Delta(\varepsilon)},\q
m_0^{(1)}(\varepsilon)=\frac{\varepsilon^2(6-\varepsilon)}{\Delta(\varepsilon)},\q 
m_0^{(q)}(\varepsilon)=
\begin{cases}
m_0^{(1)}(\varepsilon),&q=1,\\
m_0(\varepsilon),&q\ge2,
\end{cases}\\
m_1(\varepsilon)=\frac{\varepsilon^3(10-\varepsilon)}{(4+3\varepsilon)\Delta(\varepsilon)},\q
m_2(\varepsilon)=\frac{\varepsilon^3(10-\varepsilon)}{(4+5\varepsilon)\Delta(\varepsilon)}.
\end{gathered}
\]
The following table is obtained by computing the barycentric coordinates of $\wt{\delta}_\varepsilon$ in the corresponding tetrahedra. The symbolic computations verifying the estimates below are available in~\cite{kov-code}.
\[
\boxed{\begin{array}{c|c|c}
\text{Family}&
\min\limits_{J,v}\lambda_v(\wt{\delta}_\varepsilon;J)&
\text{Tetrahedron attaining the minimum}\\
\hline
\mathcal J_0&m_0^{(q)}&\{a_0,b_1,c_0,x\},\ \lambda_x\\[1mm]
\mathcal J_1&m_1&\{a_1,b_0,c_0,x\},\ \lambda_x\\[1mm]
\mathcal J_2&m_2&\{a_0,a_1,b_q,c_r\},\ \lambda_{a_0}\\[1mm]
\mathcal J_3&m_1&\{a_1,b_0,b_q,c_r\},\ \lambda_{b_0}\\[1mm]
\mathcal J_4&m_0&\{a_p,b_q,c_r,x\},\ \lambda_x\\[1mm]
\mathcal J_5&m_0&\{a_p,b_0,c_0,a_0\},\ \lambda_{a_0}
\end{array}}
\]
Here the minimum is taken over all four barycentric coordinates in every tetrahedron of the corresponding family. For $q=1$ we have $b_1=b_q$, so the minimum in $\mathcal J_0$ equals $m_0^{(1)}$ rather than $m_0$.

Take $0<\varepsilon\leq\frac1{10}$. Then
\[
\Delta(\varepsilon)>0,
\qquad
m_0^{(q)}(\varepsilon)\ge m_0(\varepsilon)>m_1(\varepsilon)>m_2(\varepsilon)>0.
\]
Hence for every tetrahedron $J$ in these families and every vertex $v$ of that tetrahedron we have
\[
\lambda_v(\wt{\delta}_\varepsilon;J)
\geq m_2(\varepsilon)>0,
\]
which gives the desired result
\[
\wt{\delta}_\varepsilon \in \bigcap_{I\in\K}\oname{relint}\oname{conv}\wt{\Gamma}_{\widehat{I}} \neq \varnothing.
\]
%
\end{proof}

We shall need the list of missing faces of the simplicial sphere $\K$ constructed above.

\begin{lemma}\label{lemm:D_pqr-MFs}
    The simplicial sphere $\K$ associated with the polytope $D_{p,q,r}$ of Construction~\ref{constr:D_pqr} has the following missing faces for $q>1$:
    \[\begin{gathered}
        \MF(\K) = \{ \{a_0, a_1, \ldots, a_p\}, \{b_0, b_1, \ldots, b_q\}, \{c_0, c_1, \ldots, c_r\}, \\
        \{x, a_1, \ldots, a_{p-1}, b_1, \ldots, b_{q-1}, c_0, \ldots, c_{r-1}\}, \{a_0, a_1, \ldots, a_{p-1}, c_1, \ldots, c_r\}, \\
        \{a_0, b_0, a_p\}, \{a_0, b_0, b_q\}, \{a_0, b_0, c_r\},
        \{x, a_1, \ldots, a_p\},\\
        \{x, a_p, b_1, b_2, \ldots, b_q\}, \{x, b_1, b_2, \ldots, b_q, c_0\}
        \},
    \end{gathered}\]
    for $q = 1$ the list is the same with $\{a_0, b_0, b_q\}$ omitted.
\end{lemma}
\begin{proof}
    We trace the appearance and disappearance of the missing faces of $\K$ through the steps of Construction~\ref{constr:D_pqr}:

\begin{itemize}
    \item[(a)] For $D_1 = \D^p \x \D^q \x \D^r$ and $\K_1 = \6\D^p(a_0, a_1, \ldots, a_p) \ast \6\D^q(b_0, b_1, \ldots, b_q) \ast \6\D^r(c_0, c_1, \ldots, c_r)$ the missing faces are
    \[
    \MF(\K_1) = \{\{a_0, a_1, \ldots, a_p\}, \{b_0, b_1, \ldots, b_q\}, \{c_0, c_1, \ldots, c_r\}\}.
    \]
    
    \item[(b)] The missing faces are
    \[\begin{gathered}
    \MF(\K_2) = \{\{a_0, a_1, \ldots, a_p\}, \{b_0, b_1, \ldots, b_q\}, \{c_0, c_1, \ldots, c_r\}, \\
    \{a_0, b_0\}, \{x, a_1, \ldots, a_p\}, \{x, b_1, \ldots, b_q\}\}.
    \end{gathered}\]
    Indeed, deleting the edge $\{a_0, b_0\}$ creates no other missing faces (see~\ref{prop:mf-combi}~$a')$), and all the remaining new missing faces contain the vertex $x$. The link is
    \[\begin{gathered}
        \link_{\K_2}\{x\} = \6\star_{\K_1}\{a_0, b_0\} = \6\{a_0,b_0\} \ast \link_{\K_1}\{a_0, b_0\} = \\
        \6\{a_0,b_0\} \ast \link_{\6\D^p}\{a_0\} \ast \link_{\6\D^q}\{b_0\} \ast \link_{\6\D^r}\{\varnothing\} = \\
        =  \6\{a_0,b_0\} \ast \6\{a_1, \ldots, a_p\} \ast \6\{b_1, \ldots, b_q\} \ast \6\{c_0, \ldots, c_r\}.
    \end{gathered}\]
    The missing faces of $\K_2$ containing $x$ have the form $\{x\}\cup J$, where $J$ is both a missing face of $\link_{\K_2}\{x\}$ and a simplex of $\K_2\sm\{x\}$. The description of the link shows that the only such sets $J$ are $\{a_1,\ldots,a_p\}$ and $\{b_1,\ldots,b_q\}$.
    
    \item[(c)] First we delete the simplices
    \[\begin{gathered}
        \sigma_1 = \{x, a_1, \ldots, a_{p-1}, b_1, \ldots, b_{q-1}, c_0, \ldots, c_{r-1}\}\\
        \text{ and }\q \sigma_2 = \{a_0, a_1, \ldots, a_{p-1}, c_1, \ldots, c_r\},
    \end{gathered}\]
    creating precisely the corresponding missing faces $\sigma_1, \sigma_2 \in \MF(\K)$. No other missing faces disappear (see~\ref{prop:mf-combi}~$a')$). We then add $\{a_0, b_0\} \ast \6\sigma_1$ and $\{x, b_1, b_2, \ldots, b_q\} \ast \6\sigma_2$, and every new missing face must contain $\{a_0, b_0\}$ or $\{x, b_1, b_2, \ldots, b_q\}$ (see~\ref{prop:mf-combi}~$a)$).
    
    Let us determine when $\{a_0, b_0\} \cup A$ can be a missing face. The answer depends on $q$. First consider $q > 1$. For $A = \{a_p\},\{b_q\},\{c_r\}$ we obtain three missing triangles.
    If $A \subsetneq \sigma_1$, then $\{a_0, b_0\} \cup A$ is a simplex of $\K$. If $A = \sigma_1$, then $\{a_0, b_0\} \cup A$ contains the missing face $\sigma_1$ as a proper subset. Thus if $\{a_0, b_0\} \cup A \in \MF(\K)$, then $A \cap \{a_p, b_q, c_r\} \neq \varnothing$. However, for $|A| > 1$ the set $\{a_0, b_0\} \cup A$ contains one of the missing triangles listed above as a proper subset and hence cannot be a missing face. This gives all possible $A$.

    For $q=1$ the set $\{b_0,b_1\} = \6\D^q$ is a missing face contained in $\{a_0,b_0,b_1\}$, so $\{a_0,b_0,b_1\}$ is not a missing face and $A$ cannot contain the element $b_q = b_1$.
    Thus only $\{a_0,b_0,b_q\}$ must be removed from the list above. The rest of the argument and the result remain unchanged.

    We now determine when $\{x, b_1, b_2, \ldots, b_q\} \cup A$ can be a missing face. First, for $A = \{a_p\}, \{c_0\}$ we obtain two missing faces. Also $b_0 \notin A$, since $\{b_0, \ldots, b_q\} \in \MF(\K)$. If $A \subsetneq \sigma_2$, then $\{x, b_1, b_2, \ldots, b_q\} \cup A$ is a simplex of $\K$. If $A = \sigma_2$, then $\{x, b_1, b_2, \ldots, b_q\} \cup A$ contains the missing face $\sigma_2$ as a proper subset. Thus if $\{x, b_1, b_2, \ldots, b_q\} \cup A \in \MF(\K)$, then $A \cap \{a_p, b_0, c_0\} \neq \varnothing$. However, for $|A| > 1$ the set $\{x, b_1, b_2, \ldots, b_q\} \cup A$ contains one of the missing faces listed above as a proper subset and hence cannot be a missing face. This gives all possible $A$.
\end{itemize}
We have obtained precisely the list in the statement of the lemma.
\end{proof}

We shall use the following notation for subsets:
\[
\begin{gathered}
A=\{a_0,\ldots,a_p\},\q B=\{b_0,\ldots,b_q\},\q C=\{c_0,\ldots,c_r\},\\
A_- = \{a_0,\ldots,a_{p-1}\},\q A_+=\{a_1,\ldots,a_p\},\q
B_0 = \{b_1,\ldots,b_{q-1}\},\\ B_+=\{b_1,\ldots,b_q\},\q
C_- = \{c_0,\ldots,c_{r-1}\},\q C_+=\{c_1,\ldots,c_r\}.
\end{gathered}
\]
Note that for $q=1$ we have $B_0=\varnothing$. We also introduce notation for the remaining missing faces of $\K$ (for $q=1$, however, the set $T_b$ is not a missing face):
\[
\begin{gathered}
E_1=\{x, a_1,\ldots,a_{p-1}\}\cup B_0\cup C_-,\q
E_2=A_-\cup C_+,\\
T_a=\{a_0,b_0,a_p\},\q T_b=\{a_0,b_0,b_q\},\q T_c=\{a_0,b_0,c_r\},\\
G_A=\{x\}\cup A_+,\q
G_B=\{x, a_p\}\cup B_+, \q
G_C=B_+\cup\{x, c_0\}.
\end{gathered}
\]

We now state the main result of this section.
\begin{thm}\label{prop:D_pqr-cohomology}
    For the polytope $D_{p,q,r}$ of Construction~\ref{constr:D_pqr} we have the following isomorphism of cohomology rings when $q>1$:
    \[\begin{aligned}
    H^*(\Z_D) &\cong H^*\big((S^{2p+2} \x S^{2q+1} \# S^{2p+1} \x S^{2q+2}) \x S^{2r+1} \#\\
    &\# (S^{2q+3} \x S^{2p+2r+1})^{\#2}
    \# (S^{2q+4} \x S^{2p+2r})^{\#3}   
    \# (S^{2q+5} \x S^{2p+2r-1}) \#\\
    &\# (S^{2p+1} \x S^{2q+2r+3}) 
    \# (S^{2p+2} \x S^{2q+2r+2}) 
    \# (S^{2r+4} \x S^{2p+2q}) \#\\
    &\# (S^{5} \x S^{2p+2q+2r-1})^{\#3}
    \# (S^{6} \x S^{2p+2q+2r-2})^{\#3} 
    \# (S^{7} \x S^{2p+2q+2r-3})\big),
    \end{aligned}\]
    and for $q=1$:
    \[\begin{aligned}
    H^*(\Z_D)\cong H^*\big(&
    S^{2p+2}\times S^3\times S^{2r+1}
    \#(S^5\times S^{2p+2r+1})^{\#4} \\
    &\#(S^6\times S^{2p+2r})^{\#6}
    \#(S^7\times S^{2p+2r-1})^{\#2}\\
    &\#(S^{2p+1}\times S^{2r+5})^{\#2}
    \#(S^{2p+2}\times S^{2r+4})^{\#2}
    \big).
    \end{aligned}\]
\end{thm}
\begin{proof}
To prove this statement we examine all nontrivial full subcomplexes $\K_I$, $I \ss [m]$, compute the simplicial cohomology groups $\H^{*,I}(\K)$ and study multiplication in the ring $\H^{*,*}(\K) \cong H^*(\Z_D)$ (see~\ref{Hochster}). Poincar\'e duality (see~\eqref{aldua},~\eqref{aldua-mult}) allows us to enumerate unordered pairs of subsets $(I, \wh{I})$. Without loss of generality we assume that $x \in \wh{I}$. Throughout we use the list of missing faces of $\K$ in Lemma~\ref{lemm:D_pqr-MFs} without further reference.

We first give the results of the enumeration for $q>1$. The last column lists the total degrees of the corresponding classes in $H^*(\Z_D)$.
\small
\begin{longtable}{@{}p{.18\textwidth}p{.15\textwidth}p{.18\textwidth}p{.23\textwidth}p{.23\textwidth}@{}}
\caption{Nontrivial pairs of full subcomplexes and their missing faces for $q > 1$.}\label{tab:D-hoc}\\
\hline
$I$ & $\MF(\K_I)$ & $\widehat I=[m]\setminus I$ & $\MF(\K_{\widehat I})$ & Degrees\\
\hline
\endfirsthead
\hline
$I$ & $\MF(\K_I)$ & $\widehat I=[m]\setminus I$ & $\MF(\K_{\widehat I})$ & Degrees\\
\hline
\endhead
\hline
\multicolumn{5}{r}{\small Continued on the next page.}\\
\endfoot
\hline
\endlastfoot

\multicolumn{5}{l}{\textbf{Case 1: $A\subset I$.}}\\
$A\cup\{b_0\}\cup C_+$
& $\{A,E_2,T_a,T_c\}$
& $\{x, c_0\} \cup B_+$
& $\{G_C\}$
& $(2p+2r+1,\,2q+3)$\\

$A\cup C_+$
& $\{A,E_2\}$
& $\{x, c_0\} \cup B$
& $\{B,G_C\}$
& $(2p+2r,\,2q+4)$\\

$A\cup\{b_0\}$
& $\{A,T_a\}$
& $\{x\}\cup B_+\cup C$
& $\{C,G_C\}$
& $(2p+2,\,2q+2r+2)$\\

$A$
& $\{A\}$
& $\{x\}\cup B\cup C$
& $\{B,C,G_C\}$
& $(2p+1,\,2q+2r+3)$\\
\hline

\multicolumn{5}{l}{\textbf{Case 2: $A\not\subset I$, $B\subset I$.}}\\
$B$
& $\{B\}$
& $\{x\}\cup A\cup C$
& $\{A,C,E_2,G_A\}$
& $(2q+1,\,2p+2r+3)$\\

$B\cup C$
& $\{B,C\}$
& $\{x\}\cup A$
& $\{A,G_A\}$
& $(2q+2r+2,\,2p+2)$\\

$\{a_0\}\cup B\cup C$
& $\{B,C,T_b,T_c\}$
& $\{x\}\cup A_+$
& $\{G_A\}$
& $(2q+2r+3,\,2p+1)$\\

$\{a_0\}\cup B$
& $\{B,T_b\}$
& $\{x\}\cup A_+\cup C$
& $\{C,G_A\}$
& $(2q+2,\,2p+2r+2)$\\
\hline

\multicolumn{5}{l}{\textbf{Case 3: $A\not\subset I$, $B\not\subset I$, $C\subset I$.}}\\
$C$
& $\{C\}$
& $\{x\}\cup A\cup B$
& $\{A,B,T_a,T_b,G_A,G_B\}$
& $(2r+1,\,2p+2q+3)$\\

$A_-\cup C$
& $\{C,E_2\}$
& $\{x, a_p\}\cup B$
& $\{B,G_B\}$
& $(2p+2r,\,2q+4)$\\

$A_-\cup\{b_0\}\cup C$
& $\{C,E_2,T_c\}$
& $\{x,a_p\}\cup B_+$
& $\{G_B\}$
& $(2p+2r+1,\,2q+3)$\\

$\{a_0,b_0\}\cup C$
& $\{C,T_c\}$
& $\{x\}\cup A_+\cup B_+$
& $\{G_A,G_B\}$
& $(2r+4,\,2p+2q)$\\
\hline

\multicolumn{5}{l}{\textbf{Case 4: $A\not\subset I$, $B\not\subset I$, $C\not\subset I$.}}\\
$A_-\cup C_+$
& $\{E_2\}$
& $\{x, a_p, c_0\}\cup B$
& $\{B,G_B,G_C\}$
& $(2p+2r-1,\,2q+5)$\\

$A_-\cup\{b_0\}\cup C_+$
& $\{E_2,T_c\}$
& $\{x, a_p, c_0\}\cup B_+$
& $\{G_B,G_C\}$
& $(2p+2r,\,2q+4)$\\

$T_a$
& $\{T_a\}$
& $[m]\setminus T_a$
& $\{C,E_1,G_C\}$
& $(5,\,2p+2q+2r-1)$\\

$T_b$
& $\{T_b\}$
& $[m]\setminus T_b$
& $\{C,E_1,G_A\}$
& $(5,\,2p+2q+2r-1)$\\

$T_c$
& $\{T_c\}$
& $[m]\setminus T_c$
& $\{E_1,G_A,G_B,G_C\}$
& $(5,\,2p+2q+2r-1)$\\

$T_a\cup T_b$
& $\{T_a,T_b\}$
& $[m]\setminus(T_a\cup T_b)$
& $\{C,E_1\}$
& $(6,\,2p+2q+2r-2)$\\

$T_a\cup T_c$
& $\{T_a,T_c\}$
& $[m]\setminus(T_a\cup T_c)$
& $\{E_1,G_C\}$
& $(6,\,2p+2q+2r-2)$\\

$T_b\cup T_c$
& $\{T_b,T_c\}$
& $[m]\setminus(T_b\cup T_c)$
& $\{E_1,G_A\}$
& $(6,\,2p+2q+2r-2)$\\

$\{a_0,a_p,b_0,b_q,c_r\}$
& $\{T_a,T_b,T_c\}$
& $[m]\setminus I$
& $\{E_1\}$
& $(7,\,2p+2q+2r-3)$\\
\end{longtable}
\normalsize

For $q=1$ the rows in Case 2 of the preceding table change as indicated below. We also omit the missing face $T_b$ throughout and remove the rows with $T_b \ss I$ from Case 4 above.
\small
\begin{longtable}{@{}p{.16\textwidth}p{.12\textwidth}p{.24\textwidth}p{.21\textwidth}p{.21\textwidth}@{}}
\caption{Changes to Table~\ref{tab:D-hoc} for $q=1$.}\label{tab:D-hoc-q1}\\
\hline
$I$ & $\MF(\K_I)$ & $\widehat I$ & $\MF(\K_{\widehat I})$ & Degrees\\
\hline
\multicolumn{5}{l}{\textbf{Case 2: $A\not\subset I$, $B\subset I$.}}\\
$B$ 
& $\{B\}$ 
& $\{x\}\cup A\cup C$ 
& $\{A,C,E_1, E_2,G_A\}$ 
& $(3,2p+2r+3)$\\

$\{a_0, a_p\}\cup B$ 
& $\{T_a,B\}$ 
& $\{x,a_1,\ldots,a_{p-1}\}\cup C$ 
& $\{C,E_1\}$ 
& $(6,2p+2r)$\\

$\{a_0, c_r\}\cup B$ 
& $\{B,T_c\}$ 
& $\{x\}\cup A_+\cup C_-$ 
& $\{E_1,G_A\}$ 
& $(6,2p+2r)$\\

$\{a_0, a_p, c_r\}\cup B$  
& $\{T_a,B,T_c\}$ 
& $\{x,a_1,\ldots,a_{p-1}\}\cup C_-$ 
& $\{E_1\}$ 
& $(7,2p+2r-1)$\\

$B\cup C$ 
& $\{B,C\}$ 
& $\{x\}\cup A$ 
& $\{A,G_A\}$ 
& $(2r+4,2p+2)$\\

$\{a_0\}\cup B\cup C$ 
& $\{B,C,T_c\}$ 
& $\{x\}\cup A_+$ 
& $\{G_A\}$ 
& $(2r+5,2p+1)$\\
\hline
\end{longtable}
\normalsize

We now justify these results.
We use the following observation $(\ast)$: \emph{if $\K_J$ is noncontractible, then by Proposition~\ref{prop:mf-combi}\,b) every vertex of $J$ belongs to a missing face contained in $J$, that is, $J$ is a union of missing faces of $\K_J$.} We apply $(\ast)$ to both $I$ and $\wh I$. Since $x\in\wh I$, the set $\wh I$ contains a missing face with vertex $x$, namely one of $G_A,G_B,G_C,E_1$.

We shall also use the observation $(\ast\ast)$: \textit{if $|\K_I| \simeq S^k$, then $\H^{*,I} \cong \wt{H}^*(S^{k+|I|+1}) \cong \H_{*,I}$ and, by Alexander duality, $\H^{*,\wh{I}} \cong \wt{H}^*(S^{2p+2q+2r+3-k-|I|})$}.

We consider four cases.

    \textit{Case 1}: $A\ss I$. The only missing faces that can lie in $\wh I$ are those disjoint from $A$, namely $B$, $C$, $G_C$. Since $x\in\wh I$, we have $G_C\ss\wh I$.
    There are four possibilities:
    \begin{enumerate}
        \item $B$, $C$ $\notin \MF(\K_{\wh{I}})$. Then
        \[
        I = \{a_0, \ldots, a_p, b_0, c_1, \ldots, c_r\}, \q \wh{I} = \{x, b_1, b_2, \ldots, b_q, c_0\}
        \]
        and $|\K_{\wh{I}}| \cong S^{q}$. We obtain $\H^{*,\wh{I}} \cong \wt{H}^*(S^{2q+3})$ and $\H^{*,I} \cong \wt{H}^*(S^{2p+2r+1})$.
        The generators of $\H^{*,I}$ and $\H^{*,\wh{I}}$ are indecomposable by parts $b)$ and $a)$ of Lemma~\ref{lem:decomp}, respectively.
        
        \item $B \in \MF(\K_{\wh{I}})$, $C \notin \MF(\K_{\wh{I}})$. Then
        \[
        I = \{a_0, \ldots, a_p, c_1, \ldots, c_r\}, \q \wh{I} = \{x, b_0, b_1, \ldots, b_q, c_0\}
        \]
        and Lemma~\ref{lem:2-MF} gives $|\K_I| \simeq S^{p+r-2}$, $|\K_{\wh{I}}| \simeq S^{q}$ and $\H^{*,I} \cong \wt{H}^*(S^{2p+2r})$, $\H^{*,\wh{I}} \cong \wt{H}^*(S^{2q+4})$. In both $\K_I$ and $\K_{\wh{I}}$ the two missing faces intersect, so the generators of $\H^{*,I}$ and $\H^{*,\wh{I}}$ are indecomposable.
        
        \item $B \notin \MF(\K_{\wh{I}})$, $C \in \MF(\K_{\wh{I}})$. Then
        \[
        I = \{a_0, \ldots, a_p, b_0\}, \q \wh{I} = \{x, b_1, \ldots, b_q, c_0, c_1, \ldots, c_r\}
        \]
        and Lemma~\ref{lem:2-MF} gives $|\K_I| \simeq S^{p-1}$, $|\K_{\wh{I}}| \simeq S^{q+r-1}$ and $\H^{*,I} \cong \wt{H}^*(S^{2p+2})$, $\H^{*,\wh{I}} \cong \wt{H}^*(S^{2q+2r+2})$. In both $\K_I$ and $\K_{\wh{I}}$ the two missing faces intersect, so the generators of $\H^{*,I}$ and $\H^{*,\wh{I}}$ are indecomposable.
        
        \item $B$, $C \in \MF(\K_{\wh{I}})$. Then
        \[
        I = \{a_0, \ldots, a_p\}, \q \wh{I} = \{x, b_0, b_1, \ldots, b_q, c_0, c_1, \ldots, c_r\}
        \]
        and $|\K_I| \cong S^{p-1}$. We obtain $\H^{*,I} \cong \wt{H}^*(S^{2p+1})$ and $\H^{*,\wh{I}} \cong \wt{H}^*(S^{2q+2r+3})$.
        The generators of $\H^{*,I}$ and $\H^{*,\wh{I}}$ are indecomposable by parts $a)$ and $c)$ (with $v = x$) of Lemma~\ref{lem:decomp}, respectively.
    \end{enumerate}

    Here the argument and the result are the same for $q>1$ and $q=1$.

    \textit{Case 2}: $A \not\ss I$, $B \ss I$. First suppose that $q>1$.
    The only missing faces that can lie in $\wh I$ are those disjoint from $B$, namely $A, C, E_2, G_A$. Since $x\in\wh I$, we have $G_A\ss\wh I$. Thus $I\ss\{a_0\}\cup B\cup C$, and the only missing faces that can lie in $I$ besides $B$ are $T_b$, $T_c$ and $C$.

    Again we distinguish two cases:
    \begin{itemize}
        \item If $a_0 \notin I$, then $B \in \MF(K_I) \ss \{B, C\}$ and there are two possibilities:
        \begin{enumerate}
            \item $I = \{b_0, \ldots, b_q\}, \q \wh{I} = \{x, a_0, a_1, \ldots, a_p, c_0, c_1, \ldots, c_r\}$\\
            and $|\K_I| \cong S^{q-1}$. We obtain $\H^{*,I} \cong \wt{H}^*(S^{2q+1})$ and $\H^{*,\wh{I}} \cong \wt{H}^*(S^{2p+2r+3})$.
            The generator of $\H^{*,I}$ is indecomposable by Lemma~\ref{lem:decomp} $a)$.
            The generator of $\H^{*,\wh{I}}$ factors uniquely as a product, since all missing faces of $\K_{\wh{I}}$ except $C$ share the vertex $a_1$ (see Lemma~\ref{lem:decomp} $b)$).
            
            \item $I = \{b_0, \ldots, b_q, c_0, \ldots, c_r\}, \q \wh{I} = \{x, a_0, a_1, \ldots, a_p\}$\\
            and Lemma~\ref{lem:2-MF} gives $|\K_I| \simeq S^{q+r-1}$, $|\K_{\wh{I}}| \simeq S^{p-1}$ and $\H^{*,*}(\K_I) \cong \wt{H}^*(S^{2q+1} \x S^{2r+1})$, $\H^{*,\wh{I}} \cong \wt{H}^*(S^{2p+2})$. In $\K_{\wh{I}}$ the missing faces intersect, so the generator of $\H^{*,\wh{I}}$ is indecomposable. In $\K_I$ the missing faces are disjoint, so the generator of $\H^{*,I}$ has a unique decomposition.
        \end{enumerate}
        
        \item If $a_0 \in I$, then $G_A \in \MF(K_{\wh{I}}) \ss \{G_A, C\}$ and there are two possibilities:
        \begin{enumerate}
            \item $\wh{I} = \{x, a_1, \ldots, a_p\}, \q I = \{a_0, b_0, b_1, \ldots, b_q, c_0, c_1, \ldots, c_r\}$\\
            and $|\K_{\wh{I}}| \cong S^{p-1}$. We obtain $\H^{*,\wh{I}} \cong \wt{H}^*(S^{2p+1})$ and $\H^{*,I} \cong \wt{H}^*(S^{2q+2r+3})$.
            The generator of $\H^{*,\wh{I}}$ is indecomposable by Lemma~\ref{lem:decomp} $a)$.
            The generator of $\H^{*,I}$ factors uniquely as a product, since all missing faces of $\K_I$ except $C$ share the vertex $b_0$ (see Lemma~\ref{lem:decomp} $b)$).
            
        \item $\wh{I} = \{x, a_1, \ldots, a_p, c_0, c_1, \ldots, c_r\}, \q I = \{a_0, b_0, b_1, \ldots, b_q\}$\\
            and $|\K_I| \simeq S^{q-1}$, $|\K_{\wh{I}}| \simeq S^{p+r-1}$ by Lemma~\ref{lem:2-MF}. We also have $\H^{*,I} \cong \wt{H}^*(S^{2q+2})$ and $\H^{*,*}(\K_{\wh{I}}) \cong \wt{H}^*(S^{2p+1} \x S^{2r+1})$. In $\K_{I}$ the missing faces intersect, so the generator of $\H^{*,I}$ is indecomposable. In $\K_{\wh{I}}$ the missing faces are disjoint, so the generator of $\H^{*,\wh{I}}$ has a unique decomposition.
        \end{enumerate}
    \end{itemize}

    Now suppose that $q=1$. The set $E_1$ contains no vertices of $B$, so $x$ may lie in $E_1\ss\wh I$ instead of $G_A\ss\wh I$, and $T_b$ is not a missing face.
    
    For $a_0 \notin I$ we obtain the same result as for $q > 1$, except that for $I = B$ the complex $\K_{\wh{I}}$ has an additional missing face $E_1$. This does not affect the argument or the result.

    If $a_0 \in I$, then $\MF(K_{\wh{I}}) \ss$ $C, E_1, G_A$. We distinguish two cases:
    \begin{itemize}
        \item If $E_1 \ss \wh{I}$, then $I \ss \{a_0, a_p, b_0, b_1, c_r\}$ and there are four possibilities:
        \begin{enumerate}
            \item $a_p, c_r \notin I$ is excluded since $\{a_0\} \cup B$ is contractible.
            
            \item $a_p \in I$, $c_r\notin I$, so
            \[
            I = \{a_0, a_p, b_0, b_1\}, \q \wh{I} = \{x, a_1, \ldots, a_{p-1}, c_0, c_1, \ldots, c_r\}
            \]
            and Lemma~\ref{lem:2-MF} gives $|\K_I| \simeq S^{1}$, $|\K_{\wh{I}}| \simeq S^{p+r-2}$ and $\H^{*,I} \cong \wt{H}^*(S^{6})$, $\H^{*,\wh{I}} \cong \wt{H}^*(S^{2p+2r})$. In both $\K_I$ and $\K_{\wh{I}}$ the two missing faces intersect, so the generators of $\H^{*,I}$ and $\H^{*,\wh{I}}$ are indecomposable.
            
            \item $a_p \notin I$, $c_r\in I$, so
            \[
            I = \{a_0, b_0, b_1, c_r\}, \q \wh{I} = \{x, a_1, \ldots, a_p, c_0, c_1, \ldots, c_{r-1}\}
            \]
            and Lemma~\ref{lem:2-MF} gives $|\K_I| \simeq S^{1}$, $|\K_{\wh{I}}| \simeq S^{p+r-2}$ and $\H^{*,I} \cong \wt{H}^*(S^{6})$, $\H^{*,\wh{I}} \cong \wt{H}^*(S^{2p+2r})$. In both $\K_I$ and $\K_{\wh{I}}$ the two missing faces intersect, so the generators of $\H^{*,I}$ and $\H^{*,\wh{I}}$ are indecomposable.
            
            \item $a_p, c_r\in I$, so
            \[
            I = \{a_0, a_p, b_0, b_1, c_r\}, \q \wh{I} = \{x, a_1, \ldots, a_{p-1}, c_0, c_1, \ldots, c_{r-1}\},
            \]
            $|\K_I| \simeq S^{1}$, $|\K_{\wh{I}}| \simeq S^{p+r-2}$ and $\H^{*,I} \cong \wt{H}^*(S^{7})$, $\H^{*,\wh{I}} \cong \wt{H}^*(S^{2p+2r-1})$.
            The generators of $\H^{*,I}$ and $\H^{*,\wh{I}}$ are indecomposable by parts $b)$ and $a)$ of Lemma~\ref{lem:decomp}, respectively.
        \end{enumerate}

        \item $E_1 \not\ss \wh{I}$. Since $x \in \wh I$, we have $G_A \ss \wh{I}$ and $C \notin \MF(\K_{\wh{I}})$ (otherwise we contradict the assumption). Hence
        \[
        \wh{I} = \{x, a_1, \ldots, a_p\}, \q I = \{a_0, b_0, b_1, \ldots, b_q, c_0, c_1, \ldots, c_r\},
        \] 
        and $|\K_{\wh{I}}| \cong S^{p-1}$. We obtain $\H^{*,\wh{I}} \cong \wt{H}^*(S^{2p+1})$ and $\H^{*,I} \cong \wt{H}^*(S^{2q+2r+3})$.
        The generators of $\H^{*,\wh{I}}$ and $\H^{*,I}$ are indecomposable by parts $a)$ and $c)$ (with $v = a_0$) of Lemma~\ref{lem:decomp}, respectively.
    \end{itemize}

    \textit{Case 3}: $A, B \not\ss I$, $C \ss I$.
    We consider four cases according to which of the following vertices belong to $I$: $a_0, b_0$.
    \begin{enumerate}
        \item If $a_0 \notin I$, then $I$ can have only one missing face, $C$, so
        \[
        I = \{c_0, c_1, \ldots, c_r\}, \q \wh{I} = \{x, a_0, a_1, \ldots, a_p, b_0, b_1, \ldots, b_q\},
        \]
        and $|\K_I| \simeq S^{r-1}$. We obtain $\H^{*,I} \cong \wt{H}^*(S^{2r+1})$ and $\H^{*,\wh{I}} \cong \wt{H}^*(S^{2p+2q+3})$. Since $\K_I$ has only one missing face, the generator of $\H^{*,I}$ is indecomposable. The generator of $\H^{*,\wh{I}}$ decomposes in two ways when $q > 1$, and uniquely when $q=1$. Let us find all partitions $J_1 \sqcup J_2 = \wh{I}$ for which there is a nontrivial multiplication of the form $\H^{*,J_1} \ox \H^{*, J_2} \to \H^{*,\wh{I}}$.
        
        First suppose that $q>1$. The missing faces are given by $\MF(\K_{\wh{I}}) = \{A,B,T_a,T_b,G_A,G_B\}$ (see Table~\ref{tab:D-hoc}). Both $T_a$ and $G_B$ intersect all the others, so neither can be contained in either $J_1$ or $J_2$. If $G_A \ss J_1$, there are two possible partitions: ($J_1 = \{x, a_0, a_1, \ldots, a_p\}$, $J_2 = \{b_0, \ldots, b_q\}$) and ($J_1 = \{x, a_1, \ldots, a_p\}$, $J_2 = \{a_0, b_0, \ldots, b_q\}$). If $G_A$ is contained in neither $J_1$ nor $J_2$, the only two disjoint missing faces that remain are $A$ and $B$. We then obtain the partition ($A$, $\{x\} \cup B$), where $\{x\} \cup B$ is contractible.

        If $q=1$, the missing faces are given by $\MF(\K_{\wh{I}}) = \{A,B,T_a,G_A,G_B\}$, so the only possible partition is $J_1 = \{x, a_0, a_1, \ldots, a_p\}$, $J_2 = \{b_0, \ldots, b_q\}$. In this case the corresponding class has exactly one nontrivial decomposition.
        
        \item If $a_0 \in I$, $b_0 \notin I$, then $I$ can contain only one more missing face, $E_2$, and we obtain
        \[
        I = \{a_0, a_1, \ldots, a_{p-1}, c_0, c_1, \ldots, c_r\}, \q \wh{I} = \{x, a_p, b_0, b_1, \ldots, b_q\},
        \]
        and by Lemma~\ref{lem:2-MF} we have $|\K_I| \simeq S^{p+r-2}$, $|\K_{\wh{I}}| \simeq S^{q}$ and $\H^{*,I} \cong \wt{H}^*(S^{2p+2r})$, $\H^{*,\wh{I}} \cong \wt{H}^*(S^{2q+4})$. In both $\K_I$ and $\K_{\wh{I}}$ the two missing faces intersect, so the generators of $\H^{*,I}$ and $\H^{*,\wh{I}}$ are indecomposable.
        
        \item If $a_0 \in I$, $b_0 \in I$, then $\wh{I}$ can contain only the missing faces $G_A$ and $G_B$. Since we assumed $B \not\ss I$, only two possibilities remain:
        \begin{enumerate}
            \item $\wh{I} = \{x, a_p, b_1, b_2, \ldots, b_q\},\q I = \{a_0, a_1, \ldots, a_{p-1}, b_0, c_0, c_1, \ldots, c_r\}$,\\
            $|\K_{\wh{I}}| \simeq S^{q}$ and $\H^{*,\wh{I}} \cong \wt{H}^*(S^{2q+3})$ and $\H^{*,I} \cong \wt{H}^*(S^{2p+2r+1})$.
            The generators of $\H^{*,I}$ and $\H^{*,\wh{I}}$ are indecomposable by parts $b)$ and $a)$ of Lemma~\ref{lem:decomp}, respectively.
            
            \item $\wh{I} = \{x, a_1, \ldots, a_p, b_1, b_2, \ldots, b_q\}, \q I = \{a_0, b_0, c_0, c_1, \ldots, c_r\}$\\
            and by Lemma~\ref{lem:2-MF} we have $|\K_I| \simeq S^{r}$, $|\K_{\wh{I}}| \simeq S^{p+q-2}$ and $\H^{*,I} \cong \wt{H}^*(S^{2r+4})$, $\H^{*,\wh{I}} \cong \wt{H}^*(S^{2p+2q})$. In both $\K_I$ and $\K_{\wh{I}}$ the two missing faces intersect, so the generators of $\H^{*,I}$ and $\H^{*,\wh{I}}$ are indecomposable.
        \end{enumerate}
    \end{enumerate}

    \textit{Case 4}: $A, B, C \not\ss I$.
    
    First suppose that $q > 1$. Then the only possible missing faces in $I$ are $\{E_2,T_a,T_b,T_c\}$.
    We distinguish two cases:
    \begin{itemize}
        \item If $b_0 \notin I$, then by~\ref{prop:mf-combi}~$b)$ applied to $I$ we have
        \[
        I = \{a_0, a_1, \ldots, a_{p-1}, c_1, \ldots, c_r\}, \q \wh{I} = \{x, a_p, b_0, b_1, \ldots, b_q, c_0\}
        \]
        and $|\K_I| \cong S^{p+r-2}$. We obtain $\H^{*,I} \cong \wt{H}^*(S^{2p+2r-1})$ and $\H^{*,\wh{I}} \cong \wt{H}^*(S^{2q+5})$.
        The generators of $\H^{*,\wh{I}}$ and $\H^{*,I}$ are indecomposable by parts $b)$ and $a)$ of Lemma~\ref{lem:decomp}, respectively.
        
        \item If $b_0 \in I$, we again distinguish two possibilities:
        \begin{itemize}
            \item [$(a)$] If $E_2 \ss I$, then $a_p, c_0 \notin I$ by assumption, and $\wh{I} \ss \{x, a_p, b_1, \ldots, b_q, c_0\}$. Thus if $\{b_1, \ldots, b_q\} \not\ss \wh{I}$, then $\MF(\K_{\wh{I}}) = \varnothing$, leaving only one possibility:
            \[
            I = \{a_0, a_1, \ldots, a_{p-1}, b_0, c_1, \ldots, c_r\}, \q \wh{I} = \{x, a_p, b_1, \ldots, b_q, c_0\},
            \]
            and by Lemma~\ref{lem:2-MF} we have $|\K_I| \simeq S^{p+r-2}$, $|\K_{\wh{I}}| \simeq S^{q}$ and $\H^{*,I} \cong \wt{H}^*(S^{2p+2r})$, $\H^{*,\wh{I}} \cong \wt{H}^*(S^{2q+4})$. In both $\K_I$ and $\K_{\wh{I}}$ the two missing faces intersect, so the generators of $\H^{*,I}$ and $\H^{*,\wh{I}}$ are indecomposable.
            
            \item [$(b)$] If $E_2 \not\ss I$, then $\MF(\K_I) \ss$ $\{T_a, T_b, T_c\}$ and $I \ss \{a_0, a_p, b_0, b_q, c_r\}$. Every nonempty subcollection of missing faces is possible here, and the corresponding full subcomplexes can be computed explicitly:
            \begin{enumerate}
                \item $I = \{a_0, b_0, a_p\}$, $|\K_I| \simeq S^1$ and $\H^{*,I} \cong \wt{H}^*(S^{5})$.
                The generators of $\H^{*,\wh I}$ and $\H^{*,I}$ are indecomposable by parts $b)$ and $a)$ of Lemma~\ref{lem:decomp}, respectively.
                
                \item $I = \{a_0, b_0, b_q\}$, $|\K_I| \simeq S^1$ and $\H^{*,I} \cong \wt{H}^*(S^{5})$.
                The generators of $\H^{*,I}$ and $\H^{*,\wh I}$ are indecomposable by parts $a)$ and $c)$ (with $v = b_1$) of Lemma~\ref{lem:decomp}, respectively.
                
                \item $I = \{a_0, b_0, c_r\}$, $|\K_I| \simeq S^1$ and $\H^{*,I} \cong \wt{H}^*(S^{5})$.
                The generators of $\H^{*,\wh I}$ and $\H^{*,I}$ are indecomposable by parts $b)$ and $a)$ of Lemma~\ref{lem:decomp}, respectively.
                
                \item $I = \{a_0, b_0, a_p, b_q\}$, $|\K_I| \simeq S^1$ and $\H^{*,I} \cong \wt{H}^*(S^{6})$. Both $\K_I$ and $\K_{\wh{I}}$ satisfy the condition in part $b)$ of Lemma~\ref{lem:2-MF}, so the generators of $\H^{*,I}$ and $\H^{*,\wh{I}}$ are indecomposable.
                
                \item $I = \{a_0, b_0, b_q, c_r\}$, $|\K_I| \simeq S^1$ and $\H^{*,I} \cong \wt{H}^*(S^{6})$. Both $\K_I$ and $\K_{\wh{I}}$ satisfy the condition in part $b)$ of Lemma~\ref{lem:2-MF}, so the generators of $\H^{*,I}$ and $\H^{*,\wh{I}}$ are indecomposable.
                
                \item $I = \{a_0, b_0, c_r, a_p\}$, $|\K_I| \simeq S^1$ and $\H^{*,I} \cong \wt{H}^*(S^{6})$. Both $\K_I$ and $\K_{\wh{I}}$ satisfy the condition in part $b)$ of Lemma~\ref{lem:2-MF}, so the generators of $\H^{*,I}$ and $\H^{*,\wh{I}}$ are indecomposable.
                
                \item $I = \{a_0, a_p, b_0, b_q, c_r\}$, $|\K_I| \simeq S^1$ and $\H^{*,I} \cong \wt{H}^*(S^{7})$.
                The generators of $\H^{*,I}$ and $\H^{*,\wh I}$ are indecomposable by parts $b)$ and $a)$ of Lemma~\ref{lem:decomp}, respectively.
            \end{enumerate}
        \end{itemize}
    \end{itemize}
    For $q=1$ the set $T_b$ is not a missing face, and the condition $B\not\ss I$ precludes the simultaneous inclusion in $I$ of the vertices $b_0,b_1$. Thus only the following rows remain from Case~4 above:
    \[
    A_-\cup C_+,\quad
    A_-\cup\{b_0\}\cup C_+,\quad
    T_a,\quad T_c,\quad T_a\cup T_c.
    \]
    The rows $T_a\cup T_b$, $T_b\cup T_c$ and $T_a\cup T_b\cup T_c$ for $q=1$ were already considered and counted in Case~2, since the corresponding sets contain $B$.

    We have now listed all pairs of nontrivial full subcomplexes and studied the nontrivial multiplications in $\H^{*,*}(\K)$.
    Products of classes paired by Poincar\'e duality give the fundamental class. For $q>1$ the decompositions of the fundamental class into a product of three classes of positive degree are the following:
    \[\begin{gathered}
    \H^{p-1, \{x\} \cup A} \ox \H^{q-1, B} \ox \H^{r-1, C} \longrightarrow \H^{p+q+r-1, [m]}\q \text{ and }\\
    \H^{p-1, \{x\} \cup A_+} \ox \H^{q-1, \{a_0\} \cup B} \ox \H^{r-1, C} \longrightarrow \H^{p+q+r-1, [m]}.
    \end{gathered}\]
    Pairing the remaining dual classes and taking these decompositions into account gives the stated formula for $q>1$.

    For $q=1$ the second decomposition is absent and only the first remains,
    \[
    \H^{p-1,\{x\}\cup A}\ox \H^{0,B}\ox \H^{r-1,C}\longrightarrow \H^{p+r,[m]},
    \]
    so the first factor in the formula for $q>1$ is replaced by $S^{2p+2}\times S^3\times S^{2r+1}$.
    Substituting $q=1$ and collecting summands of equal dimensions gives the formula for $q=1$ in the statement of the theorem.
\end{proof}

\begin{rem}
    The author does not know whether, for $q=1$, the moment-angle manifold $\Z_{D_{p,q,r}}$ is diffeomorphic to a connected sum of products of spheres.
\end{rem}

In the special case $Q^d = D_{d-2,1,1}$ we can establish a diffeomorphism.
\begin{thm}\label{prop:D-I-I-diff}
    For every $d \geq 4$ there exists a simple $d$-dimensional polytope $Q^d$ for which there is a diffeomorphism
    \[
    \Z_{Q^d} \cong S^3 \x S^3 \x S^{2d-2} \# (S^5 \x S^{2d-1})^{\#4} \# (S^6 \x S^{2d-2})^{\#8} \# (S^7 \x S^{2d-3})^{\#4}.
    \]
\end{thm}
\begin{proof}
    We take a special case of the polytopes constructed in~\ref{constr:D_pqr}, namely $Q^d = D_{d-2,1,1}$.
    Set $n=d-2$, $m=n+6=d+4$ and denote by $\K_d$ the nerve complex of $Q^d$.

    To prove the diffeomorphism we follow the proof of~\cite[Theorem~4.2]{kov-pa2}.
    The construction of a smooth manifold $\mc Q$ with boundary $\6\mc Q=\Z_{Q^d}$ given there carries over verbatim to the present case, since the dimension of the polytope plays no role at this stage of the proof.
    Following that construction, take the polyhedral product
    $\mc Q=(\bm X,\bm A)^{\K_d}$ associated with the collection of pairs
    \[
    (X_{a_1},A_{a_1})=(D^3_+,S^2_+),\qquad
    (X_j,A_j)=(D^2,S^1)\quad\text{for }j\neq a_1.
    \]
    Since the pair $(D^3_+,S^2_+)$ is contractible, we have a homotopy equivalence
    \[
    \mc Q\simeq (D^2,S^1)^{(\K_d)_{[m]\sm\{a_1\}}} = \Z_{(\K_d)_{[m]\sm\{a_1\}}}.
    \]
    Moreover, the natural retraction $\Z_{\K_d}\to\Z_{(\K_d)_{[m]\sm\{a_1\}}}$ shows that the inclusion $\6\mc Q = \Z_{Q^d} \hookrightarrow \mc Q$ induces an epimorphism in homology. The simple connectivity of $\mc Q$ and $\6\mc Q$ follows by the same arguments as in~\cite{kov-pa2}.

    Thus, to apply the theorem of~\cite[Theorem~A1.1]{gi-lo13}, \cite[Theorem~2.1]{iriy18}, it remains to represent generators of the positive-degree homology groups of $\mc Q$ by embedded closed submanifolds with trivial normal bundles.

    Since $H_*(\mc Q)\cong \H_{*,*}((\K_d)_{[m]\sm\{a_1\}})$ by Theorem~\ref{Hochster}, it suffices to consider the nonzero groups $\H_{*,I}(\K_d)$ for subsets $I \ss [m]\sm\{a_1\}$. By Poincar\'e duality (see~\eqref{aldua}), it is convenient to consider the corresponding pairs of complementary sets $(I,\wh I)$. We classified all such pairs in Theorem~\ref{prop:D_pqr-cohomology} for the polytope $D_{p,q,r}$, of which $Q^d = D_{d-2,1,1}$ is a special case. The pairs $(I,\wh I)$ for which the corresponding homology groups are nonzero are listed in Table~\ref{tab:Q-hoc-common}, which restates for $Q^d$ the results of Tables~\ref{tab:D-hoc} and~\ref{tab:D-hoc-q1}. Of the two full subcomplexes $\K_I$ and $\K_{\wh I}$, the one that does not contain the vertex $a_1$ (and hence corresponds to the relevant homology group of $\mc Q$) is assigned a type in the last column according to the complexes in Fig.~\ref{fig:subcomplex}. The notation $C_4$ denotes a cycle of length four.
\begingroup
\small
\setlength{\tabcolsep}{2pt}
\renewcommand{\arraystretch}{1.16}
\begin{longtable}{@{}p{.18\textwidth}p{.17\textwidth}p{.23\textwidth}p{.23\textwidth}p{.17\textwidth}@{}}
\caption{Nontrivial pairs of full subcomplexes for $Q^d$.
}\label{tab:Q-hoc-common}\\
\hline
$I$ & $\MF(\K_I)$ & $\widehat I$ & $\MF(\K_{\widehat I})$ & Type\\
\hline
\endfirsthead
\hline
$I$ & $\MF(\K_I)$ & $\widehat I$ & $\MF(\K_{\widehat I})$ & Type\\
\hline
\endhead
\hline
\multicolumn{5}{r}{\small Continued on the next page.}\\
\endfoot
\hline
\endlastfoot

\multicolumn{5}{l}{\textbf{The summand with three factors $S^3\times S^3\times S^{2n+2}$.}}\\
$B$ 
& $\{B\}$ & $\{x\}\cup A\cup C$ & $\{A,C,E_1,E_2,G_A\}$ & $\K_I=\partial\Delta^1$\\

$C$ & $\{C\}$ & $\{x\}\cup A\cup B$ & $\{A,B,T_a,G_A,G_B\}$ & $\K_I=\partial\Delta^1$\\

$B\cup C$ & $\{B,C\}$ & $\{x\}\cup A$ & $\{A,G_A\}$ & $\K_I=C_4$\\
\hline

\multicolumn{5}{l}{\textbf{Four pairs of degrees $(7,2n+1)$.}}\\
$A$ & $\{A\}$ & $\{x\}\cup B\cup C$ & $\{B,C,G_C\}$ & $\K_{\widehat I}$ of type $(d)$\\

$\{a_0, a_n, c_1\}\cup B$ & $\{T_a,B,T_c\}$ & $\{x, a_1, \ldots, a_{n-1}, c_0\}$ & $\{E_1\}$ & $\K_I$ of type $(c)$\\

$\{a_0\}\cup B\cup C$ & $\{B,C,T_c\}$ & $\{x\}\cup A_+$ & $\{G_A\}$ & $\K_I$ of type $(d)$\\

$A_-\cup C_+$ & $\{E_2\}$ & $\{x, a_n,c_0\}\cup B$ & $\{B,G_B,G_C\}$ & $\K_{\widehat I}$ of type $(c)$\\
\hline

\multicolumn{5}{l}{\textbf{Eight pairs of degrees $(6,2n+2)$.}}\\
$A\cup C_+$ & $\{A,E_2\}$ & $\{x, c_0\}\cup B$ & $\{B,G_C\}$ & $\K_{\widehat I}$ of type $(a)$\\

$A\cup\{b_0\}$ & $\{A,T_a\}$ & $\{x, b_1\}\cup C$ & $\{C,G_C\}$ & $\K_{\widehat I}$ of type $(a)$\\

$\{a_0, a_n\}\cup B$ & $\{T_a,B\}$ & $\{x, a_1, \ldots, a_{n-1}\}\cup C$ & $\{C,E_1\}$ & $\K_I$ of type $(a)$\\

$\{a_0, c_1\} \cup B$ & $\{B,T_c\}$ & $\{x, c_0\}\cup A_+$ & $\{E_1,G_A\}$ & $\K_I$ of type $(a)$\\

$\{a_0,b_0\}\cup C$ & $\{C,T_c\}$ & $\{x, b_1\}\cup A_+$ & $\{G_A,G_B\}$ & $\K_I$ of type $(a)$\\

$A_-\cup C$ & $\{C,E_2\}$ & $\{x, a_n\}\cup B$ & $\{B,G_B\}$ & $\K_{\widehat I}$ of type $(a)$\\

$A_-\cup\{b_0\}\cup C_+$ & $\{E_2,T_c\}$ & $\{x, a_n,b_1, c_0\}$ & $\{G_B,G_C\}$ & $\K_{\widehat I}$ of type $(b)$\\

$\{a_0, a_n, b_0, c_1\}$ & $\{T_a,T_c\}$ & $[m]\setminus \{a_0, a_n, b_0, c_1\}$ & $\{E_1,G_C\}$ & $\K_{I}$ of type $(b)$\\
\hline

\multicolumn{5}{l}{\textbf{Four pairs of degrees $(5,2n+3)$.}}\\
$A\cup\{b_0, c_1\}$ & $\{A,E_2,T_a,T_c\}$ & $\{x, b_1, c_0\}$ & $\{G_C\}$ & $\K_{\widehat I}=\partial\Delta^2$\\

$A_-\cup\{b_0\}\cup C$ & $\{C,E_2,T_c\}$ & $\{x, a_n,b_1\}$ & $\{G_B\}$ & $\K_{\widehat I}=\partial\Delta^2$\\

$\{a_0, a_n, b_0\}$ & $\{T_a\}$ & $[m]\setminus \{a_0, a_n, b_0\}$ & $\{C,E_1,G_C\}$ & $\K_{ I}=\partial\Delta^2$\\

$\{a_0, b_0, c_1\}$ & $\{T_c\}$ & $[m]\setminus \{a_0, b_0, c_1\}$ & $\{E_1,G_A,G_B,G_C\}$ & $\K_I=\partial\Delta^2$\\
\end{longtable}
\endgroup

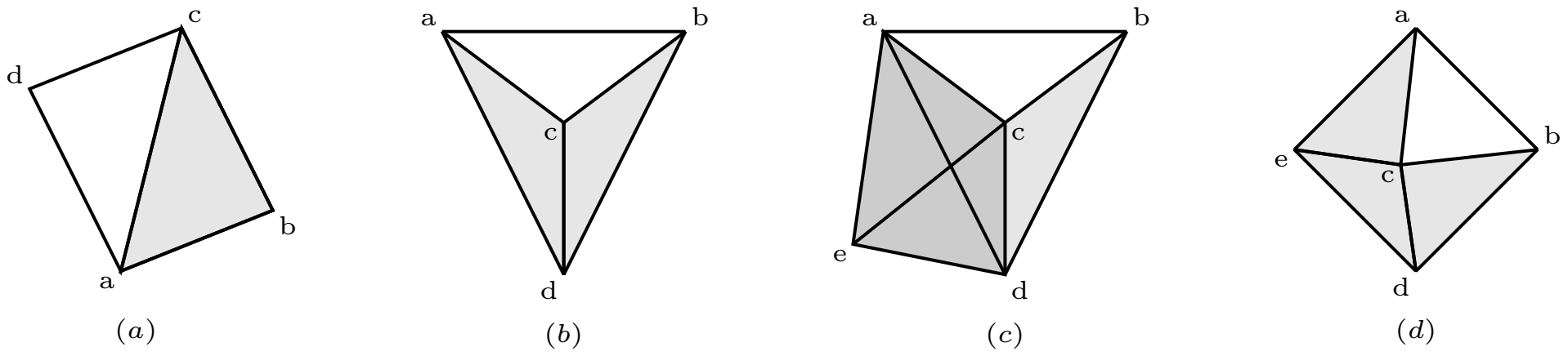
\begin{figure}[htbp]
    \centering
    \tikzset{every picture/.style={line width=0.75pt, x=1pt,y=1pt,scale=0.7, baseline=(current bounding box.center)}}

\begin{tikzpicture}

\coordinate (A) at (30,0);  
\coordinate (B) at (80,20); 
\coordinate (C) at (50,80); 
\coordinate (D) at (0,60);  

\draw (A) -- (B) -- (C) -- (D) -- (A) -- (C);    
\filldraw [black, fill=black, fill opacity=0.1] (A) -- (B) -- (C) -- cycle;

\begin{scope}[every node/.style={font=\tiny, inner sep=1pt}]
\node[below left] at (A) {a};
\node[below right] at (B) {b};
\node[above right] at (C) {c};
\node[above left] at (D) {d};

\node[] at (35, -20) {$(a)$};
\end{scope}

\end{tikzpicture}
\hfill
\begin{tikzpicture}

\coordinate (A) at (0,80);  
\coordinate (B) at (80,80); 
\coordinate (C) at (40,50); 
\coordinate (D) at (40,0);  

\draw (A) -- (B);   
\filldraw [black, fill=black, fill opacity=0.1, miter limit=2] (A) -- (C) -- (D) -- cycle;
\filldraw [black, fill=black, fill opacity=0.1, miter limit=2] (B) -- (C) -- (D) -- cycle;

\begin{scope}[every node/.style={font=\tiny, inner sep=1pt}]
\node[above left] at (A) {a};
\node[above right] at (B) {b};
\node[below left] at (C) {c};
\node[below left] at (D) {d};

\node[] at (40, -20) {$(b)$};
\end{scope}

\end{tikzpicture}
\hfill
\begin{tikzpicture}

\coordinate (A) at (0,80);  
\coordinate (B) at (80,80); 
\coordinate (C) at (40,50); 
\coordinate (D) at (40,0);  
\coordinate (E) at (-10,10);  

\draw (D) -- (A) -- (B);   
\draw (C) -- (E);   
\filldraw [black, fill=black, fill opacity=0.1, miter limit=2] (C) -- (B) -- (D);
\filldraw [black, fill=black, fill opacity=0.2, miter limit=2] (A) -- (E) -- (D) -- (C) -- cycle;


\begin{scope}[every node/.style={font=\tiny, inner sep=1pt}]
\node[above left] at (A) {a};
\node[above right] at (B) {b};
\node[below right] at (C) {c};
\node[below right] at (D) {d};
\node[below left] at (E) {e};

\node[] at (40, -20) {$(c)$};
\end{scope}

\end{tikzpicture}
\hfill
\begin{tikzpicture}

\coordinate (A) at (40,80);  
\coordinate (B) at (80,40); 
\coordinate (C) at (35,35); 
\coordinate (D) at (40,0);  
\coordinate (E) at (0,40);  

\draw (A) -- (B);   
\filldraw [black, fill=black, fill opacity=0.1, miter limit=2] (A) -- (C) -- (E) -- cycle;
\filldraw [black, fill=black, fill opacity=0.1, miter limit=2] (D) -- (C) -- (E) -- cycle;
\filldraw [black, fill=black, fill opacity=0.1, miter limit=2] (D) -- (C) -- (B) -- cycle;

\begin{scope}[every node/.style={font=\tiny, inner sep=1pt}]
\node[above left] at (A) {a};
\node[above right] at (B) {b};
\node[below left] at (C) {c};
\node[below left] at (D) {d};
\node[below left] at (E) {e};

\node[] at (40, -20) {$(d)$};
\end{scope}

\end{tikzpicture}
    \caption{Types of subcomplexes of $\K_d$.}
    \label{fig:subcomplex}
\end{figure}

    The first three rows of Table~\ref{tab:Q-hoc-common} correspond to the sets $B$, $C$ and $B\cup C$. The two classes of degree $3$ and the class of degree $6$ corresponding to these three rows are realised simultaneously by the submanifold $X_0=\Z_{C_4}\cong S^3\times S^3$ of $\6\mc Q=\Z_{Q^d}$. Since $\dim\mc Q=2d+5\ge13$, the normal bundle of the embedding $X_0\hookrightarrow\mc Q$ is trivial by~\cite[Lemma~4.4]{kov-pa2}.

    All remaining rows of the table correspond to full subcomplexes of types $(a)$--$(d)$ in Fig.~\ref{fig:subcomplex}. Their homology groups are generated by classes corresponding to missing faces. By~\cite[Lemma~3.8, Lemma~4.5]{kov-pa2} each such class is represented by an embedded sphere with trivial normal bundle in $\6\mc Q$. The normal bundle of the boundary $\6\mc Q$ in $\mc Q$ is trivial, so the normal bundles of these spheres in $\mc Q$ are also trivial.

    We have thus obtained a finite collection of closed smooth submanifolds of $\6\mc Q$ representing all generators of the positive-degree homology groups of $\mc Q$ and having trivial normal bundles in $\mc Q$. As in the proof of~\cite[Theorem~4.2]{kov-pa2}, we may assume that they are pairwise disjoint. For each submanifold $X_j$ choose a distinct sufficiently small positive number $c_j$ and consider its image under the embedding
    \[
    X_j\hookrightarrow
    \mc Q\cap\{x=c_j\}\cong\Z_{Q^d}
    \hookrightarrow\mc Q.
    \]
    For distinct values of $c_j$ the resulting submanifolds are disjoint.

    Finally, Table~\ref{tab:Q-hoc-common} shows that all nonzero positive-dimensional groups $H_i(\mc Q)$ are concentrated in degrees at most $2n+3=2d-1$. In particular, $H_i(\mc Q)=0$ for $i\geq 2d+3$.
    Writing $N=\dim\6\mc Q=2d+4$, we see that this is precisely the condition $H_i(\mc Q)=0$ for $i\ge N-1$ required in the theorem of~\cite[Theorem~A1.1]{gi-lo13}, \cite[Theorem~2.1]{iriy18}. All the other hypotheses of that theorem follow from the construction of $\mc Q$ and the results cited above. Consequently,
    \[
    \Z_{Q^d} \cong \6\mc Q\cong
    \#_j\bigl(X_j\times S^{2d+4-\dim X_j}\bigr).
    \]
    Substituting $X_0\cong S^3\times S^3$ and noting that the other submanifolds are spheres, we obtain from the table
    \[
    \Z_{Q^d}\cong
    S^3\times S^3\times S^{2d-2}
    \#(S^5\times S^{2d-1})^{\#4}
    \#(S^6\times S^{2d-2})^{\#8}
    \#(S^7\times S^{2d-3})^{\#4},
    \]
    as required.
\end{proof}

\begin{rem}
    The preceding proof does not carry over directly to the general case of Theorem~\ref{prop:D_pqr-cohomology}. The main difficulty is that in this case some full subcomplexes have homology that is not generated by classes corresponding to missing faces.
\end{rem}

\begin{rem}
    It would also be interesting to combine the two constructions considered in this paper. More precisely, starting from the polytope $Q^d$ and using operations analogous to those in Construction~\ref{constr:P_n}, can one construct a family of simple $d$-dimensional polytopes with an arbitrary number of facets $m\geq d+4$ whose moment-angle manifolds are diffeomorphic to connected sums of products of spheres with a product of three spheres as a summand?
\end{rem}

\section{On the Bosio--Meersseman conjecture}
\label{sec:BM}

Recall that a simplicial sphere $\K$ of dimension $n-1$ is called \emph{neighbourly} if every subset of its vertices of cardinality at most $\lfloor n/2\rfloor$ is a simplex. In particular, a four-dimensional simplicial sphere is neighbourly if and only if its one-skeleton is a complete graph.

A simplicial sphere $\K$ is called \emph{starshaped} if it is the underlying simplicial complex of a complete simplicial fan.

In this section we construct a neighbourly starshaped simplicial sphere with a full subcomplex whose homology has torsion (see~\cite[remark following Proposition~6.2]{kov-pa2}).

\begin{thm}\label{thm:neighborly-starshaped}
There exists a neighbourly starshaped simplicial $4$-sphere on $12$ vertices containing two disjoint copies of the minimal triangulation of $\mathbb RP^2$ as full subcomplexes.
\end{thm}

\begin{proof}
Consider the minimal triangulation $\K$ of the real projective plane on the vertex set $[6]$ with the following maximal simplices (see Fig.~\ref{fig:triang-RP2}):
\[
    \begin{array}{ccccc}
        126 & 236 & 346 & 456 & 156 \\
        124 & 235 & 134 & 245 & 135.
    \end{array}
\]
Here and below we abbreviate a simplex by listing its vertices.

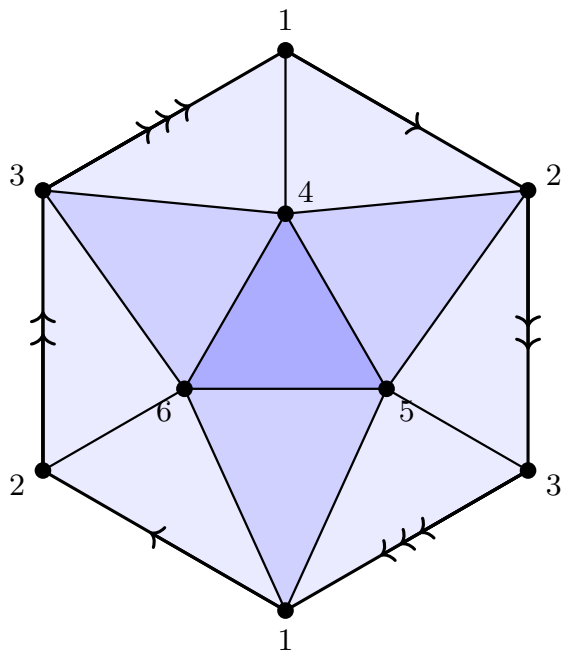
\begin{figure}[htbp]
    \centering
    \scalebox{0.65}{

\begin{tikzpicture}[
    scale=0.95,
    vertex/.style={circle,fill=black,inner sep=1.7pt},
    edge/.style={black,line width=0.65pt},
    boundary/.style={black,line width=0.9pt},
    every node/.style={font=\small}
]

\coordinate (A1) at (90:3);
\coordinate (A2) at (30:3);
\coordinate (A3) at (-30:3);
\coordinate (B1) at (-90:3);
\coordinate (B2) at (-150:3);
\coordinate (B3) at (150:3);

\coordinate (V4) at (90:1.25);
\coordinate (V5) at (-30:1.25);
\coordinate (V6) at (-150:1.25);

\fill[blue!8]
    (A1)--(A2)--(V4)--cycle;
\fill[blue!8]
    (A3)--(B1)--(V5)--cycle;
\fill[blue!8]
    (B2)--(B3)--(V6)--cycle;

\fill[blue!8]
    (A2)--(A3)--(V5)--cycle;
\fill[blue!8]
    (B1)--(B2)--(V6)--cycle;
\fill[blue!8]
    (B3)--(A1)--(V4)--cycle;

\fill[blue!18]
    (A2)--(V4)--(V5)--cycle;
\fill[blue!18]
    (B1)--(V5)--(V6)--cycle;
\fill[blue!18]
    (B3)--(V6)--(V4)--cycle;

\fill[blue!32]
    (V4)--(V5)--(V6)--cycle;

\draw[edge] (V4)--(V5)--(V6)--cycle;

\draw[edge] (B3)--(V4)--(A1);
\draw[edge] (V4)--(A2);

\draw[edge] (A2)--(V5)--(A3);
\draw[edge] (V5)--(B1);

\draw[edge] (B1)--(V6)--(B2);
\draw[edge] (V6)--(B3);

\draw[boundary]
    (A1)--(A2)--(A3)--(B1)--(B2)--(B3)--cycle;

\foreach \a/\b in {A1/A2,B1/B2}{
    \draw[->,line width=0.9pt]
        (\a)--($(\a)!0.56!(\b)$);
}
\foreach \a/\b in {A2/A3,B2/B3}{
    \foreach \t in {0.49,0.57}{
        \draw[->,line width=0.9pt]
            (\a)--($(\a)!\t!(\b)$);
    }
}
\foreach \a/\b in {A3/B1,B3/A1}{
    \foreach \t in {0.45,0.53,0.61}{
        \draw[->,line width=0.9pt]
            (\a)--($(\a)!\t!(\b)$);
    }
}

\foreach \v in {A1,A2,A3,B1,B2,B3,V4,V5,V6}{
    \node[vertex] at (\v) {};
}

\foreach \v/\n/\ang in {
    A1/1/90,A2/2/30,A3/3/-30,
    B1/1/-90,B2/2/-150,B3/3/150}{
    \node at ($(\v)+(\ang:0.32)$) {$\n$};
}

\node[above right] at (V4) {$4$};
\node[below right] at (V5) {$5$};
\node[below left]  at (V6) {$6$};

\end{tikzpicture}}
    \caption{The minimal triangulation of $\mb{R}P^2$.}
    \label{fig:triang-RP2}
\end{figure}

We use the construction of Bier spheres (see~\cite{BPSZ}).
Since $\K$ is Alexander self-dual, the corresponding Bier sphere has the form
\[
    \mc B=\operatorname{Bier}(\K) = \K*_{\Delta}\K
    = \{I\sqcup\overline J\mid
    I,J\in \K,\ I\cap J=\varnothing\},
\]
where $\overline J=\{\bar j\mid j\in J\}$.
The polytopality of this simplicial $4$-sphere on the vertex set $[6]\sqcup\overline{[6]}$ was proved by Jevti\'c, Timotijevi\'c and \v{Z}ivaljevi\'c~\cite[Theorem~4.2]{JTZ2}.

Note that the only missing edges of the sphere $\mc B$ are $e_i=\{i,\bar i\}$ for $i\in[6]$. Our aim is to add all these edges by bistellar moves while preserving both full subcomplexes $\mc B_{[6]}$ and $\mc B_{\overline{[6]}}$ as well as the starshapedness of the sphere.

Consider the following simplices of $\mc B$:
\[
    \begin{array}{lll}
        \sigma_1=34\bar5\bar6, &
        \sigma_2=16\bar4\bar5, &
        \sigma_3=25\bar4\bar6, \\[2pt]
        \sigma_4=12\bar3\bar6, &
        \sigma_5=13\bar2\bar4, &
        \sigma_6=23\bar1\bar5.
    \end{array}
\]
It follows directly from the description of $\mc B$ that $\link_{\mc B}\sigma_i=\partial e_i$ for all $i\in[6]$.
Perform the six bistellar moves
\begin{equation}\label{eq:bier-moves}
    \bmv{\sigma_i}\colon \sigma_i \ast \partial e_i
    \longmapsto
    \partial\sigma_i \ast e_i,
    \qquad i\in[6].
\end{equation}

The supports of these moves have pairwise disjoint interiors.
Indeed, every maximal simplex of $\mc B$ contains exactly five distinct indices, and the maximal simplices of the subcomplexes $\sigma_i\ast\6 e_i$, $i=1,\ldots,6$, omit the indices $2,3,1,5,6,4$, respectively. Thus no maximal simplex is involved in two distinct moves.
Since each move preserves the boundary of its support, all the moves~\eqref{eq:bier-moves} can be performed in any order.

Denote the resulting simplicial sphere by~$\mc S$. Each move adds the missing edge $e_i$ while preserving all existing edges. Hence the sphere $\mc S$ is neighbourly. Moreover, every deleted simplex contains $\sigma_i$ and every added simplex contains $e_i$ for some $i\in[6]$. Thus both full subcomplexes are preserved:
\[
    \mc S_{[6]} = \mc B_{[6]}\cong \K,\qquad
    \mc S_{\overline{[6]}} = \mc B_{\overline{[6]}}\cong \K.
\]

We now prove that the sphere $\mc S$ is starshaped.
Denote by $u_1,\ldots,u_6$ the images of the standard basis vectors in the space
\[
    V=\mathbb R^6/\langle(1,1,1,1,1,1)\rangle.
\]
By~\cite[Theorem~3.5]{JTZ}, the configuration of vectors $a_i = u_i$, $a_{\bar i} = -u_i$ for $i\in[6]$ defines a complete simplicial fan with underlying simplicial complex $\mc B$.

We perturb this configuration as follows.
Fix $a_i = u_i$, $i \in [6]$, and determine the vectors $a_{\bar i}$ from the system of linear equations
\begin{equation}\label{eq:bier-perturbation}
    a_i+a_{\bar i}
    =\varepsilon\sum_{v\in\sigma_i}a_v,
    \qquad i\in[6].
\end{equation}
For $\varepsilon = 0$ the coefficient matrix of this system in the unknowns $a_{\bar1},\ldots,a_{\bar6}$ is the identity. Hence for sufficiently small $\varepsilon>0$ the system has a unique solution, with $a_{\bar i}=-u_i+O(\varepsilon)$. Denote the resulting configuration by $A_\varepsilon$.

We show that for sufficiently small $\varepsilon>0$ the perturbed configuration $A_\varepsilon$ still defines a complete simplicial fan with underlying complex $\mc B$.
To this end we use the criterion in~\cite[Theorem~4.4]{pa-25}.
Choose a Gale dual configuration $\Gamma_\varepsilon$ depending continuously on $\varepsilon$.
For any two maximal simplices $I,J\in \mc B$, at $\varepsilon=0$ we have
\[
    \oname{relint}\oname{cone}
    (\Gamma_0)_{\wh I}
    \cap
    \oname{relint}\oname{cone}
    (\Gamma_0)_{\wh J}
    \ne\varnothing.
\]
By Gale duality the configurations $(\Gamma_0)_{\wh I}$ and $(\Gamma_0)_{\wh J}$ are both bases of $\mathbb R^7$, since $(A_0)_I$ and $(A_0)_J$ are bases of $\mathbb R^5$. Thus the relative interiors of the corresponding cones continue to have a nonempty intersection under sufficiently small perturbations of their generators.
Since there are finitely many pairs of maximal simplices, this condition holds simultaneously for all pairs for sufficiently small $\varepsilon>0$.

Hence, by the criterion in~\cite[Theorem~4.4]{pa-25}, the configuration $A_\varepsilon$ also defines a simplicial fan with underlying complex $\mc B$. This fan is complete since $\mc B$ is a simplicial $4$-sphere. Fix such a choice of $\varepsilon>0$ and set $A=A_\varepsilon$.

We now show that the chosen perturbation allows us to realise all the bistellar moves~\eqref{eq:bier-moves} geometrically.
The equations~\eqref{eq:bier-perturbation} imply that
\[
    \oname{relint}\oname{cone} A_{e_i}
    \cap
    \oname{relint}\oname{cone} A_{\sigma_i}
    \ne\varnothing.
\]
Moreover, the six vectors indexed by $\sigma_i\sqcup e_i$ form a minimally linearly dependent set, since they have rank~$5$ and all coefficients in the dependence~\eqref{eq:bier-perturbation} are nonzero.
By~\cite[Lemma~1.13]{Santos}, the complexes $\sigma_i \ast \6 e_i$ and $\6\sigma_i \ast e_i$ define two simplicial triangulations of the same convex cone $\oname{cone} A_{\sigma_i\sqcup e_i}$ that agree on its boundary. Thus replacing one triangulation by the other preserves the support of the fan.

Performing all six replacements gives a complete simplicial fan with underlying complex $\mc S$.
Hence the sphere $\mc S$ is starshaped.
\end{proof}

\begin{prop}
Every simplicial $4$-sphere containing a triangulation of $\mathbb RP^2$ as a full subcomplex has at least $12$ vertices.
\end{prop}
\begin{proof}
    Indeed, let $\mc L$ be an arbitrary triangulation of $S^4$ on $m < 12$ vertices containing $\K$ as a full subcomplex, and let $\K'$ be the full subcomplex of $\mc L$ on the complementary vertices. By Alexander duality~\eqref{aldua} we have
\[
    H_1(\K';\mathbb Z)
    \cong H^2(\K;\mathbb Z)
    \cong\mathbb Z/2.
\]

On the other hand, $\K'$ has at most five vertices, and any simplicial complex on at most five vertices other than a full simplex embeds in $\6\Delta^4\cong S^3$. By Alexander duality its second integral cohomology group is torsion-free, since $\wt{H}^2(\K';\mathbb Z) \cong \wt{H}_0(S^3 \sm \K';\mathbb Z)$. The universal coefficient theorem then implies that its first homology group is also torsion-free. This contradicts $H_1(\K';\mathbb Z) \cong\mathbb Z/2$, so $m \geq 12$.
\end{proof}



\begin{corr}\label{cor:BM-counterexample}
There exists a neighbourly starshaped simplicial $4$-sphere $\mc S$ on $12$ vertices for which the group $H^9(\Z_{\mc S};\,\mathbb Z)$ contains a direct summand isomorphic to $(\mathbb Z/2)^2$. In particular, the moment-angle manifold $\Z_{\mc S}$ is not homotopy equivalent to a connected sum of products of spheres.
\end{corr}

\begin{proof}
For the sphere $\mc S$ constructed in the proof of Theorem~\ref{thm:neighborly-starshaped} we have
\[
    \H^{2, [6]}(\mc S;\mathbb Z)
    \cong
    \H^{2, [\overline{[6]}}(\mc S;\mathbb Z)
    \cong
    \wt H^2(\mathbb RP^2;\mathbb Z)
    \cong\mathbb Z/2.
\]
By Theorem~\ref{Hochster} these two groups are direct summands of $H^9(\Z_{\mc S};\mathbb Z)$. It remains to observe that the integral cohomology of a connected sum of products of spheres is torsion-free.
\end{proof}

Thus the Bosio--Meersseman conjecture cannot be extended to the class of all neighbourly starshaped spheres. In particular, the torsion-free hypothesis
in~\cite[Proposition~6.2]{kov-pa2} is essential.

\begin{rem}\label{rem:bier-nonprojective}
The fan constructed in the proof of Theorem~\ref{thm:neighborly-starshaped} with underlying complex $\mc S$ is not the normal fan of a convex polytope.

Indeed, suppose that it is the normal fan of a polytope
\[
    P=\{x\in V^*\mid \langle a_v,x\rangle\leq h_v,\quad v\in[6]\sqcup\overline{[6]}\},
\]
where, by translating the origin into the interior of $P$, we may assume that all $h_v$ are positive. Since $e_i\in\mc S$, there is a point $x_i \in F_i \cap F_{\bar i}$ in the intersection of the facets corresponding to the vertices $i$ and $\bar i$.
Setting $H=\max_v h_v$ and using~\eqref{eq:bier-perturbation}, we obtain for $x_i$
\[
    h_i+h_{\bar i} = \langle a_i+a_{\bar i},x_i\rangle
    =\varepsilon\sum_{v\in\sigma_i} \langle a_v,x_i\rangle
    \leq4\varepsilon H.
\]
On the other hand, for some $i$ we have $H<h_i+h_{\bar i}$, which is impossible for $\varepsilon\leq1/4$.
\end{rem}

\begin{rem}
    The construction in the proof of Theorem~\ref{thm:neighborly-starshaped} allows considerable freedom in the choice of the simplices $\sigma_1,\ldots,\sigma_6$.

    Indeed, let $\pi\in S_6$ be an arbitrary permutation without fixed points. For each $i\in[6]$ choose a simplex
    $\sigma_i=ab\bar c\bar d$ such that
    \[
        \{a,b,c,d\}=[6]\sm\{i,\pi(i)\} \q \text{and} \q
        \link_{\mc B}\sigma_i=\partial e_i.
    \]
    The latter condition is equivalent to $ab$ and $cd$ being edges of the cycle $\link_\K i\cong C_5$.
    Deleting the vertex $\pi(i)$ from this cycle gives a path on four vertices with a unique perfect matching. Thus there are exactly two choices of $\sigma_i$, differing by the interchange of the barred and unbarred pairs of vertices.

    Since the values $\pi(i)$ are pairwise distinct, the supports of the corresponding bistellar moves have pairwise disjoint interiors, and the proof that the resulting sphere is starshaped carries over verbatim. Thus there are at least $265\cdot 2^6=16960$ choices of the system of moves~\eqref{eq:bier-moves}, since the number of fixed-point-free permutations of six elements is $265$.

    The resulting spheres may be combinatorially inequivalent.
    For example, in the proof of Theorem~\ref{thm:neighborly-starshaped} we used the permutation $\pi=(123)(456)$. Now consider the permutation $\pi'=(123456)$ and the corresponding set of simplices
    \[
        \begin{array}{lll}
            \sigma'_1=56\bar3\bar4, &
            \sigma'_2=16\bar4\bar5, &
            \sigma'_3=26\bar1\bar5, \\[2pt]
            \sigma'_4=36\bar1\bar2, &
            \sigma'_5=24\bar1\bar3, &
            \sigma'_6=23\bar4\bar5.
        \end{array}
    \]
    Denote the resulting sphere by $\mc S'$.
    Each vertex of the original Bier sphere belongs to $25$ maximal simplices. Replacing $\sigma_i\ast \6 e_i$ by $\6\sigma_i\ast e_i$ increases the number of maximal simplices containing a vertex $v$ by three if $v\in e_i$ and by one if $v\in\sigma_i$. Thus the number of maximal simplices of the sphere $\mc S$ containing a vertex $v$ is
    \[
        d_{\mc S}(v)=28+\#\{i\in[6]\mid v\in\sigma_i\}.
    \]
    The analogous formula holds for $\mc S'$.
    In particular, $d_{\mc S'}(6)=32$, whereas $d_{\mc S}(v)\in\{29,31\}$ for every vertex $v$. Hence the spheres $\mc S$ and $\mc S'$ are combinatorially inequivalent.

    The author does not know whether any of the spheres
    obtained in this way is polytopal.
\end{rem}


\begin{thebibliography}{FCMW}

\bibitem[BPSZ]{BPSZ}
Bj\"orner, Anders; Paffenholz, Andreas; Sj\"ostrand, Jonas; Ziegler, G\"unter M.
\href{https://doi.org/10.1007/s00454-004-1144-0}{
\emph{Bier spheres and posets.}} 
Discrete Comput. Geom.~34 (2005), no.~1, 71--86.

\bibitem[BM]{bo-me06}
Bosio, Fr\'ed\'eric; Meersseman, Laurent.
\href{https://doi.org/10.1007/s11511-006-0008-2}{
\emph{Real quadrics in $\mathbf C^n$, complex manifolds and convex polytopes.}} Acta Math. 197 (2006), no.~1, 53--127.

\bibitem[BE]{BE}
Buchstaber, V.\,M.; Erokhovets, N.\,Yu.
\href{https://doi.org/10.1070/im8665}{\textit{Constructions of families of three-dimensional polytopes, characteristic patches of fullerenes and Pogorelov polytopes}}. Izv. Ross. Akad. Nauk Ser. Mat.~81 (2017), no.~5, 15--91.

\bibitem[BP]{BP} 
Buchstaber, Victor; Panov, Taras.
\emph{Toric Topology.}
Math. Surveys Monogr.,~204,
Amer. Math. Soc., Providence, RI, 2015.

\bibitem[FCMW]{FCMW}
Fan, Feifei; Chen, Liman; Ma, Jun; Wang, Xiangjun.
\href{https://projecteuclid.org/journals/osaka-journal-of-mathematics/volume-53/issue-1/Moment-angle-manifolds-and-connected-sums-of-sphere-products/ojm/1455892625.full}{\textit{Moment-angle manifolds and connected sums of sphere products}}.
Osaka J. Math.~53 (2016), no.~1, 31--45. 

\bibitem[CFW]{c-f-w20}
Chen, Liman; Fan, Feifei; Wang, Xiangjun.
\emph{The topology of moment-angle manifolds—on a conjecture of S.~Gitler and S.~L\'opez de Medrano}.
Sci. China Math.~63 (2020), no.~10, 2079--2088.


\bibitem[GL]{gi-lo13}
Gitler, Samuel; L\'opez de Medrano, Santiago.
\href{https://doi.org/10.2140/gt.2013.17.1497}
{\emph{Intersections of quadrics, moment-angle manifolds and connected sums}}. Geom. Topol.~17 (2013), no.~3, 1497--1534.

\bibitem[I]{iriy18}
Iriye, Kouyemon. \emph{On the moment-angle manifold constructed by Fan, Chen, Ma and Wang.} Osaka J. Math.~55 (2018), no.~4, 587--593.

\bibitem[JTZ]{JTZ}
Jevti\'c, Filip D.; Timotijevi\'c, Marinko; \v{Z}ivaljevi\'c, Rade T.
\href{https://doi.org/10.1007/s00454-019-00151-5}{
\emph{Polytopal Bier spheres and Kantorovich--Rubinstein polytopes of weighted cycles.}} 
Discrete Comput. Geom.~65 (2021), no.~4, 1275--1286.
\href{https://arxiv.org/abs/1812.00397}{arXiv:1812.00397}.

\bibitem[JTZ2]{JTZ2}
Jevti\'c, Filip D.; Timotijevi\'c, Marinko \v{Z}.; \v{Z}ivaljevi\'c, Rade T.
\href{https://doi.org/10.2298/FIL2513251J}{
\emph{Indecomposability of the median hypersimplex and polytopality of the hemi-icosahedral Bier sphere.}} 
Filomat~39 (2025), no.~13, 4251--4260.
\href{https://arxiv.org/abs/2504.21345}{arXiv:2504.21345}.

\bibitem[M]{mcga79}
McGavran, Dennis.
\href{https://doi.org/10.2307/1998691}
{\emph{Adjacent connected sums and torus actions.}} Trans. Amer. Math. Soc.~251 (1979), 235--254.

\bibitem[P]{pa-25}
Panov, Taras.
\href{https://doi.org/10.1112/blms.70122}
{\emph{Exponential actions defined by vector configurations, Gale duality, and moment-angle manifolds.}} Bull. Lond. Math. Soc.~57 (2025), no.~9, 2571--2629.

\bibitem[S]{Santos}
Santos, Francisco.
\href{https://doi.org/10.4171/022-3/46}{
\emph{Geometric bistellar flips: The setting, the context and a construction.}}
Proceedings of the International Congress of Mathematicians~3 (2006), 931--962.
\href{https://arxiv.org/pdf/math/0601746}{arXiv:math/0601746}.


\bibitem[KP]{kov-pa}
Kovyrshina, Victoria; Panov, Taras.
\href{https://doi.org/10.4213/mzm14471}
{\emph{Moment-angle manifolds corresponding to three-dimensional simplicial spheres, chordality and connected sums of products of spheres.}}
Matem. zametki~119 (2026), no.~1, 65--76 (Russian); Math. Notes~119 (2026), no.~1, 70--81 (English translation).


\bibitem[KP2]{kov-pa2}
Kovyrshina, Victoria; Panov, Taras.
\href{https://arxiv.org/pdf/2609.19945}
{\emph{New families of moment-angle manifolds diffeomorphic to connected sums of products of spheres.}}
Preprint (2026); arXiv:2609.19945.

\bibitem[K]{kov-code}
Kovyrshina, V.\,A.
\emph{Supplementary code for ``Moment-angle manifolds diffeomorphic to connected sums of products of spheres: new families of simple polytopes''}.
GitHub repository, 2026.
\url{https://github.com/Vika-K310101/moment-angle-polytopes.git}.

\end{thebibliography}
\end{document}